\documentclass[11pt,a4paper,reqno]{amsart}
\usepackage[a4paper,textwidth=140mm,textheight=226mm,centering,headsep=13pt]{geometry}
\usepackage[T1]{fontenc}
\usepackage{lmodern,mathtools,amssymb,microtype}
\usepackage{tikz-cd}
\definecolor{ink}{RGB}{20,34,65}
\usepackage[colorlinks=true,linkcolor=ink,citecolor=ink,urlcolor=ink,bookmarksnumbered=true,hyperfootnotes=false]{hyperref}
\usepackage{bookmark}
\makeatletter
\renewcommand\section{\@startsection{section}{1}{\z@}%
  {.7\linespacing\@plus\linespacing}{.5\linespacing}%
  {\normalfont\bfseries\centering}}

\def\l@section{\@tocline{1}{1.2pt}{.6pc}{2pc}{\bfseries}}
\def\l@subsection{\@tocline{2}{0pt}{2.6pc}{2.8pc}{}}
\makeatother
\newtheorem{theorem}{Theorem}
\newtheorem{proposition}[theorem]{Proposition}
\newtheorem{lemma}[theorem]{Lemma}
\newtheorem{corollary}[theorem]{Corollary}
\newcommand{\hyp}{\operatorname{hyp}}
\newcommand{\reg}{\mathrm{reg}}

\newcommand{\E}{\mathbb E}
\newcommand{\LL}{\mathcal L}
\newcommand{\dist}{\operatorname{dist}}
\newcommand{\C}{\mathbb C}
\newcommand{\PP}{\mathbb P}
\newcommand{\cO}{\mathcal O}
\newcommand{\ddc}{dd^c}
\newcommand{\mathscr}{\mathcal}
\newcommand{\D}{\mathbb D}
\newcommand{\R}{\mathbb R}
\newcommand{\cJ}{\mathcal J}
\newcommand{\OO}{\mathcal O}
\newcommand{\Wr}{\operatorname{Wr}}
\newcommand{\Frac}{\operatorname{Frac}}
\newcommand{\gr}{\operatorname{gr}}
\newcommand{\ini}{\operatorname{in}}
\newcommand{\cG}{\mathcal G}

\newcommand{\cS}{\mathcal S}

\newcommand{\Aut}{\operatorname{Aut}}

\newtheorem*{theoremA}{Theorem A}
\newtheorem*{theoremB}{Theorem B}
\newtheorem*{theoremC}{Theorem C}
\hypersetup{pdftitle={Measured uniformization on the Demailly--Semple tower},pdfauthor={Florian Rettaroli},bookmarksdepth=2}
\title[Measured uniformization on the Demailly--Semple tower]{Measured uniformization\\on the Demailly--Semple tower}
\author{Florian Rettaroli}
\thanks{University of Bayreuth, Germany}
\date{}
\begin{document}

\begin{abstract}
Let~$X$ be a compact complex manifold and~$V\subset T_X$ a holomorphic subbundle of positive rank. We show how to recover a family of Riemann surfaces from a compatible system of positive directed~$\ddc$-closed currents on the \mbox{Demailly--Semple} tower of~$(X,V)$.

The traces of the currents give a probability distribution on Taylor series of local graphs. If the tautological degrees are bounded above, almost every series converges. Moving the centre along a convergent graph and along its successive lifts gives a surface of immersed curve germs at each level. A cusp in~$X$, for instance, may already be smooth on the first lift. Tangent lift embeds each surface as an open subset of the next. Their union is a Riemann surface over~$X$.

If, in addition,~$(X,V)$ is hyperbolic, we take the universal covering disk of each such surface. We pass from base area to Poincar\'e area and average over rotations. This gives a stationary measure on the projected disks. Its mass is half the limiting degree. If the system is extreme, logarithmic averages of the lifts of a \emph{single} disk recover all the currents simultaneously.

The least limiting degree gives the optimal curvature bound for the dual tautological bundles in the directed directions. We deduce Demailly's conjecture on negative jet curvature for holomorphic subbundles. For~$V=T_X$ and~$X$ compact K\"ahler, we prove that hyperbolicity is equivalent to positivity of the geometric index of Dinh, Nguyen and Vu.
\end{abstract}
\maketitle
\vspace{-9pt}
{\setlength{\parskip}{0pt}\setlength{\baselineskip}{12.3pt}\tableofcontents}
\newpage

\section{Introduction}\label{sec:intro}

Let~$C$ be a smooth compact curve of genus at least two in a Hermitian manifold~$(X,\omega)$. For each~$x\in C$ take a universal covering~$f_x\colon\D\to C$ with~$f_x(0)=x$. We are free to rotate the disk, but its speed~$s_C(x)=|f_x'(0)|_\omega$ is well defined. In the normalization of Section~\ref{sec:uniform} the Poincar\'e form of~$C$ is~$\omega|_C/s_C^2$. Integrating the curvature of~$K_C$ gives
\begin{equation}\label{eq:introcurve}
 \frac{2g(C)-2}{\int_C\omega}
     =2\int_C\frac{1}{s_C(x)^2}\,\frac{\omega|_C}{\int_C\omega}\,.
\end{equation}

Lift~$C$ to the curve~$C_1$ of its tangent lines in~$\PP(T_X)$, then do the same for~$C_1$, and so on. On every lift~$C_i$ the marked line bundle identifies with~$T_C$. Pairing its dual with~$[C_i]/\int_C\omega$ gives the left hand side of~\eqref{eq:introcurve}.

Suppose now that we replace these currents of integration by positive~$\ddc$-closed currents~$R_i$ which project onto one another. At each level we can still compute the degree of the dual of the marked line against~$R_i$. What is the meaning of the right hand side of~\eqref{eq:introcurve} in this case? In particular, which Riemann surface should we cover by the disk?

Under the assumptions below, a degree bound gives us a Riemann surface at almost every point of the inverse limit of the tower. In the hyperbolic case one covering disk suffices to recover an extreme system. We use this construction to answer two questions about hyperbolicity, one of Demailly on negative jet curvature~\cite[Conjecture~8.13]{dem} and one of Dinh, Nguyen and Vu on the geometric hyperbolicity index~\cite[Conjecture~9.12]{dnv}.

\subsection{From currents to disks}

Let~$X$ be compact and let~$V\subset T_X$ be a holomorphic subbundle of positive rank. We consider curves tangent to~$V$ and call them \emph{directed}. We say that~$(X,V)$ is hyperbolic if every directed holomorphic map~$\C\to X$ is constant. By Brody's criterion~\cite{brody}, in the directed form of~\cite[Proposition~2.3]{dem}, this amounts to the finiteness of
\begin{equation*}
 C_X=\sup\big\{|f'(0)|_\omega\ \big|\ f\colon\D\to X
                    \text{ is a directed holomorphic disk}\big\}\,.
\end{equation*}

In rank one we already have a Riemann surface through each point, namely the leaf of~$V$. The leaf may be dense. In place of normalized area on~$C$ one takes a harmonic probability in the sense of Garnett~\cite{garnett}. If~$R$ is a positive directed~$\ddc$-closed current of bidimension~$(1,1)$ with~$R(\omega)=1$, its trace~$\mu=R\wedge\omega$ is such a probability. In the hyperbolic case the Gauss--Bonnet formula of Ghys~\cite[\S3, Step~3 and Proposition~3.2]{ghys} reads
\begin{equation*}
                  V^*\cdot R=2\int_X s(x)^{-2}\,d\mu(x)\,,
\end{equation*}
where~$s(x)$ is the speed of a covering disk of the leaf centred at~$x$. Here~$\ddc=(i/2\pi)\partial\bar\partial$. For a related intersection formula for singular foliations on projective surfaces see Nguy\^en~\cite[Theorem~1.2]{ng}.

In higher rank we make no integrability assumption on~$V$. Through a given point with a prescribed tangent line there are many directed germs. Let us prescribe also the tangent line of the first lift, then that of the second, and so on.

More precisely, put~$(X_0,V_0)=(X,V)$ and~$X_i=\PP(V_{i-1})$. At~$(x,[v])$ the bundle~$V_i$ consists of vectors projecting into~$\C v$. Denote the projections by~$\pi_{ji}\colon X_i\to X_j$ and the dual of the marked line by~$u_i=\cO_{X_i}(1)$. A mark is regular if its line projects to a nonzero line on~$X$. The other marks form the vertical boundary~$\Delta_i$.

By a \emph{compatible system} we mean a sequence of positive~$\ddc$-closed currents~$R_i$ of bidimension~$(1,1)$ directed by~$V_i$, giving no mass to~$\Delta_i$, with
\begin{equation*}
             (\pi_{ji})_*R_i=R_j\quad(i\ge j),\qquad R_0(\omega)=1\,.
\end{equation*}
The degrees~$t_i=u_i\cdot R_i$ are nondecreasing since the projection between successive marked lines has an effective divisor of zeros on the boundary. Write~$t_\infty(R)=\lim_i t_i$, allowing the value~$+\infty$.

For a curve we may choose a point according to its area and take all its tangent lifts. For our system the same choice is made by the probability~$\mu_R$ on~$\varprojlim X_i$ whose projection to~$X_i$ is~$R_i\wedge\pi_{0i}^*\omega$. The trace of a current usually loses information about its direction. Here the direction at level~$i$ is recorded by the next mark. In particular~$\mu_R$ determines all the~$R_i$.

Take a sequence of regular marks~$J=(J_i)$ so obtained. Choose local coordinates~$(z,y)$ centred at~$J_0$ with~$dz$ nonzero on the first line. The first mark gives the slope~$a_1$ of a graph over~$z$, the second gives the derivative~$2a_2$ of the slope, and so on. We have obtained a power series
\begin{equation*}
                       y=a_1z+a_2z^2+a_3z^3+\cdots\,.
\end{equation*}
Why should this series converge? On moving the centre in the~$z$ direction, the derivative of~$a_n$ is~$(n+1)a_{n+1}$. This identity makes sense at the next level even for a formal series. We use it to estimate all the coefficients at once. If~$t_\infty(R)<\infty$, then on each compact subset~$K$ of a first-order graph chart we obtain
\begin{equation*}
 \mu_R\big\{J\mid J_1\in K,\ |a_n(J)|>A^{n-1}\text{ for some }n\ge2\big\}
 \le C A^{-2}\qquad(A\ge1)
\end{equation*}
by Proposition~\ref{prop:radius}. In particular the radius is positive almost everywhere.

Suppose the series converges. We can move the centre in the graph and continue the resulting immersed image germ in~$X$. In doing so we may miss points. For instance, start at a smooth point of the cusp
\begin{equation*}
                 x=t^2,\qquad y=t^3\,.
\end{equation*}
We cannot pass through the origin by immersed image germs in the plane. On the first lift, however, the slope~$dy/dx=3t/2$ is a local parameter there.

We therefore continue the lifted germ in each~$X_\ell$. Identifying equal pointed image germs gives a Riemann surface~$\Sigma_\ell$. Tangent lift embeds each of these surfaces as an open subset of the next. We obtain
\begin{equation*}
 \Sigma_0\subset\Sigma_1\subset\cdots\subset
 \Sigma_\infty=\bigcup_{\ell\ge0}\Sigma_\ell,\qquad
 p\colon\Sigma_\infty\longrightarrow X\,.
\end{equation*}
It is~$\Sigma_\infty$ that we uniformize. The map~$p$ may have critical points.

Suppose now that~$(X,V)$ is hyperbolic. The universal cover of~$\Sigma_\infty$ is the disk, since~$p$ is nonconstant and directed. Centre the covering at~$J$ and compose it with~$p$. The resulting disk~$f_J$ has a simple extremal property. Write~$J(f)$ for the image germ of a directed disk immersed at zero. Every such disk with~$J(f)=J$ lifts to~$\Sigma_\infty$ (Lemma~\ref{l:cover}). Schwarz's lemma therefore gives
\begin{equation*}
 s(J):=|f_J'(0)|_\omega
       =\max_{J(f)=J}|f'(0)|_\omega\,.
\end{equation*}
Equality determines~$f_J$ up to rotation. We call such a disk \emph{extremal}.

Write~$\mathscr D$ for the space of directed disks. Fix~$0\le r<1$. Choose a point uniformly on~$|z|=r$, move the centre of the disk to this point by an automorphism of~$\D$ and precompose the resulting map with an independent uniform rotation. A measure on~$\mathscr D$ is \emph{stationary} if this operation preserves it for every~$r$.

\begin{theoremA}
Let~$R$ be a compatible system with~$t_\infty(R)<\infty$. Then~$\mu_R$-almost every formal graph converges.

If~$(X,V)$ is hyperbolic, send~$s(J)^{-2}\,d\mu_R(J)$ to the space of disks by assigning to~$J$ its extremal disk with a uniformly chosen rotation. The resulting measure~$m$ is stationary and
\begin{equation}\label{eq:introgb}
 t_\infty(R)=2m(\mathscr D)=2\int s(J)^{-2}\,d\mu_R(J)\,.
\end{equation}
This gives an affine bijection between the compatible systems of finite degree and the finite stationary measures carried by extremal disks with~$\int_{\mathscr D}|f'(0)|_\omega^2\,dm(f)=1$. All the currents~$R_i$ are~$d$-closed if and only if~$m$ is invariant under every automorphism of~$\D$.
\end{theoremA}

On~$\Sigma_\infty$ the weight~$s^{-2}$ is precisely the ratio of Poincar\'e area to~$p^*\omega$ at the marked point. Thus~\eqref{eq:introgb} is the formula~\eqref{eq:introcurve} with which we started. To prove it we would like to integrate the curvature of the Poincar\'e metric. This metric depends on the whole germ, whereas the currents only act on forms at finite levels. Lemma~\ref{l:stokes} gives a Stokes formula on the graphs. Starting at level~$\ell$ we obtain
\begin{equation*}
 2\int s^{-2}\,d\mu_R\le t_{\ell+1}+2(t_\infty-t_{\ell+1})\,.
\end{equation*}
The left hand side is independent of~$\ell$. Letting~$\ell$ tend to infinity gives one inequality. Applying the same Stokes formula first to smooth radial averages and then approximating circle averages gives stationarity. Conversely, starting with a stationary measure, we use Jensen's formula on the successive lifts to obtain the reverse inequality and to reconstruct the currents (Theorem~\ref{thm:station}). The assertion about closed currents is proved in Theorem~\ref{thm:haar}.

For a compact nonsingular lamination by hyperbolic surfaces, Bakhtin and Mart\'inez~\cite{bak} lift harmonic measures to measures on the unit tangent bundle invariant under the geodesic and horocycle flows. Dinh~\cite[Theorem~5.5]{dinh} obtains laminarity for limits of normalized integration currents of smooth curves on a projective surface when the areas of the first lifts grow at most proportionally to the original areas. In Theorem~A we are given neither a lamination nor approximating curves.

\subsection{One disk and the least degree}

For the compact curve~$C$ of~\eqref{eq:introcurve}, we can reach every point by moving the centre of one covering disk. There is a corresponding statement for an extreme system on a hyperbolic directed manifold. Fix either of the closure conditions~$P=\ddc$ or~$P=d$, and suppose that~$R$ is extreme among the compatible systems of finite degree satisfying~$PR_i=0$. Then for~$m$-almost every disk~$f$ of Theorem~A we have, simultaneously at all orders,
\begin{equation*}
 R_i(\alpha)=\lim_{r\to1}
 \frac{\displaystyle\int_{|z|<r}\log\frac{r^2}{|z|^2}\,f_i^*\alpha}
      {\displaystyle\int_{|z|<r}\log\frac{r^2}{|z|^2}\,f^*\omega}\,,
\end{equation*}
where~$f_i$ is the~$i$th tangent lift and~$\alpha$ is any smooth~$(1,1)$-form on~$X_i$ (Theorem~\ref{thm:single}). The denominator is the same at every order. For the corresponding ergodic theorems on laminations see Dinh, Nguy\^en and Sibony~\cite[Theorems~7.1 and~7.7]{dns}.

Let~$H_P$ be the infimum of~$t_\infty(R)$ over all compatible systems with~$PR_i=0$, with~$\inf\varnothing=+\infty$. What does it mean for a system to have least degree? On dividing the measure in Theorem~A by its mass we obtain a probability for which the mean squared speed at the origin is~$2/t_\infty(R)$. Thus we should maximize this mean. In doing so we can allow \emph{all} disks, even the constant ones.

Denote by~$\cS_{\ddc}$ the stationary probabilities on~$\mathscr D$ and by~$\cS_d$ those invariant under all automorphisms of the disk.

\begin{theoremB}
On a compact hyperbolic directed manifold one has, for either closure condition,
\begin{equation*}
      \frac{2}{H_P}=\max_{m\in\cS_P}\int_{\mathscr D}|f'(0)|_\omega^2\,dm(f)
      \qquad(2/\infty=0).
\end{equation*}
For the product distribution and the sum of the two Hermitian forms,
\begin{equation*}
        \frac{1}{H_P(X\times Y)}=\frac{1}{H_P(X)}+\frac{1}{H_P(Y)}\,.
\end{equation*}
\end{theoremB}

For~$P=\ddc$ one may dispense with the measures altogether. By Corollary~\ref{cor:green},
\begin{equation}\label{eq:green-intro}
 \frac{2}{H_{\ddc}}=
 \lim_{r\to1}\max_{f\in\mathscr D}
 \frac{\displaystyle\int_{|z|<r}\log\frac{r^2}{|z|^2}\,f^*\omega}{-\log(1-r^2)}\,.
\end{equation}
This explains the product formula in this case. For each~$r$ we can choose the two components of a disk independently. For a related expression for the energy density of Brody curves in projective space see Tsukamoto~\cite[Proposition~7.4]{tsu}.

How much do we lose if we use only compact curves? Take a very general pair of curves of genera at least two and give their product the sum of the Poincar\'e forms. Then~$H_{\ddc}=H_d=1$, whereas the quotient on the left of~\eqref{eq:introcurve}, computed on the normalization of any irreducible curve, is at least~$7/4$ (Proposition~\ref{prop:curve-gap}). The two closure conditions can themselves give different minima. For a proper subbundle on a threefold we obtain~$H_{\ddc}=1$ and~$H_d=2$ (Section~\ref{sec:gap}).

\subsection{Curvature at a finite order}

A lower bound for curvature gives a lower bound for the degree by integration. We now ask for the converse. If every compatible system has degree at least~$\lambda$, can we find, at some finite level, a metric with curvature bounded below by~$(\lambda-\varepsilon)\pi_{0i}^*\omega$ along~$V_i$?

In rank one this is the separation argument of Ghys. A change of metric adds a leafwise Laplacian to the curvature density. If no such change gives the desired strict inequality, separation produces a harmonic probability contradicting the degree bound. See Alvarez and Yang~\cite[Theorem~B and Appendix, \S6]{ay} and, for the regularity of the leafwise Poincar\'e metric, Candel~\cite[Theorem~4.14]{candel}.

In higher rank, separation at level~$i$ gives us a current at that level alone. We would like to let~$i$ tend to infinity and project to each fixed level. The difficulty is that a limit may charge the vertical boundary. Removing this mass can increase the degree. For instance, the tangent lift of a line in a fibre of~$X_1\to X$ has~$u_2$-degree~$-2$.

We use a second degree for which we can pass to the limit. In his proof of hyperbolicity for general hypersurfaces of high degree, Brotbek~\cite[\S\S2.3--2.4]{brotbek} blows up the ideal generated by Wronskians. Here we use the full relative linear system of invariant jet differentials of order~$i$ and weight~$m_i=(i+1)!$. Resolve its base ideal by~$\mu_i\colon Z_i\to X_i$. If~$F_i$ is the fixed divisor and~$R_i'$ the strict transform of~$R_i$, put
\begin{equation*}
 M_i=\mu_i^*u_i-\frac{1}{m_i}F_i,\qquad d_i=M_i\cdot R_i'\,.
\end{equation*}
The moving class~$M_i$ has a smooth representative which becomes semipositive after adding a form from~$X$. This allows us to keep an upper bound on the moving degree when extracting a compatible system (Lemma~\ref{lem:compactness}).

We have lost the intersection with~$F_i/m_i$. The point of Theorem~\ref{prop:raw-compact} is that for every compatible system
\begin{equation*}
                      \lim_i d_i=\lim_i t_i
                 \quad\text{in }\R\cup\{+\infty\}\,.
\end{equation*}
In particular a bound on the~$d_i$ will give the bound on the~$t_i$ needed for convergence of the formal graphs. We cannot use this convergence in the proof of the comparison.

The cusp gives a simple example of the calculation. For~$x=t^2$ and~$y=t^3$ the expressions~$x^p x'$ and~$\frac23x^p y'$ with~$0\le p\le M$ give in pairs the monomials~$2t,2t^2,\ldots,2t^n$, where~$n=2(M+1)$. Their Wronskian has vanishing order~$n$ and weight~$n(n+1)/2$. The loss per unit weight is at most~$2/(n+1)$. For a current we have no parameter~$t$. Instead we recover orders of vanishing from logarithmic derivatives and use them to choose the columns of the Wronskian. The choice depends on the point, but the order of the jet differential admits a uniform bound once we fix the level to be tested and the desired accuracy (Proposition~\ref{prop:quant}).

The curvature formula requires no hyperbolicity assumption and allows a lower bound depending on the direction. Let~$q$ be a continuous real function on~$X_j$ and denote its pullbacks by the same letter. For~$i\ge\max(1,j)$ let~$\kappa_i(q)$ be the supremum of the numbers~$\delta$ for which~$u_i$ admits a metric with quasi-plurisubharmonic weights, smooth on the regular locus, satisfying
\begin{equation*}
 \Theta(u_i)\ge(q+\delta)\pi_{0i}^*\omega+b_i\omega_i
          \quad\text{along }V_i
\end{equation*}
for some~$b_i>0$ and a fixed Hermitian form~$\omega_i$ on~$X_i$.

\begin{theoremC}
On every compact directed manifold as above,
\begin{equation*}
 \lim_{i\to\infty}\kappa_i(q)=\sup_i\kappa_i(q)
       =\inf_R\left(t_\infty(R)-\int q\,d\mu_R\right).
\end{equation*}
The infimum is taken over all compatible systems and is attained whenever finite.
\end{theoremC}

Integration gives the upper bound. For the lower bound we separate on~$Z_i$ after a small relatively ample perturbation. Otherwise a current supported on a curve contracted by the relative linear system could have both moving degree and base mass zero. The comparison of degrees then gives the equality (Theorem~\ref{thm:dual}).

\subsection{Two criteria for hyperbolicity}

Suppose~$(X,V)$ is hyperbolic. Every covering disk in Theorem~A has speed at most~$C_X$. Taking~$q=0$ in Theorem~C gives
\begin{equation*}
                 \lim_i\kappa_i(0)=H_{\ddc}\ge 2/C_X^2>0\,.
\end{equation*}
Thus~$(X,V)$ has nondegenerate negative~$i$-jet curvature for all sufficiently large~$i$. The converse is Demailly's application of the Ahlfors--Schwarz lemma~\cite[Theorem~8.8]{dem}. This proves his conjecture for holomorphic subbundles (Corollary~\ref{thm:main}). The order must be allowed to depend on~$X$, even for projective surfaces~\cite[Theorem~8.2]{dem97}.

There is a natural metric with which to compare this result. At a regular mark~$J_j=(J_{j-1},[\xi])$ normalize~$\xi$ by~$|d\pi_{0,j-1}(\xi)|_\omega=1$. If we prescribe only the first~$j$ marks, the maximal speed~$s_j(J_j)$ satisfies
\begin{equation*}
              s_j(J_j)^{-1}=k_{(X_{j-1},V_{j-1})}(\xi)\,,
\end{equation*}
where~$k$ is the Kobayashi--Royden metric. Indeed a competing disk upstairs projects to an immersed germ at zero, and the contact equations identify the disk with the successive lift of its projection. The restriction of~$k$ to the marked line is the Grauert jet metric in Demailly's terminology~\cite[\S8]{dem}. Since~$s_j\downarrow s$, any continuous~$q$ on~$X_j$ with~$q\le 2/s_j^2$ on the regular part satisfies~$\lim_i\kappa_i(q)\ge0$. The metrics giving this bound are obtained by separation. The curvature of the Grauert metric itself is the subject of~\cite[Problem~8.14]{dem}.

Finally let~$V=T_X$ and let~$X$ be compact K\"ahler of positive dimension. Dinh, Nguyen and Vu~\cite[\S\S4--7]{dnv} define a geometric index by minimizing~$u_i\cdot R_i$ over positive closed directed currents of unit base mass giving no mass to~$\Delta_i$. They obtain a criterion using a cohomological index which allows boundary mass, and a sufficient geometric bound in the projective case~\cite[Theorems~7.4 and~8.2]{dnv}. For each fixed K\"ahler form, Theorem~\ref{thm:dual} identifies the limiting geometric index with~$H_d$. It is therefore positive if~$X$ is hyperbolic.

Conversely, given a nonconstant Brody curve we construct a compatible system of closed currents with~$d_i\le0$ at every order. It follows that~$t_i\le t_\infty=\lim d_i\le0$. Taking the supremum over K\"ahler forms of volume one gives the characterization asked for in~\cite[Conjecture~9.12]{dnv} (Corollary~\ref{thm:dnv}). The comparison of degrees also gives invariance of the limiting geometric Euler characteristic under a point blow-up for positive closed currents liftable at every order (Theorem~\ref{thm:blow}, answering~\cite[Question~9.10]{dnv}).

Why do we first estimate the moving degrees of a Brody curve? Consider the immersion~$z\mapsto(\cos z,e^{-z})$ in~$\PP^1\times\PP^1$. Put~$a=2n\pi$ and~$z=a+e^{-a}w$. As~$n\to\infty$ we have locally uniformly in~$w$
\begin{equation*}
       (\cos z,e^{-z})\longrightarrow(1,0),\qquad
       [e^z\sin z:1]\longrightarrow[w:1]\,.
\end{equation*}
The projected disk shrinks to a point while its tangent lines describe a disk in the fibre. We show in Section~\ref{sec:example} that the lifts of these disks contribute vertical mass to every Nevanlinna current at each order~$k\ge2$, answering~\cite[Question~9.8]{dnv}. Subtracting the four vertical components exhibited there leaves the current on~$X$ unchanged and increases the very degree we want to bound.

\enlargethispage{\baselineskip}
\medskip
\noindent\textbf{Acknowledgements.} I am grateful to my advisor, Mihai P\u{a}un, for his guidance and encouragement and for the many conversations that have shaped my understanding of complex geometry. I thank Simone Diverio for introducing me to Demailly's conjecture and for teaching me the geometry behind it.

\smallskip
\noindent\textbf{Use of artificial intelligence.} I first tried to prove Demailly's conjecture in 2025, without success. In November 2026 I returned to the problem with the help of OpenAI's ChatGPT Astra. After several weeks I had a number of partial results, but one gap remained. When I switched to Astra~6.3, it supplied the argument that I believe closes that gap.

I made substantial use of AI in developing the proofs and writing this paper. I take full responsibility for its contents, at every order.

I welcome comments and corrections and expect to revise this manuscript in light of further feedback.

\newpage
\section{Lifting curves and currents}\label{sec:idea}

Let $X$ be a compact complex manifold endowed with a Hermitian form $\omega$, and let $V\subset T_X$ be a holomorphic subbundle of positive rank. We call a holomorphic map $f$ from a Riemann surface to $X$ \emph{directed} if $df$ takes values in $V$. We make no integrability assumption on $V$.

\subsection{The tangent lift}

Suppose first that $f$ is an immersion. In local coordinates $(z,y_2,\ldots,y_n)$ on $X$ in which $z$ is a parameter on the image of $f$, we can write the first two lifts in the form
\[
 f_1(z)=(z,y(z),y'(z)),\qquad
 f_2(z)=(z,y(z),y'(z),y''(z)).
\]
Here and below the tuple lists the ambient coordinates, some of which may be redundant in the directed case. At the first step we have simply added the line spanned by $(1,y'(z))$. At the second step its derivative in the base is already prescribed up to a multiple. Thus we need only record the derivative of the slope.

More intrinsically, put $(X_0,V_0)=(X,V)$. Using the convention of lines we define inductively
\begin{equation*}
 X_j=\PP(V_{j-1}),\qquad
 (V_j)_{(y,[v])}=\{\xi\in T_{X_j,(y,[v])}\mid d\pi_{j-1,j}(\xi)\in\C v\},
\end{equation*}
where $\pi_{i,j}\colon X_j\to X_i$, also denoted by $\pi_{ij}$, is the natural projection. The derivative of $f_{j-1}$ takes values in $V_{j-1}$. In particular
\[
       f_j(t)=\bigl(f_{j-1}(t),[f'_{j-1}(t)]\bigr)
\]
defines a map to $X_j$ which is again directed. The spaces $X_j$ form the \mbox{Demailly--Semple} tower. We denote by $X_j^{\reg}$ the set of points of the form $f_j(0)$ with $f'(0)\ne0$ and put $\Delta_j=X_j\setminus X_j^{\reg}$.

We write $u_i=\cO_{X_i}(1)$ in additive notation, put $X_0^{\reg}=X$ and usually omit pullbacks. For $l\ge i\ge1$ the differential of $\pi_{i-1,l-1}$ restricts to a homomorphism of the two marked lines
\begin{equation*}
            \cO_{X_l}(-1)\longrightarrow \pi_{il}^*\cO_{X_i}(-1).
\end{equation*}
Its divisor of zeros has class $u_l-u_i$. For example, at a point of $X_2$ we may have chosen a line in $V_1$ tangent to the fibre of $X_1\to X$. Its image in $T_X$ is zero. In general the map to the first line is the composite of the successive homomorphisms above. Its zero set is precisely $\Delta_l$ (cf.~\cite[(6.8)--(6.9)]{dem}). It follows in particular that
\[
             d\pi_{0l}(V_l)=0 \quad\text{on }\Delta_l .
\]
In rank one all projections are isomorphisms and the boundary is empty.

\subsection{Ramification}
We would like to apply the preceding construction to the normalization of a singular curve. Let $\nu\colon C\to X$ be any nonconstant directed map from a smooth compact curve. If $d\nu$ vanishes at a point, we divide its components by their common power of a local parameter. Their values now span a line, and we obtain a holomorphic lift across the point. Proceeding in this way we define $\nu_j$ for every $j$, with $\nu_0=\nu$.

Write $\operatorname{Ram}(\nu_{j-1})$ for the zero divisor of $d\nu_{j-1}$. By construction the homomorphism
\begin{equation*}
             T_C\longrightarrow \nu_j^*\cO_{X_j}(-1)
\end{equation*}
has precisely this divisor of zeros. Consequently
\begin{equation*}
         \deg\nu_j^*u_j=\deg K_C-\deg \operatorname{Ram}(\nu_{j-1}) \,.
\end{equation*}
For the normalization of a curve, see the proof of~\cite[Theorem~8.1]{dem97} and~\cite[Proposition~5.1]{dnv}.

For the cusp $\nu(s)=(s^2,s^3)$ the first derivative vanishes to order one at the origin. On the first lift we have the additional coordinate
\begin{equation*}
                    \frac{d(s^3)}{d(s^2)}=\frac32s.
\end{equation*}
Hence $\nu_1$ is immersed at the origin. In this example the passage from $u_1$ to $u_2$ increases the degree by one at the cusp. There is also an analytic advantage in passing to $X_1$. As we approach the origin, the radius of the graph over $s^2$ tends to zero, whereas in the slope coordinate the lifted curve is a polynomial graph.

\subsection{Compatible systems}
Let $A=\int_C\nu^*\omega$. With the same map $\nu$ consider the currents
\[
                  R_i=\frac1A(\nu_i)_*[C]\quad(i\ge0).
\]
Since $\pi_{il}\circ\nu_l=\nu_i$, we have $(\pi_{il})_*R_l=R_i$. The degree formula just proved gives, for $l\ge i\ge1$,
\[
 u_l\cdot R_l-u_i\cdot R_i=
 \frac{\deg\operatorname{Ram}(\nu_{i-1})-\deg\operatorname{Ram}(\nu_{l-1})}{A}.
\]
It is important here to divide by the area of the original map at every order.

We will retain these properties of the lifted currents. Recall that a positive current of bidimension $(1,1)$ acts on $(1,1)$-forms. Its density with respect to its trace measure is a positive semidefinite Hermitian matrix. We say that the current is \emph{directed} if the image of this matrix lies almost everywhere in the given distribution. For a positive $\ddc$-closed current $R$ we denote by $L\cdot R$ the integral against $R$ of the curvature of a smooth metric on $L$. This number is independent of the metric and is defined likewise for rational line bundles.

We use $\ddc=(i/2\pi)\partial\bar\partial$. The squared length of $\partial_z$ for the form $(i/2\pi)g\,dz\wedge d\bar z$ is $g$.

The following convention will be used throughout the paper. A \emph{compatible system} $(R_i)_{i\ge0}$ consists of positive $\ddc$-closed currents of bidimension $(1,1)$, directed by $V_i$, giving $\Delta_i$ zero mass, and satisfying
\begin{equation*}
 (\pi_{il})_*R_l=R_i,\qquad R_i(\pi_{0i}^*\omega)=1 \qquad(l\ge i\ge0)\,.
\end{equation*}
The second condition fixes the common base mass. We write
\begin{equation*}
 t_i=u_i\cdot R_i,\qquad t_\infty=\lim_i t_i\in\R\cup\{+\infty\}\,.
\end{equation*}
Let us verify that the limit exists, also when the currents do not come from a curve. It is enough to show that the divisor of the homomorphism of marked lines has nonnegative degree against $R_l$. Denote its defining section by $s$ and fix a smooth metric with curvature $\theta$. Off the divisor we have $\ddc\log\|s\|^2=-\theta$. Take smooth convex truncations $\chi_j$ of the identity from below, constant near $-\infty$, with $0\le\chi_j'\le1$ and $\chi_j'\to1$ at every finite point. Then
\[
  0=R_l\bigl(\ddc\chi_j(\log\|s\|^2)\bigr)
       \ge -R_l\bigl(\chi_j'(\log\|s\|^2)\theta\bigr).
\]
As $R_l$ gives the divisor zero mass, dominated convergence yields $t_l-t_i\ge0$. This argument works equally well for effective rational divisors. Moreover the curvature of $u_1$ induced by a smooth metric on $V$ is positive on the fibres, hence bounded below by $-C\pi_{01}^*\omega$ by compactness.

\subsection{The trace probability}
For a curve we may first choose the point of $C$ with respect to $\nu^*\omega/A$ and then take all its lifts. We can make the same choice for an arbitrary compatible system. Indeed, put
\[
 \cJ=\varprojlim X_i,\qquad \pi_i\colon\cJ\longrightarrow X_i,\qquad
 \cJ^\circ=\bigcap_i\pi_i^{-1}(X_i^{\reg}).
\]
The space $\cJ$ is compact and metrizable. The probabilities $R_i\wedge\pi_{0i}^*\omega$ agree under projection. They define a positive linear functional of norm one on continuous functions depending on finitely many marks, which we call cylinder functions. By density in $C(\cJ)$ we obtain a unique probability $\mu=\mu_R$ with these marginals. Clearly $\mu(\cJ^\circ)=1$.

Passing from a current to its trace usually loses the tangent directions. Here the next mark specifies the direction. More precisely, for a smooth $(1,1)$-form $\alpha$ on $X_i$ we have
\begin{equation}\label{eq:base-trace-formula}
 R_i(\alpha)=\int\frac{\alpha(\eta,\bar\eta)}{\omega(\eta,\bar\eta)}\,d\mu ,
\end{equation}
where $\eta$ spans the line marked at level $i+1$ and the denominator is evaluated on its projection to $X$. In fact $V_{i+1}$ maps onto $\C\eta$. The pullbacks of the two forms to $V_{i+1}$ are proportional there, and both vanish on the kernel of projection. We can thus integrate their ratio against the trace of $R_{i+1}$ on the regular part, which has full mass.

By truncation the same formula holds for nonnegative Borel forms on the regular part. In particular we may use it on a modification which is an isomorphism there, taking the strict transform of $R_i$ when it exists and transporting the vector $\eta$ by that isomorphism.

In the sequel we denote the pointwise ratio in~\eqref{eq:base-trace-formula} by $[\alpha]$ and write $\mathcal L f=[dd^cf]$. In evaluating ratios we use the same convention for the Hermitian coefficient of each form.

With this notation the formula for the current and its $\ddc$-closedness read
\begin{equation}\label{eq:st0}
 R_i(\alpha)=\int[\alpha]\,d\mu,\qquad
 \int \LL u\,d\mu=0\quad\text{for smooth cylinders }u\,.
\end{equation}
For a smooth form at a fixed order, $[\alpha]$ is integrable by comparison with a Hermitian form. Conversely, taking $\alpha=u\pi_{0i}^*\omega$ in the first identity determines the integral of any continuous cylinder $u$ on $X_i$ and hence determines $\mu$.

In the coordinates of the first subsection a point of $\cJ^\circ$ specifies all the derivatives $y^{(j)}(z)$. Dividing by $j!$ gives a formal graph. Its coefficients satisfy the equations of $V$ and all their derivatives. If the series converges, its sum is directed by the identity theorem. We denote the set of these convergent regular marks by $\cG$. This is a Borel set, since locally convergence amounts to a countable union of exponential bounds on the coefficients. So far we know~\eqref{eq:st0} on $\cJ^\circ$. We will first determine when $\cG$ has full measure.

\section{The radius of a formal graph}\label{sec:radius}

For the cusp of the preceding section, the series of $(x+\zeta)^{3/2}$ at a point $x\ne0$ has radius $|x|$. Thus a lower bound for the radius, uniform in the centre of the graph, would fail even for the lifts of a compact curve. We will estimate instead the measure of the set where the radius is small.

There is a second reason to keep this example in mind. We could have written the graph over the slope on $X_1$, in which case the difficulty at the origin disappears. We therefore do the calculation starting at any prescribed level $\ell\ge0$. Put $Z=X_\ell$, with distribution $V_\ell$, and write $Y_N=X_{\ell+N}$. The projection onto the first marked line over $Z$ defines the divisor
\begin{equation*}
 D_N=\operatorname{div}\big(\cO_{Y_N}(-1)\longrightarrow
                 \cO_{Y_1}(-1)\big),\qquad
 [D_N]=u_{\ell+N}-u_{\ell+1}.
\end{equation*}
Here and in the following we omit intervening pullbacks. On $\mathcal U_N=Y_N\setminus |D_N|$ we have regular jets over $Z$. Their projections to $X$ need not be regular. We still integrate against the probability $\mu$ defined using $\omega$ on $X$.

Fix Hermitian forms $\omega_i$ on $X_i$. Constants in the comparison of charts may depend on $\ell$. On the other hand
\[
           D_N\cdot R_{\ell+N}=t_{\ell+N}-t_{\ell+1}
                   \le t_\infty-t_{\ell+1}.
\]
If $t_\infty$ is finite, the last expression tends to zero as $\ell$ increases. We will need this estimate with a coefficient independent of the starting level.

Choose coordinates $(z,y_2,\ldots,y_d)$ on $Z$. By a graph chart we mean the open subset of $Y_1$ over this coordinate neighbourhood on which $dz$ is nonzero on the marked line. On $\mathcal U_N$ above the chart let $a_1,\ldots,a_N$ be the vectors of Taylor coefficients in the increment of $z$, including the $z$ coordinate. In particular $(a_1)_1=1$. We want to rescale the graph so as to bound all its coefficients from the second one onwards. For this purpose let $G_N\ge0$ be the solution of
\begin{equation}\label{eq:implicit-radius}
        e^{-G_N}+\sum_{n=2}^N |a_n|^2 e^{-(n-1)G_N}=1 .
\end{equation}
To explain this choice, put $r=e^{-G_N/2}$. Then
\begin{equation*}
            r^2+\sum_{n=2}^N |a_n r^{n-1}|^2=1.
\end{equation*}
In fact, rescaling the parameter and the displacement by the same factor replaces the graph by
\[
      t\longmapsto a_1t+a_2rt^2+\cdots+a_Nr^{N-1}t^N
                    \pmod {t^{N+1}} .
\]
This explains the exponent $n-1$ in~\eqref{eq:implicit-radius}. The first derivative is unchanged. In particular, if we started in a relatively compact part of a graph chart, we can still change the parameter on a disk of fixed size. This will allow us to compare the functions $G_N$ in different charts.

\begin{proposition}\label{prop:radius}
Let $(R_i)$ be a compatible system with $\sup_i t_i<\infty$. There are smooth functions $U_N\ge0$ on $\mathcal U_N$, increasing under pullback, such that $U_N=G_N+O(1)$ on the inverse image of each compact subset of each graph chart and
\begin{equation}\label{eq:bar}
 \ddc U_N\ge -C\Omega,\qquad
 \int \LL U_N\,d\mu\le 2(t_{\ell+N}-t_{\ell+1})\le e_\ell:=2(t_\infty-t_{\ell+1})\,,
\end{equation}
where~$\Omega=\omega_{\ell+1}$ is a fixed Hermitian form on~$Y_1$. With~$U=\sup_N U_N$, for~$T\ge0$ one has
\begin{equation}\label{eq:tail}
 \mu\{U>T\}\le C e^{-T}\,.
\end{equation}
In particular almost every formal curve is convergent. All constants here may depend on the system and on~$\ell$.
\end{proposition}
\begin{proof}
We first construct $U_N$ by comparing the radii in two charts. We then bound its poles by the divisor $D_N$. This gives the integral estimate in~\eqref{eq:bar}. To deduce~\eqref{eq:tail} we shall also use that differentiating a coefficient of a graph gives the next coefficient up to a constant.

\emph{Change of coordinates.}
Put $r=e^{-G_N/2}\le1$. The polynomial graph with displacement
$\sum_{n=1}^N a_n (r t)^n$
has, after division by $r$, all coefficients bounded by a common constant on a compact first-order chart set. This is immediate from~\eqref{eq:implicit-radius} and the bound on $a_1$. 

On a compact subset of an overlap, for $|t|<c$ with $c>0$ uniform, we may therefore change coordinates and divide the new displacement by $r$. The resulting holomorphic vector is uniformly bounded there by bounded first derivatives of the transition map. Its first component has derivative at zero bounded away from zero by the graph condition in both charts. Consequently the inverse of this component exists on a fixed smaller disk. 

Indeed the second derivative is uniformly bounded on $|t|\le c/2$ by Cauchy's inequality, so the linear term dominates the remainder on a fixed small circle, and Rouch\'e's theorem applies to every sufficiently small target value. Inverting and applying Cauchy's inequality gives
\begin{equation*}
           |\widetilde a_n|r^{n-1}\le C_0 C_1^n,\qquad n\le N,
\end{equation*}
because changing coordinates and reparametrizing the polynomial graph gives the correct transformed jet through order $N$. With a fixed sufficiently small $\delta>0$, replacing $r$ by $\delta r$ in the new version of~\eqref{eq:implicit-radius} makes its left side at most one. Reversing the charts gives the claimed bounded difference.

\emph{Gluing.}
The functions $G_N$ are smooth, plurisubharmonic and increasing with $N$. Smoothness and monotonicity follow from~\eqref{eq:implicit-radius}. To see plurisubharmonicity, for any holomorphic vector entries $v_j$ and positive weights $w_j$ with $\sum |v_j|^2e^{-w_j G}=1$, differentiation along a holomorphic disk gives
\begin{equation}\label{eq:radius-hessian}
 \left(\sum_j w_j|v_j|^2e^{-w_jG}\right)G_{t\bar t}
     =\sum_j e^{-w_jG}|v_j'-w_jv_jG_t|^2.
\end{equation}
For~\eqref{eq:implicit-radius} the extra entry is the constant one of weight one.

Cover $Y_1$ by finitely many relatively compact open subsets of graph charts with smaller open cores still covering. On each of these sets subtract from $G_N$ a smooth penalty from $Y_1$, zero on the core, nonnegative, and equal to a sufficiently large constant near the boundary of the chosen subset. By the bounded differences, each penalized entry near its chart boundary is at least three below an entry from a core. 

Take the regularized maximum obtained by averaging the maximum after independent translations of its arguments by a fixed smooth mean-zero probability density supported in $(-1,1)$. Inactive entries near chart boundaries can be deleted without affecting this expression. It is a smooth convex nondecreasing function of its arguments, the first derivatives sum to one, and its value is at least their maximum. This constructs the desired $U_N$, with $dd^cU_N\ge-C\omega_{\ell+1}$ by the chain rule.

\emph{The poles along the vertical divisors.} On the chart of $Y_1$ the pole divisor of each component of $a_n$ is bounded by $(2n-3)D_n$ for $n\ge2$. In fact $a_2$ is obtained by differentiating $a_1$ in the next marked line and dividing by twice $dz$ on that line, which vanishes along $D_2$. In general
\begin{equation*}
                 a_{n+1}=\frac{d a_n(v)}{(n+1)dz(v)}
\end{equation*}
for a local frame $v$ of the next marked line. Differentiating an expression with denominator a local equation of $D_n$ to the power $2n-3$ increases this power by at most one. Since $D_n\le D_{n+1}$ after pullback and $dz(v)$ cuts out $D_{n+1}$ on this chart, the induction follows. Thus for any smooth norm of the defining section $s_N$ of $D_N$, normalized by $\|s_N\|\le1$, equation~\eqref{eq:implicit-radius} gives
\begin{equation}\label{eq:radius-poles}
 U_N\le C_N-c_N\log\|s_N\|^2,\qquad
 c_N=\max_{2\le n\le N}\frac{2n-3}{n-1}=2-\frac1{N-1}\quad(N\ge2)\,.
\end{equation}
Indeed $|a_n|\|s_N\|^{c_N(n-1)}$ is bounded on each compact first-order chart set for fixed $N$. Substitution of the upper bound in~\eqref{eq:implicit-radius} makes its left side at most one for $C_N$ large. In particular we may use the uniform coefficient $2$ for all $N$. The additive constant need not be uniform. At $N=1$ the local function is zero and there is no divisor.

\emph{Integration against the current.} The coefficient of the logarithm in~\eqref{eq:radius-poles} is bounded independently of $N$. We will integrate at fixed $N$ first, so that the additive constant $C_N$ will disappear.

The following estimates apply both to~$F_N=U_N$ and to the regularized maxima of~$H(G_N)$ constructed below, with~$0\le H(s)\le s$ on~$[0,\infty)$ and~$H$ smooth, convex, increasing and~$1$-Lipschitz. The same penalties work, and
\begin{equation*}
   dd^c F_N\ge-C\,\omega_{\ell+1},\qquad
   \int_{\mathcal U_N} dd^c F_N\wedge R_{\ell+N}\le 2D_N\cdot R_{\ell+N}.
\end{equation*}
For the second inequality, fix $\eta>0$ and put
$b=F_N+(2+\eta)\log\|s_N\|^2$. This tends to $-\infty$ along $D_N$. Compose $b$ with smooth convex truncations from below, constant below $-j-1$, equal to the identity above $-j+1$, with derivatives in $[0,1]$. The resulting smooth global tests integrate to zero after $dd^c$. Dropping the nonnegative second-derivative term gives an upper bound on the integral of the first derivative times $dd^c F_N$ by the integral of the same derivative times $(2+\eta)$ times the curvature of $\mathcal O(D_N)$. 

Let $j$ tend to infinity, using Fatou's lemma with the smooth lower bound on the left, dominated convergence on the right, and zero current mass on $D_N$. Then let $\eta$ decrease to zero. Since $D_N\cdot R_{\ell+N}$ is uniformly bounded and $\omega_{\ell+1}$ has fixed mass, this gives a uniform bound on the positive part of $dd^c F_N\wedge R_{\ell+N}$.

\emph{The distribution of the radius.} It remains to estimate the measure of $\{T\le U_N\le T+1\}$. In view of~\eqref{eq:bar} it would suffice to bound $e^{G_N}$ there by the Hessian of a suitable function up to a term of bounded integral. We first obtain such a bound with an additional first derivative term.
On a compact first-order chart set normalize the marked derivative by $dz=1$ and denote it by $D_z$. The direction on $Y_N$ is prescribed by the next level. Thus $D_z a_n=(n+1)a_{n+1}$ including for $n=N$. Abbreviate $g=G_N$, $b_n=a_ne^{-(n-1)g/2}$ and
$\lambda=e^{-g}+\sum_{n=2}^N(n-1)|b_n|^2\ge1$. Equation~\eqref{eq:radius-hessian} on a holomorphic disk with this initial velocity gives
\begin{equation*}
 \lambda g_{t\bar t}=e^{-g}|g_t|^2+
 \sum_{n=2}^N\left|(n+1)e^{g/2}b_{n+1}-(n-1)b_ng_t\right|^2,
 \qquad b_{N+1}=a_{N+1}e^{-Ng/2}.
\end{equation*}

Write~$A=(0,((n+1)b_{n+1})_{n=2}^N)$ and~$B=(e^{-g/2},((n-1)b_n)_{n=2}^N)$. Then~$\|e^{g/2}A-g_t B\|^2=\lambda g_{t\bar t}$. Shifting the index gives~$\|B\|^2\le\|A\|^2+e^{-g}+|b_2|^2$ and~$\|B\|^2\ge\lambda\ge1$. Multiply the former inequality by~$e^g$, use the squared triangle inequality on~$e^{g/2}A$ and divide by~$\|B\|^2$. We obtain
\begin{equation*}
 e^g\le 1+|a_2|^2+2g_{t\bar t}+2|g_t|^2\,.
\end{equation*}
In this normalization~$\Omega$ controls~$1+|a_2|^2$ since~$D_z a_1=2a_2$. It remains to control the gradient term on each unit interval of values of~$U_N$.

Choose~$B_0$ so that~$|G_N-U_N|\le B_0$ on the chosen precompact chart domains. Fix~$T\ge0$ and take~$H_T(0)=0$, $1/2\le H_T'\le1$, with~$H_T''\ge0$ and~$H_T''\ge c>0$ on~$[T-B_0,T+B_0+1]$. A translate of a single smooth bump of integral~$1/2$ gives such a second derivative, with~$c$ independent of~$T$. 

Let~$W_{N,T}$ be the regularized maximum for~$H_T(G_N)$. On~$T\le U_N\le T+1$, every contributing chart controls both derivatives in the last display via~$\partial_t\partial_{\bar t}H_T(g)$. The base speed when~$dz=1$ is uniformly bounded above. Convexity, and the fact that the first derivatives of the regularized maximum sum to one, now give
\begin{equation*}
 \LL W_{N,T}+C[\Omega]\ge c' e^{U_N}{\bf1}_{\{T\le U_N\le T+1\}}\,.
\end{equation*}
This also holds away from the interval by the global Hessian lower bound. Integrating gives a uniform bound for the right side. Sum the resulting probability bounds over the intervals starting at~$T,T+1,\ldots$ and use~$U_N\uparrow U$ to obtain~\eqref{eq:tail}.

\emph{Convergence and compactness.} For~$2\le n\le N$ the defining equation gives on a compact first-order chart set
\begin{equation}\label{e:coeff}
 |a_n|\le \big(C_\ell e^{U_N/2}\big)^{n-1}\,.
\end{equation}
At~$U<\infty$ the graph therefore converges on a disk of radius~$c_\ell e^{-U/2}$ with image in the larger coordinate neighbourhood. 

At fixed~$N$, a bounded sequence of values of~$U_N$ approaching~$D_N$ would give, in one chart after extraction, a convergent sequence of all coefficients through order~$N$. To identify the limit, lift the Taylor polynomials in the ambient tower of~$T_Z$. Their first coordinate has derivative one, so the lifted marks through order~$N$ depend continuously on the coefficients. Although a truncation need not satisfy the directed equations beyond the prescribed order, its mark agrees with the given one at that order. The directed tower is closed in the ambient tower. The limiting mark is therefore directed and regular over~$Z$, a contradiction. Extend~$U_N$ by~$+\infty$ there. Then
\begin{equation*}
 K_M=\{U\le M\}\quad\text{is compact in }\cJ\,.
\end{equation*}
The set $K_M$ may contain marks which are vertical at an earlier level. We have only excluded the boundary relative to $Z$.
\end{proof}

\subsection{The radius at a cusp}
We return to the example from Section~\ref{sec:idea}. The reason for starting the tower at an intermediate level is already visible for the germ $(x,y)=(t^2,t^3)$. For $t\ne0$ the graph in the increment of $x$ has Taylor coefficients
\begin{equation*}
              (a_n)_y=\binom{3/2}{n}t^{3-2n}\qquad(n\ge2).
\end{equation*}
Put $r_N=e^{-G_N/2}$ in~\eqref{eq:implicit-radius}. For sufficiently small $|t|$ the left side of that equation evaluated at $r=|t|^2$ is bounded by
\begin{equation*}
          |t|^4+|t|^2\sum_{n\ge2}\left|\binom{3/2}{n}\right|^2<1 .
\end{equation*}
For every $r>|t|^2$ the infinite series diverges by the radius of the binomial series. Thus $\lim_N r_N=|t|^2$. The first lift has the additional slope coordinate $3t/2$, so it is immersed at zero. 

Each composite marked-line map from order $N\ge2$ to the first line vanishes to order one on the lifted curve. Consequently the limiting local logarithm is $-2\log|t|^2$ while $-\log\|s_N\|^2=-\log|t|^2+O_N(1)$. In fact, at any fixed $N\ge2$ the last coefficient gives $G_N\ge-(2-1/(N-1))\log|t|^2+O_N(1)$. Thus the finite-order coefficient $c_N$ is sharp for this local estimate, and so is the uniform coefficient $2$ in~\eqref{eq:radius-poles}. Taking the slope as parameter on $X_1$ instead gives a polynomial graph with bounded coefficients across the cusp.

In a fixed first-order graph chart the base area of the cusp near zero is comparable to~$|t|^2\,i\,dt\wedge d\bar t$. Thus the set where~$e^{-U/2}<r$ has local area comparable to~$r^2$ for small~$r$. The exponent in~\eqref{eq:tail} is already sharp for this local model.

\section{Stokes' formula on a graph}\label{sec:stokes}

Suppose we want to compare two metrics on a compact curve. We can integrate the $\ddc$ of the logarithm of their quotient and obtain zero. We would like to do the same for the Poincar\'e metric on the continuation of a germ. There are two difficulties. The metric depends on all the Taylor coefficients, whereas~\eqref{eq:st0} only applies to smooth functions of finitely many of them. Moreover its density can be large on a graph of small radius.

We keep the notation $\ell,Z,Y_N,\Omega,U$ of Section~\ref{sec:radius} and assume $t_\infty<\infty$. Let $F$ be a Borel function on convergent relative graphs. Moving the centre we regard $F$ as a function on each graph and require it to be smooth there. At marks regular over $X$ put
\[
       \LL F=\frac{\ddc F}{(\pi_{0\ell}|_{\rm graph})^*\omega}.
\]
For the approximation below we make the following uniformity assumption. On $K_M$ take graph disks of radius $8r$, where $r=c_\ell e^{-M/2}$ and $c_\ell$ is sufficiently small as in~\eqref{e:coeff}. We allow a displacement of the centre by at most $r$ from the mark. On the concentric disks of radius $2r$, the values of $F$ and its real derivatives in the graph parameter up to order two are to be uniformly bounded for fixed $M$. This assumption also concerns graphs projecting to a point. On such graphs we do not take the quotient defining $\LL F$.
\begin{lemma}\label{l:stokes}
Suppose~$F$ is such a test, $F\le A U+B$ with~$A\ge0$, and~$\mathcal L F\ge G$ almost everywhere with~$G\in L^1(\mu)$. Then
\begin{equation}\label{eq:stokes}
 \int G\,d\mu\le A e_\ell\,.
\end{equation}
For bounded such~$F$ with integrable~$\mathcal L F$ we have~$\int\mathcal L F\,d\mu=0$.
\end{lemma}

\begin{proof}
Fix $M$. We first explain the measure with respect to which we will approximate $F$. Let~$v$ be the graph velocity on~$Z$ with~$dz(v)=1$ and~$v_1$ its lifted velocity on~$Y_1$. Put~$b=(\pi_{0\ell}^*\omega)(v,\bar v)$ and~$h=\Omega(v_1,\bar v_1)$. On regular marks~$[\Omega]=h/b$. Holomorphicity of the lift gives, for any smooth function $u$ along the graph,
\begin{equation*}
       |\LL u|\,d\mu=\frac{|u_{z\bar z}|}{b}\,d\mu
                    =\frac{|u_{z\bar z}|}{h}\,[\Omega]\,d\mu .
\end{equation*}
Projection to $Z$ bounds $h$ below by a positive constant on the relatively compact charts. Thus even when the projected speed tends to zero, it suffices to approximate $F$ with two graph derivatives in $L^1$ for the finite measure $[\Omega]\mu$.

\emph{Claim.} There are smooth cylinders $f_j$ such that
\begin{equation*}
 f_j\le AM+B+1\ \text{everywhere},\qquad
 \int_{K_M}\bigl(|f_j-F|[\Omega]+|\mathcal L f_j-\mathcal L F|\bigr)d\mu\longrightarrow0\,.
\end{equation*}

Subdivide a finite first-order cover in the graph parameter $z$. We may take the supports of a smooth partition on $Y_1$ in boxes where $|z-z_*|<r$, with $r=c_\ell e^{-M/2}$. For each partition entry $\psi$ the compact set used below is the part of $K_M$ over $\operatorname{supp}\psi$. Choose $c_\ell$ so small that every graph under consideration extends over $|z-z_*|<8r$ in the same chart, and that $r C_\ell e^{M/2}<1/4$ in~\eqref{e:coeff}. This follows by summing the geometric majorant, keeping a fixed margin to the coordinate boundary.

\emph{A fixed point of expansion.} If the graph is given by $y=y(\zeta)$, its value $y(z_*)$ is unchanged when we move the mark $z$. This is equally true of all the derivatives at $z_*$. Their truncations in terms of the jet at $z$ need no longer be constant. We will use the fact that their derivatives are small.
Write the graph as $\sum_{k\ge0}a_k(\zeta-z)^k$, including the position $a_0$. Its coefficients at $z_*$ are
\begin{equation*}
 w_n=\sum_{k\ge n}\binom{k}{n}a_k(z_*-z)^{k-n},\qquad n\ge0.
\end{equation*}
Thus $w=(w_n)$ determines the graph on the common disk and stays fixed when its centre moves. Let $w_{n,L}$ denote the sum through $k=L$. The contact equations $D_z a_k=(k+1)a_{k+1}$ give the exact cancellation
\begin{equation}\label{e:translation}
 D_z w_{n,L}=(L+1)\binom{L}{n}a_{L+1}(z_*-z)^{L-n}.
\end{equation}
For fixed $n$, $w_{n,L}\to w_n$ uniformly on the compact set in the box. The first two derivatives along the graph tend uniformly to zero. Indeed~\eqref{e:translation} and its derivative are bounded by a fixed polynomial in $L$ times $4^{-L}$, with constants allowed to depend on $n,M,\ell$. The sums are holomorphic along each graph.

\emph{Approximation in the transverse variables.}

On the compact image of this part of~$K_M$ under~$w$, let~$F_w$ be the function~$F$ on the graph over~$|\zeta-z_*|\le2r$. Smoothly truncate above, keeping the identity through~$AM+B$ and staying below~$AM+B+1$. The target values and their two derivatives on~$K_M$ are unchanged. Continue to write~$F_w$ for the truncated functions.
The map $w\mapsto F_w$ is Borel into the separable space $C^2$ of the closed smaller disk. Indeed re-expansion at a fixed point is Borel by the convergent Taylor series, and point evaluations of $F_w$ are Borel by hypothesis. Difference quotients give the same assertion for the derivatives on a countable dense subset of the interior. These determine the $C^2$ norm and hence its Borel structure.

Push the restriction of $[\Omega]\mu$ in this box to the compact space of $w$'s. Approximate $F_w$ in $L^1$ for this finite measure, in the $C^2$ norm, by a finite simple function with sample values $F_{w_i}$. This is possible by separability and the uniform bound. 

Take disjoint compact subsets of its level sets losing arbitrarily little measure. Their images under a sufficiently long finite coordinate projection are disjoint, by compactness. Choose smooth cutoffs $\chi_i$ of these coordinates, with disjoint supports, equal to one on the respective images and taking values in $[0,1]$. For a fixed constant $c_0\le AM+B$ the expression
\begin{equation*}
 \sum_i\chi_i(w)F_{w_i}(z)+\Big(1-\sum_i\chi_i(w)\Big)c_0
\end{equation*}
gives the same approximation to arbitrary precision. Differentiating along a graph leaves the cutoffs fixed. Thus even on the discarded set the two derivatives are controlled independently of the steepness of the cutoffs.

\emph{Return to finite order.}
Only now replace the finitely many $w_n$ in the cutoffs by $w_{n,L}$. For fixed cutoffs~\eqref{e:translation} gives uniform convergence with two graph derivatives. The expression remains a convex combination and retains its upper bound. 

On a sufficiently high level the relevant projection of $K_M$ intersected with the partition support is compact in the regular graph chart over $Z$. Use a smooth cutoff equal to one near that compact set, interpolating with $c_0$ outside the chart. Sum with the first-order partition. Its first two graph derivatives are bounded on $K_M$ for fixed $M$ by the bounds on the first three coefficients.

This proves the claim. In each of the chosen boxes we also have convergence of the first graph derivatives in~$L^1(K_M,[\Omega]\mu)$, since the approximation on the common disk was in the~$C^2$ norm. We shall use this in Section~\ref{sec:harm}. Notice that the transverse cutoffs were fixed before the order~$L$ was chosen.

\emph{Removal of the cutoff.} We must use the claim on a fixed $K_M$, while~\eqref{eq:st0} involves the whole tower. Choose $a>A$, $m>0$ and then $M=M(m)$ with $(a-A)M>m+B+1$. Let $\rho$ be a smooth convex approximation of the positive part, vanishing on $(-\infty,0]$, with $0\le\rho'\le1$ and $\rho'=1$ above $1$. The function
\[
                    \rho(f_j-aU_N+m)
\]
extends smoothly by zero across the relative boundary. With $\lambda_{j,N}=\rho'(f_j-aU_N+m)$, convexity and~\eqref{eq:bar} give
\begin{equation*}
 \int\lambda_{j,N}\mathcal L f_j\,d\mu
 \le a\int\lambda_{j,N}\mathcal L U_N\,d\mu
 \le a e_\ell+a C_\ell\int(1-\lambda_{j,N})[\Omega]\,d\mu\,.
\end{equation*}
First let $N\to\infty$, keeping $j$ fixed. The function $\LL f_j$ is integrable since $f_j$ is a smooth cylinder. The resulting multiplier $\rho'(f_j-aU+m)$ vanishes off $K_M$ by the global upper bound for $f_j$.

We may now use the claim. The measures $[\Omega]\mu$ and $\mu$ are equivalent on regular marks. After passing to a subsequence we have $f_j\to F$ almost everywhere on $K_M$. In the first integral we can replace $\LL f_j$ by $\LL F$ at an error tending to zero. Since $\LL F\ge G$, the lower limit is at least
\[
                    \int \rho'(F-aU+m)G\,d\mu .
\]
Here the multiplier still vanishes outside $K_M$ since $F\le AU+B$. The same multiplier occurs in the integral on the right. Let $m\to\infty$ by dominated convergence and then $a\downarrow A$. This proves~\eqref{eq:stokes}. For a bounded test with integrable $\LL F$, apply the inequality to $F$ and $-F$ with $A=0$.
\end{proof}

\section{The uniformizing disk of a germ}\label{sec:uniform}

From now until the end of Section~\ref{sec:prod} we assume that $(X,V)$ is hyperbolic. We denote by $\mathscr D$ the space of directed holomorphic maps $\D\to X$ with the topology of locally uniform convergence, including the constant maps.

By Brody's criterion~\cite{brody}, in the directed form of~\cite[Proposition~2.3]{dem}, hyperbolicity is equivalent to the absence of nonconstant directed entire curves. Equivalently, there is a finite constant $C_X$ such that
\begin{equation}\label{eq:disk}
         |f'(0)|_\omega\le C_X
      \qquad\text{for every directed map } f:\mathbb D\to X.
\end{equation}
We take $C_X$ to be the supremum of these speeds, allowing $+\infty$ when hyperbolicity is not assumed. Local flows of nonvanishing sections of $V$ show that $C_X>0$. Changing the centre in~\eqref{eq:disk} gives $|f'(z)|_\omega\le C_X/(1-|z|^2)$. In particular $\mathscr D$ is compact and metrizable by equicontinuity, compactness of $X$ and convergence of derivatives on smaller coordinate sets. Our normalization of the Poincar\'e form is
\begin{equation*}
 \omega_P=\frac{i}{2\pi}\frac{dz\wedge d\bar z}{(1-|z|^2)^2},\qquad
 \ddc\log\|\partial_z\|_P^2=2\omega_P\,.
\end{equation*}

For an immersed centre we write~$J(f)$ for the pointed image germ, equivalently its infinite regular jet. Every~$J\in\cG$ is realized by a disk of positive initial speed after shrinking the representative. Define
\begin{equation}\label{eq:speed}
 s(J)=\sup\{|f'(0)|_\omega:f\in\mathscr D,\ f'(0)\ne0,\ J(f)=J\}\,.
\end{equation}
Only the germ at the origin is fixed. The disk may have critical points elsewhere. We shall need uniqueness up to rotation, and the fact that the maximizing disk still maximizes after a change of centre.

\subsection{The surface of a germ}
Consider the maps $t\mapsto(t^2,t^3)$ and $t\mapsto(t^2,0)$. In the first example the image becomes smooth after one lift. In the second the image is smooth to begin with, although the parametrization remains ramified at every order. Thus in continuing a germ we should ask at which level its \emph{image} is smooth.

At a given~$J$ take the lifted immersed image germ in~$Z=X_\ell$. Continuing an immersed image germ in $Z$ gives a Riemann surface $\Sigma_\ell$ with an immersion $p:\Sigma_\ell\to Z$. Locally this surface is obtained by moving the centre in an embedded graph disk, identifying equal image germs. The identity theorem gives the transition maps, and finite jets separate different germs, so the resulting surface is Hausdorff. 

For second countability, take a countable atlas and planar graph domains with rational centres and radii. For each chart, parameter and domain, distinct graphs give disjoint open sets of germs. Each graph meets at most countably many members of each such family. Finite chains from one graph therefore give a countable cover of its component.

Its immersion is tangent to~$V_\ell$ by continuation, and the projection to~$X$ is nonconstant and directed. At any point where that projection is immersed, the contact equations identify the germ upstairs with the successive tangent lifts of the projected germ.
The tangent lift of an immersed germ is immersed, and projection recovers the original germ. It gives an injective holomorphic map of connected surfaces~$\Sigma_\ell\to\Sigma_{\ell+1}$, hence an open embedding. The projections to~$X$ agree. 

Their increasing union~$\Sigma_\infty$ is a Riemann surface. Any two points have disjoint neighbourhoods in some common stage and the union of countably many countable bases is a base. The nonconstant directed projection~$p\colon\Sigma_\infty\to X$ forces disk uniformization. A plane or sphere cover would furnish a nonconstant entire directed curve.

\begin{lemma}\label{l:cover}
The supremum in~\eqref{eq:speed} is achieved by the projection of the universal covering disk of~$\Sigma_\infty$ centred at~$J$, uniquely up to rotations of the source. It remains extremal after recentering at any regular point of the projection. Every competing disk lifts holomorphically to~$\Sigma_\infty$.
\end{lemma}
\begin{proof}
The projected covering is a competitor. Take any competing~$f\colon\D\to X$ and restrict it to~$|z|<r<1$. There are finitely many critical points in~$|z|\le r$. At a sufficiently high common level the \emph{image germ} at each of them is smooth, even if the parametrization remains ramified.

To see this locally, let~$m$ be the least positive order of the coordinate differences at the point, and take a local parameter with one coordinate~$x=t^m$. If every exponent of every coordinate is divisible by~$m$, the image is a graph in~$x$. Otherwise a coordinate~$y$ contains a nonzero term~$t^{am+b}$ with~$0<b<m$. While the least order remains~$m$, the slope chart with denominator~$dx$ remains available. The~$a$th lift then has the holomorphic coordinate function~$(d/dx)^a y$ from the ambient tower, with a nonzero coefficient at~$t^b$. Thus the least order must drop at or before this stage. Induction proves the assertion. Smooth image germs stay smooth under further lifting.

The lifted disk now maps holomorphically to the corresponding surface of germs. Locally this map just records the parameter of a smooth image graph, including at a branched point. These maps agree by equality of the image germs, and the centre fixes the component. As the radius increases, the resulting lifts to the union agree near zero and hence on overlaps. We obtain a holomorphic lift on~$\D$.

Lift once more to the universal cover and apply Schwarz's lemma at zero. Equality forces a rotation. The regular locus of the projection on~$\Sigma_\infty$ is connected, since the critical set is discrete. A path in this locus projects to a continuation by immersed germs, and lifting the projected germs recovers the path. Thus rechoosing a regular point as origin gives the same surface. This proves the recentering assertion.
\end{proof}

\subsection{Measurability and finite jets}
The map~$J(f)$ is continuous where~$f'(0)\ne0$. For any compact family~$K\subset\mathscr D$ the supremum in~\eqref{eq:speed} restricted to~$K$, taken as zero on empty fibres, is upper semicontinuous. Indeed each positive superlevel set is a compact image. In particular~$s$ is Borel.

We next choose the rotation of the covering disk measurably. Cover $X_1$ by compact chart sets $K_j$, each with a coordinate $z_j$ on $X$ whose differential is nonzero on the marked line. On $K_j\setminus\bigcup_{h<j}K_h$ choose the unique extremal disk $f_J$ with $(z_j\circ f_J)'(0)$ real and positive.

Let $F$ be a closed family of disks. Maximize the speed in $F$ among disks with the given germ and nonnegative real coordinate derivative. To test a positive speed threshold we impose the first-mark condition over \emph{all} of $K_j$ so that the test set is compact. This restricted speed is Borel. On the indicated Borel piece it equals $s(J)>0$ precisely when $f_J\in F$. This proves that $J\mapsto f_J$ is Borel.

Prescribing only the first~$k$ marks gives speeds~$s_k$ with~$s_k\downarrow s$ on~$\cG$. A subsequence of maximizing disks converges to a disk with positive speed realizing every mark. In the other direction the Poincar\'e norms on~$\Sigma_\ell$ decrease to the norm on the union. One inequality follows from Schwarz--Pick. For the other, restrict a covering disk of the union to radius~$r<1$. Its closed subdisk has image inside one stage, and Schwarz--Pick there gives the other inequality as~$r\uparrow1$. At the marked point the ratio of the limiting Poincar\'e form to base area is~$s(J)^{-2}$.

\subsection{The upper bound on Poincar\'e area}
We can now apply Stokes' formula. On a compact immersed curve the integral of the curvature of the dual marked line is twice the Poincar\'e area. For a compatible system we first obtain one inequality. The choice of the starting level in Proposition~\ref{prop:radius} will be used to remove the error in this inequality.

\begin{proposition}\label{p:upper}
For a compatible system with~$t_\infty<\infty$ and trace probability~$\mu$,
\begin{equation}\label{eq:up}
 2\int_{\cG}s^{-2}\,d\mu\le t_\infty\,.
\end{equation}
\end{proposition}

\begin{proof}
Start at an arbitrary~$\ell$ and take a smooth reference norm on~$TZ$ with resulting dual tautological curvature~$\theta$ on~$Y_1$. On an immersed graph in~$Z$ with nonconstant projection write
\begin{equation*}
 \Lambda=\frac{\|\cdot\|_{P,\infty}^2}{\|\cdot\|_0^2}\,,\qquad
 F_\epsilon=\log(\Lambda+\epsilon)\,,\qquad 0<\epsilon<1\,,
\end{equation*}
where the numerator is the metric of the union restricted to the graph and the denominator is the graph norm induced from~$Z$. Such a graph occurs in the construction of the union by starting from any nearby regular projected point. For graphs projecting to a point put~$\Lambda=0$. 

On regular marks, for a graph parametrization~$p$ and~$q=\pi_{0\ell}$, one has~$\Lambda=\|(q\circ p)'\|_\omega^2/(s^2\|p'\|_0^2)$. At isolated critical points use the continuous extension along the graph. This is Borel by taking the limit through a fixed sequence of sufficiently small nonzero coordinate increments in countably many graph boxes. Constancy of the projected germ is tested on its Taylor coefficients.

A disk of graph radius~$c_\ell e^{-U/2}$ maps holomorphically into the union. Schwarz's lemma bounds its central Poincar\'e density by~$C_\ell e^U$. Its reference speed is bounded below since the parameter is a coordinate. Consequently~$F_\epsilon\le U+C_\ell$ with a new additive constant. 

On the boxes of Section~\ref{sec:stokes}, lift the larger graph disk to the covering disk with its centre at zero. For the lift~$a$, the Poincar\'e density is~$|a'|^2/(1-|a|^2)^2$. Schwarz's lemma and Cauchy's estimates bound this density and two derivatives on the smaller disks. The squared reference speed is bounded below and has bounded derivatives there. This verifies the test requirements for fixed~$M,\epsilon$.

On regular marks the curvature of the Poincar\'e metric and convex composition give
\begin{equation*}
 \LL\log\Lambda=2s^{-2}-[\theta],\qquad
 \LL F_\epsilon\ge\frac{\Lambda}{\Lambda+\epsilon}(2s^{-2}-[\theta])\,.
\end{equation*}
Apply Lemma~\ref{l:stokes} with~$A=1$, first replacing~$2s^{-2}$ in the lower bound by its minimum with a constant. Remove the minimum and let~$\epsilon\downarrow0$, using monotone convergence for the area and dominated convergence for~$[\theta]$. Since~$\int[\theta]\,d\mu=t_{\ell+1}$, the result is
\begin{equation*}
 2\int s^{-2}\,d\mu\le t_{\ell+1}+2(t_\infty-t_{\ell+1})\,.
\end{equation*}
The integral on the left uses the metric of the union and is independent of $\ell$. Letting $\ell\to\infty$ proves the assertion.
\end{proof}

\section{Stationary measures on the space of disks}\label{sec:stationary}

Let us return to a smooth compact directed curve $C$ in $X$. If we average with respect to the area induced by $\omega$, we obtain the trace probability of its lifts. If instead we use Poincar\'e area, the integral of a function on $C$ is unchanged upon replacing the function at every point by its mean on the hyperbolic circle of fixed radius about a lift of that point to the covering disk. The passage from the first measure to the second amounts, up to normalization, to division by the squared speed of the covering disk.

For a compatible system Proposition~\ref{p:upper} permits exactly this change of measure. To make sense of the circle averages we keep track of the covering disk, including the choice of a rotation at the origin.

\subsection{Radial averaging}
Let $K$ denote the group of rotations of $\D$, endowed with its probability Haar measure. Given $f\in\mathscr D$, we choose a point uniformly on $|z|=r$, move the origin to this point and choose a new initial direction uniformly. More precisely, for $a_r(z)=(z+r)/(1+rz)$, $0\le r<1$, put
\begin{equation}\label{eq:recenter}
 T_r b(f)=\int_{K\times K} b(f\circ k_1\circ a_r\circ k_2)\,dk_1\,dk_2\,.
\end{equation}
A finite positive measure~$m$ on~$\mathscr D$ is \emph{stationary} if~$\int T_r b\,dm=\int b\,dm$ for every continuous~$b$ and every~$r$. Equivalently one can use bounded Borel tests. At~$r=0$ this includes rotation invariance.  

Write~$g_0(f)=|f'(0)|_\omega^2$. A disk is extremal here when~$g_0(f)>0$ and~$\sqrt{g_0(f)}=s(J(f))$.

\begin{theorem}[Uniformization and reconstruction]\label{thm:station}
Suppose~$C_X<\infty$. The compatible systems of finite limiting degree are in affine bijection with the stationary finite measures carried by extremal disks and satisfying~$\int g_0\,dm=1$. The correspondence is
\begin{equation}\label{eq:weight}
 dm=\int_{\cG}\left(\int_K\delta_{f_J\circ k}\,dk\right)
                      \frac{d\mu(J)}{s(J)^2}\,,\qquad
 \mu=J_*(g_0m)\,.
\end{equation}
In particular
\begin{equation}\label{eq:GB}
 t_\infty=2m(\mathscr D)=2\int_{\cG}\frac{d\mu(J)}{s(J)^2}\,.
\end{equation}
More generally, every finite stationary measure~$m$ on the space of all disks gives currents compatible under projection, of base mass~$\int g_0\,dm$ and degrees at most~$2m(\mathscr D)$. If the base mass is positive, division by it gives a compatible system.
\end{theorem}

The normalization in the theorem fixes the integral of $g_0$. The total mass of $m$ is then determined by the degree. We prove the two assertions together. Starting with currents gives one inequality in~\eqref{eq:GB} by Proposition~\ref{p:upper}. We obtain the other one by constructing the lifted currents of a stationary measure.

\subsection{From currents to disks}
Put $\nu=s^{-2}\mu$. We have to prove that $\nu$ is preserved by circle averages on the continued surfaces. We first average with respect to a smooth radial density. This allows us to apply Lemma~\ref{l:stokes} even when the function being averaged is only Borel.

Let $b$ be a bounded Borel function on $\cG$ and let $\psi(|z|^2)$ be smooth with compact support in $\D$. Put
\begin{equation*}
 A_\psi b(J)=\int_\D\psi(|z|^2)b(J_z(f_J))\,\omega_P(z)\,,
\end{equation*}
where~$J_z$ is the image germ at~$z$ and the integrand is set to zero at critical points. These are isolated. Phase independence and measurability follow from Lemma~\ref{l:cover} and the Borel choice made above.

On the covering disk the value at a new centre~$u$ is obtained by replacing~$|z|^2$ in the kernel by~$|(z-u)/(1-\bar u z)|^2$. This follows by recentering and invariance of~$\omega_P$. Thus the function is smooth along the surface, even across a critical point by extension. 

Its first two derivatives at the origin of any centred covering coordinate are bounded in terms of~$\psi$ and~$\|b\|_\infty$, by differentiation of the kernel on a common compact subdisk. In a base graph box, lifting the graph disk to~$\D$ and applying Cauchy estimates proves the uniform bounds of Lemma~\ref{l:stokes} at~$\ell=0$.

Write~$\Delta_P=\ddc/\omega_P$ on the disk. In the variable~$t=|z|^2$ the radial operator is~$\Delta_P\psi=(1-t)^2(t\psi')'$. For a kernel depending on the distance between two points its Laplacians in the two variables agree, by disk isometries interchanging the points. We obtain
\begin{equation*}
 \LL A_\psi b=s^{-2}A_{\Delta_P\psi}b,\qquad
 \int A_{\Delta_P\psi}b\,d\nu=0\,.
\end{equation*}
Indeed the first expression is integrable since~$\nu$ is finite, so bounded Stokes applies. 

Every smooth compactly supported radial function~$\eta$ of integral zero for~$\omega_P$ is~$\Delta_P\psi$ for such a kernel. One may take
\begin{equation*}
 \psi(t)=-\int_t^1\frac1x\int_0^x\frac{\eta(y)}{(1-y)^2}\,dy\,dx\,.
\end{equation*}
This is smooth at zero and vanishes near one. Hence all smooth radial probability kernels give the same integral against~$\nu$. For continuous cylinders~$b$, an approximate identity at zero gives this integral as~$\int b\,d\nu$. Cylinders determine measures on~$\cJ$, and both measures are carried by~$\cG$. We conclude that
\begin{equation}\label{eq:radial}
 \int A_\psi b\,d\nu=\int b\,d\nu
\end{equation}
for every bounded Borel~$b$ and smooth radial probability kernel~$\psi$.

It remains to pass from germs to disks and from smooth densities to circles. Define $m$ by~\eqref{eq:weight}. Given a continuous function $B$ on $\mathscr D$, apply~\eqref{eq:radial} to
\[
                     b(J)=\int_K B(f_J\circ k)\,dk .
\]
By Lemma~\ref{l:cover}, at every regular new centre this is the rotation average of the recentered disk. Thus $m$ is invariant under smooth radial averages of $T_r$. Approximating a circle by smooth annuli gives the assertion for every $r$, since $r\mapsto\int T_rB\,dm$ is continuous. Finally $g_0(f_J)=s(J)^2$, so $\int g_0\,dm=\mu(\cG)=1$.

\subsection{From disks to currents}
Conversely, let $m$ be any finite stationary measure on $\mathscr D$. For a form $\alpha$ on $X_i$ the natural candidate for $R_i(\alpha)$ is the integral with respect to $m$ of $(f_i^*\alpha/\omega_P)(0)$. At order zero this expression is bounded by the disk estimate. At higher orders the derivatives of the lifts need no longer be bounded. We first prove the integrability required to define the currents.

The restrictions of $m$ to constant and nonconstant maps are stationary since both sets are invariant under reparametrization. The constant maps contribute zero base mass and we discard them. We continue to write $m$ for the remaining measure. It gives zero mass to disks with a critical centre. Indeed, on each nonconstant disk the critical points are isolated, so that a smooth radial average assigns them measure zero. We can therefore evaluate the jets at regular centres almost everywhere.

For a nonconstant disk let~$f_i$ be its successive tangent lifts, holomorphic everywhere by dividing out common zeros of derivatives. Fix Hermitian forms~$\omega_i$ on~$X_i$, starting with~$\omega_0=\omega$. Define on its source
\begin{equation*}
 g_i(z)=\frac{f_i^*\omega_i}{\omega_P}(z),\qquad
 B_{i+1}(z)=\frac{f_{i+1}^*\theta_{i+1}^0}{\omega_P}(z)\,,
\end{equation*}
where~$\theta_{i+1}^0$ is the curvature of~$u_{i+1}$ induced by~$\omega_i$. The quantities at zero are rotation-invariant Borel functions on regular disks. At other regular points they are exactly the corresponding functions of recentered disks. Positivity on the fibres and compactness give
\begin{equation}\label{eq:positive}
 B_{i+1}\ge c_i g_{i+1}-C_i g_i\,,\qquad c_i>0\,.
\end{equation}

\emph{Integrated Jensen formula.} Let~$H$ be a rotation-invariant Borel integrable function of the disk whose recentered values extend smoothly as a function of~$z$ across the critical points. Use~$\Delta_P H$ for its disk Laplacian evaluated at the origin. If~$(\Delta_P H)^-$ is integrable for~$m$, then
\begin{equation}\label{eq:jen}
 \Delta_P H\in L^1(m),\qquad \int\Delta_P H\,dm=0\,.
\end{equation}
Indeed average the disk Jensen formula with a nonnegative smooth radial probability kernel~$\psi$. The averaged value of~$H$ minus its value at the centre is
\begin{equation*}
 \int_\D G(|z|^2)\Delta_P H(z)\,\omega_P(z),\qquad
 G(t)=\int_t^1\log(y/t)\,\psi(y)\frac{dy}{(1-y)^2}\,.
\end{equation*}
This follows also by twice integrating the radial operator above. The kernel~$G$ is nonnegative, with finite positive mass and at most a logarithmic pole. 

Stationarity at every radius and Tonelli apply to each sign separately, including for this kernel. The left side integrates to zero, and the negative part on the right has finite integral. This proves~\eqref{eq:jen}.

\emph{The areas of the successive lifts.} We will apply~\eqref{eq:jen} twice to the same function. The first application bounds the area at the next level. Once this area is known to be finite we can let the regularization parameter tend to zero in the curvature integral.

We have $g_0\in L^1(m)$ by~\eqref{eq:disk}. Suppose $g_i\in L^1(m)$ and put $H=\log(g_i+\epsilon)$ for $\epsilon>0$. This function is integrable and smooth along the disk. Off the critical points we have
\begin{equation*}
 \Delta_P\log g_i=B_{i+1}-2,\qquad
 \Delta_P H\ge\frac{g_i}{g_i+\epsilon}(B_{i+1}-2)\,.
\end{equation*}
The first identity uses the frame~$f_i'$ of the line marked by~$f_{i+1}$. By~\eqref{eq:positive} the negative part is bounded by~$C_i g_i+2$. Applying~\eqref{eq:jen} gives
\begin{equation*}
 c_i\int\frac{g_i}{g_i+\epsilon}g_{i+1}\,dm
 \le C_i\int g_i\,dm+2m(\mathscr D)\,.
\end{equation*}
As $g_i>0$ at regular centres, monotone convergence gives $g_{i+1}\in L^1(m)$. In particular $|B_{i+1}|\le C'_i g_{i+1}$ is integrable. Applying~\eqref{eq:jen} with the original lower bound $\frac{g_i}{g_i+\epsilon}(B_{i+1}-2)$ and letting $\epsilon\downarrow0$, we obtain
\begin{equation}\label{eq:diskdegree}
 \int B_{i+1}\,dm\le 2m(\mathscr D)\quad\text{for all }i\ge0\,.
\end{equation}

For smooth forms on~$X_i$ set
\begin{equation}\label{eq:construct}
 R_i(\alpha)=\int_{\mathscr D}\frac{f_i^*\alpha}{\omega_P}(0)\,dm(f)\,.
\end{equation}
The area bounds give finite positive currents. They are directed, compatible under projection and carried by regular marks. For smooth~$u$ on~$X_i$, use~\eqref{eq:jen} on~$u\circ f_i$ with Laplacian bounded in modulus by~$C g_i$. This proves~$\ddc R_i=0$. The base mass and degree bounds are precisely the asserted ones.

\subsection{The degree and the Poincar\'e area}
For the measure obtained from a compatible system,~\eqref{eq:construct} recovers that system by~\eqref{eq:st0}, since the new trace probability is~$J_*(g_0m)=\mu$. The inequalities~\eqref{eq:up} and~\eqref{eq:diskdegree} give
\begin{equation*}
 2m(\mathscr D)\le t_\infty\le 2m(\mathscr D)\,.
\end{equation*}
Conversely, a stationary measure carried by extremal disks with unit base mass is recovered by~\eqref{eq:weight}. Indeed~$g_0=s^2$ there, and averaging a function over the source rotations depends only on the germ by Lemma~\ref{l:cover}. Rotation invariance preserves its integral. This proves Theorem~\ref{thm:station}.

\section{Closed currents and automorphisms of the disk}\label{sec:harm}

In the proof of Theorem~\ref{thm:station} we used $\ddc$-closedness only. We would now like to know which measures correspond to $d$-closed currents. Locally the difference is particularly simple. On a fixed graph the first condition gives a harmonic density, while the second forces this density to be constant. We give the argument, since in our setting the family of graphs itself has to be obtained from the current (cf.~\cite{garnett,dns} for harmonic measures on laminations).

Fix a compatible system of finite limiting degree. In a base chart $(z,y)$ let $W$ be a compact family of directed holomorphic graphs $y=w(z)$ on a planar disk $D^+$, with images in a fixed compact subset of the chart. We use the topology of locally uniform convergence. For a smaller disk $D\Subset D^+$ consider
\[
     W\times D\longrightarrow\cJ,\qquad (w,z)\longmapsto J(w,z).
\]
The map is continuous. Two graphs defining the same germ coincide by the identity theorem, so the map is injective and has Borel inverse on its image by compact exhaustion. We call this image a graph box. Put $dA=(i/2\pi)dz\wedge d\bar z$ and write $\omega|_w=b_w(z)dA$.

\begin{proposition}\label{p:dis}
On this box the trace probability has the form
\begin{equation*}
 d\mu=h_w(z)b_w(z)\,dA(z)\,d\tau(w)\,,
\end{equation*}
where~$\tau$ is a finite transverse measure and~$h_w$ is positive harmonic on~$D$ for~$\tau$-almost every~$w$.
\end{proposition}

\begin{proof}
For bounded real Borel~$\chi$ on~$W$ and~$\varphi\in C^\infty_c(D,\R)$, set~$F(J(w,z))=\chi(w)\varphi(z)$, zero elsewhere. This is a bounded test of Lemma~\ref{l:stokes} at~$\ell=0$. Along a matching graph the transverse factor is constant. 

To check the extension, if marks from the support in the~$z$ variable approach a point on one immersed graph disk, compactness of~$W$ gives a limiting graph there. Its germ agrees with that disk by convergence of all jets and the identity theorem. Near that point the disk therefore stays on this same graph. This also proves smoothness along the graph at any such limit. On the compact part over~$\operatorname{supp}\varphi$, the derivatives in other graph parameters used on~$K_M$ are uniformly bounded by the graph estimates and the chain rule. We have~$\mathcal L F=\chi(w)\varphi_{z\bar z}/b_w(z)$ in the box and zero elsewhere. This is bounded since~$b_w$ is bounded below.

By the disintegration theorem for finite measures on standard Borel spaces, disintegrate~$b_w^{-1}\mu$ on the box over its projection~$\tau$ to~$W$. Lemma~\ref{l:stokes} says that almost every conditional probability annihilates~$\varphi_{z\bar z}$, first for a countable dense family and then for every test function. Weyl's lemma gives harmonic densities, positive by the minimum principle.
\end{proof}

\subsection{Restriction to families of germs}
A Borel set~$E\subset\cG$ is saturated if changing the centre to any regular point of the continued surface preserves membership. Then the restriction of~$\mu$ to~$E$, if nonzero, produces another compatible system after division by~$\mu(E)$. In fact the corresponding set of extremal disks is preserved by recentering except at critical centres. For a fixed radius these centres have angular measure zero. Restrict~\eqref{eq:weight} to that set and use~\eqref{eq:construct}. This also proves that an extreme point of the convex set of normalized systems of finite degree gives every such set measure zero or one.

\subsection{Closed currents and changes of frame}

Recall that a rotation of the uniformizing disk amounts to the choice of a unit tangent vector at the centre for the Poincar\'e metric. When $h_w$ is constant, the conditional measure on such frames will be Poincar\'e area times uniform angle. This is the reason for the appearance of the full automorphism group in the following statement.

\begin{theorem}\label{thm:haar}
Under the correspondence of Theorem~\ref{thm:station}, the currents~$R_i$ are all $d$-closed if and only if~$m$ is invariant under precomposition by every element of~$\Aut(\D)$. More generally any finite invariant measure on the space of all disks produces closed currents by~\eqref{eq:construct}.
\end{theorem}

\begin{proof}
\emph{The first derivatives.}
Suppose all currents are closed. We claim that the densities~$h_w$ in Proposition~\ref{p:dis} are constant. Take the same test~$F$ as in its proof and a smooth one-form~$\alpha$ on~$X$. We first justify
\begin{equation}\label{eq:first-stokes}
             \int [d(F\alpha)]\,d\mu=0\,,
\end{equation}
where we differentiate along the graph. For a two-form the brackets use its restriction to the marked complex line, divided by base area.

Use~$\ell=0$ in Section~\ref{sec:radius}. Take~$0\le\chi\le1$ smooth and nonincreasing, equal to one up to~$1$ and zero from~$2$ on. For~$M\ge1$ put~$\rho_N=\chi(U_N/M)$. We have
\begin{equation}\label{eq:energy-cut}
 \int \left[\frac{i}{2\pi}\partial\rho_N\wedge\bar\partial\rho_N\right]\,d\mu
 \le C/M\,.
\end{equation}
Indeed take~$\Phi'_M(u)=\chi(u/M)$. Both~$\rho_N$ and~$\Phi_M(U_N)$ extend smoothly across the boundary, since~$U_N$ tends to infinity there. Expand~$\int\LL\Phi_M(U_N)\,d\mu=0$. As~$|\chi'|^2\le-\|\chi'\|_\infty\chi'$, the left side of~\eqref{eq:energy-cut} is bounded by
\begin{equation*}
 \frac{\|\chi'\|_\infty}{M}\int\rho_N\LL U_N\,d\mu
 \le \frac{\|\chi'\|_\infty}{M}\left(e_0+C\int[\Omega]\,d\mu\right)
\end{equation*}
by~\eqref{eq:bar}.

Approximate~$F$ on~$K_{2M}$ as in Lemma~\ref{l:stokes}, now truncating the sample functions on both sides so that~$|f_j|\le\|F\|_\infty+1$. The same construction gives
\begin{equation*}
 \int_{K_{2M}}\big|[d((f_j-F)\alpha)]\big|\,d\mu\longrightarrow0\,.
\end{equation*}
Indeed the approximation there controls first derivatives in the graph parameter as well. In the base graph charts the speed for~$dz=1$ is bounded above and below, and the coefficients of~$\alpha,d\alpha$ on the graphs are bounded. 

Apply closedness at a common finite level to~$d(\rho_N f_j\alpha)$. By Cauchy--Schwarz and~\eqref{eq:energy-cut} the term with~$d\rho_N$ has integral of absolute value at most~$C_\alpha(\|F\|_\infty+1)M^{-1/2}$. In the other term let~$N\to\infty$ at fixed~$j$, using integrability for the fixed smooth cylinder. The resulting cutoff is supported on~$K_{2M}$. Let~$j\to\infty$, then~$M\to\infty$. The graph derivative in~\eqref{eq:first-stokes} is bounded for this box test, which proves the identity. 

Choose~$\alpha$ equal to~$dz$ or~$d\bar z$ near the compact support in the chart. Disintegration with arbitrary transverse factors shows that both distributional first derivatives of~$h_w$ vanish almost everywhere transversally. Thus~$h_w$ is constant.

\emph{Local invariance.}
Above the same box use coordinates~$(w,z,\theta)$ on extremal disks, where~$\theta$ is the argument of the initial derivative in the graph coordinate. These are Borel coordinates with Borel inverse by the choice of~$f_J$ in Section~\ref{sec:uniform}. By~\eqref{eq:weight}, absorbing the constant~$h_w$ into the transverse measure, the conditional volume in~$(z,\theta)$ is
\begin{equation*}
       s(J(w,z))^{-2}b_w(z)\,dA(z)\,\frac{d\theta}{2\pi}\,.
\end{equation*}
The first factor including~$dA$ is Poincar\'e area on the continued surface restricted to the graph. Fix~$w$ and lift the simply connected graph plaque to the covering disk. It embeds there, since distinct graph points have different base points. 

Let us check that these coordinates introduce no multiplicity. If two regular points of the continued surface give the same base germ, pass to a common finite stage. The contact equations give the same lifted image germ there, so the points coincide. 

A frame on this lifted plaque corresponds to the unique disk automorphism sending the standard frame at zero to that frame. In these coordinates the displayed volume is a restriction of Haar measure on~$\Aut(\D)$. Indeed it is the product of invariant area and uniform angle, hence left invariant, and~$\mathrm{PSL}_2(\R)$ is unimodular. 

Along a path of changes of centre staying on the plaque the frame changes by right multiplication, by uniqueness of path lifting. It follows that the volume of any Borel family following this path within the plaque is preserved. The lift was used to verify equality for one~$w$ at a time. Both families of disks are Borel before taking conditional measures.

\emph{Passage between boxes.}
It suffices to treat the translations~$b_t=a_{\tanh t}$ for~$0\le t\le T$, since~$m$ is rotation invariant and rotations and these translations generate the group. For almost every initial disk the path~$f\circ b_t$ has regular centre for the whole interval. In fact for each regular initial disk almost every rotation avoids its discrete set of critical points along the radial segment. Apply Fubini and rotation invariance.

Choose countably many graph boxes as above, using a countable atlas, rational parameter disks and compact coordinate bounds on the larger disks. The families of all directed graphs with such bounds are compact by normality, and every~$J\in\cG$ lies in a plaque containing a neighbourhood of~$J$ along its graph. Each regular path therefore breaks into finitely many segments on single plaques, with interior division times rational. There are countably many choices of subdivisions and boxes. 

To see measurability, on each segment require the speed to be at least~$1/j$, the parameter to lie in a chosen smaller closed subdisk and the marks to lie on the same graph as at the initial time of that segment. Testing on a countable dense set including the endpoints suffices by continuity and compactness. The countable choices cover all regular paths. 

Partition by the first admissible choice. On each part iterate local invariance, using that time translation is a homeomorphism of the ambient disk space. Summing proves preservation on this full measure set, hence on the entire space by finiteness.

\emph{The converse.}
Let~$m$ be invariant. Discard constant disks. For a smooth one-form~$\alpha$ on~$X_i$, average~$f_i^*\alpha$ and~$f_i^*d\alpha$ over~$m$ on the source disk. For measurability we can set coefficients to zero on critical pairs. They form a discrete set on each disk, and for each fixed source point the exceptional disks have measure zero by invariance. Their omission leaves the integrals unchanged. 

The norms of the pulled-back forms for the Poincar\'e metric are bounded by constants times~$\sqrt{g_i}$ and~$g_i$, respectively. By invariance the area bounds in Section~\ref{sec:stationary} hold at every source point, so these averages commute with~$d$ in distributions by Fubini. The first average vanishes by isotropy at every point. The second is an invariant multiple of~$\omega_P$ and must therefore vanish as well. Its coefficient is~$R_i(d\alpha)$ by~\eqref{eq:construct}.
\end{proof}

\section{Logarithmic averages and products}\label{sec:prod}

Suppose that a system is the average of two different compatible systems. We cannot in general expect to recover it by following a single disk. For example, take the normalized lifts of two distinct fibres of a product of hyperbolic curves, with the distribution tangent to the fibres. Every directed disk stays in just one fibre. We will show that for an extreme system of finite degree a single disk suffices, even if we want convergence at every order.

We also consider the least possible limiting degree. For each of the two closure conditions we will express it in terms of the mean squared speed of disks.

For either~$P=\ddc$ or~$P=d$, put
\begin{equation*}
 H_P=\inf\{t_\infty(R):R\text{ is a compatible system with } PR_i=0\}\,.
\end{equation*}
The infimum of an empty set is~$+\infty$. Continue to assume hyperbolicity. Write~$\cS_{\ddc}$ for the stationary probability measures on~$\mathscr D$ and~$\cS_d$ for those invariant under all disk automorphisms. Both sets are compact and convex in the weak topology since the operators on test functions preserve continuity. Both contain the point masses at constant disks.

\subsection{Averages with a varying disk}
The choice of weight matters when the centre moves. For foliations by hyperbolic surfaces Matsumoto gives an example where ordinary ball averages have a nonharmonic limit, and proves harmonicity for suitable weighted limits~\cite[Theorems~2.1, 3.1 and Proposition~3.3]{mat}. We use the Green kernel of~\cite{dns} on the space of directed disks. Both the disk and its centre may vary with the radius. Put
\begin{equation*}
 L_r=-\log(1-r^2),\qquad G_r(z)=\max\{0,\log(r^2/|z|^2)\}\qquad(0<r<1).
\end{equation*}
The kernel has mass~$L_r$ against~$\omega_P$, since
\begin{equation*}
 \int_0^{r^2}\frac{\log(r^2/t)}{(1-t)^2}\,dt
     =\int_0^{r^2}\frac{dt}{1-t}=L_r\,.
\end{equation*}
Write~$a_z(\xi)=(\xi+z)/(1+\bar z\xi)$. Let~$m_{r,f}$ be the law of~$f\circ a_z\circ k$, where~$z$ has law~$G_r\omega_P/L_r$ and~$k$ is an independent uniform rotation.

\begin{lemma}\label{lem:green}
For~$r\to1$ and arbitrary~$f=f_r\in\mathscr D$, every weak limit of~$m_{r,f}$ is stationary. For~$B$ continuous on~$\mathscr D$,
\begin{equation}\label{eq:green-limit}
 \max_{m\in\cS_{\ddc}}\int B\,dm
 =\lim_{r\to1}\max_f\int B\,dm_{r,f}
 =\inf_{0<r<1}\max_f\int B\,dm_{r,f}\,.
\end{equation}
\end{lemma}
\begin{proof}
Every such limit is rotation invariant. Average~$B$ over rotations and denote the result by~$b$. For~$\psi$ smooth radial of compact support let
\begin{equation*}
 A_\psi b(f)=\int_{\D}\psi(|z|^2)b(f\circ a_z)\,\omega_P(z).
\end{equation*}
This is continuous even at constant disks. As in Section~\ref{sec:stationary}, changing the centre moves the kernel by an isometry. Thus~$u\mapsto A_\psi b(f\circ a_u)$ is smooth with Laplacian~$A_{\Delta_P\psi}b(f\circ a_u)$. Jensen's formula gives
\begin{equation*}
 \left|\int A_{\Delta_P\psi} b\,dm_{r,f}\right|
  =\frac{\left|T_r(A_\psi b)(f)-A_\psi b(f)\right|}{L_r}
  \le\frac{2\|A_\psi b\|_\infty}{L_r}.
\end{equation*}
It follows that any limit annihilates all these functions. The radial primitive used to prove~\eqref{eq:radial} shows that all smooth radial probability kernels have the same integral against the limit. Approximation first at zero and then on each circle gives stationarity.

For fixed~$r$, the law~$m_{r,f}$ depends continuously on~$f$ and is a mixture of the recentering laws in~\eqref{eq:recenter}. Integrating it over any stationary probability gives back that probability. Thus the middle maximum in~\eqref{eq:green-limit} is bounded below for every~$r$ by the left side. Compactness and the first assertion give the upper bound in the limit.
\end{proof}

\subsection{One disk at all orders}
We now keep $f$ fixed and let $r$ tend to one. In order to recover a current at level $i$ we must test $m_{r,f}$ against functions of the form
\[
             B(f)=\frac{f_i^*\alpha}{\omega_P}(0),
\]
where $\alpha$ is a smooth $(1,1)$-form on $X_i$. Weak convergence alone would be insufficient since these functions can be unbounded. The area estimates of Section~\ref{sec:stationary} give precisely their integrability. We will therefore need a pointwise convergence theorem for integrable functions.

Write
\begin{equation*}
      \mathcal B_r B(f)=\int B\,dm_{r,f}, \qquad
      \mathcal U_r B=L_r\mathcal B_r B.
\end{equation*}
For an extremal harmonic current of finite Poincar\'e mass on a compact lamination with isolated singularities, Dinh, Nguy\^en and Sibony prove almost sure convergence of logarithmic averages of measures and currents under the hypotheses of~\cite[Theorems~7.1 and~7.7]{dns}. See also their Remark~7.6 for nonextremal currents. They compare these averages with heat averages. We will compare the averages with the iterates of a single operator $T_a$ on $\mathscr D$, keeping the step length $a$ fixed.

\begin{proposition}\label{p:pointwise}
For a stationary probability~$m$ on~$\mathscr D$ and~$B\in L^1(m)$, the averages~$\mathcal B_r B$ converge almost everywhere as~$r\to1$. The limit has integral~$\int B\,dm$. If~$m$ is an extreme point of~$\cS_{\ddc}$, the limit equals~$\int B\,dm$ almost everywhere.
\end{proposition}
\begin{proof}
The reason for considering $T_a$ is Jensen's formula. The change in the circle mean of a function in one step is a logarithmic integral of its Laplacian. Adding these changes over $n$ steps will give a single such integral with a random outer radius. It will be enough to control the fluctuation of $L_r$ at this radius.

\emph{The walk.}
Fix~$0<a<1$, put~$T=T_a$, and let~$h_n$ be a product of~$n$ independent automorphisms distributed as in~\eqref{eq:recenter} with radius~$a$, multiplying on the right and starting at the identity. Put~$R_n=|h_n(0)|$ and~$L_0=0$. We claim that
\begin{equation}\label{eq:walk}
   \sum_{j=0}^{n-1}T^j\mathcal U_a B(f)
        =\E\,\mathcal U_{R_n}B(f),\qquad
   \E |L_{R_n}-nL_a|^2\le C_a n
\end{equation}
for nonnegative Borel functions~$B$, with~$\mathcal U_0=0$.

Fix~$f$ and take~$B$ continuous with rotation average~$b$. For fixed~$n$ all possible steps and their intervening hyperbolic balls lie in a compact concentric subdisk~$K_n\Subset\D$. On a slightly larger disk approximate~$q(z)=b(f\circ a_z)$ uniformly by smooth~$q_\nu$ and solve~$\Delta_P u_\nu=q_\nu$ there. Write~$\epsilon_\nu=\|q_\nu-q\|_\infty$. 

Given~$h_j$, the point~$h_{j+1}(0)$ is uniform on the hyperbolic circle about~$h_j(0)$. Jensen's formula for~$u_\nu\circ h_j$ gives
\begin{equation*}
 \left|\E\big(u_\nu(h_{j+1}(0))-u_\nu(h_j(0))\mid h_j\big)
           -\mathcal U_a B(f\circ h_j)\right|\le \epsilon_\nu L_a .
\end{equation*}
Indeed~$h_j\circ a_z$ and~$a_{h_j(z)}$ differ by a rotation on the right. Sum and take expectations. By rotation symmetry of~$h_n(0)$ another application of Jensen at zero compares the telescoping difference with~$\E\mathcal U_{R_n}B(f)$. The total error is at most~$\epsilon_\nu(nL_a+\max_{z\in K_n}L_{|z|})$, which tends to zero. 

Equality on continuous functions identifies the two finite measures on the compact disk space and gives the identity for nonnegative Borel functions.

By the disk automorphism formula the increment~$L_{R_{j+1}}-L_{R_j}$ has conditional law
\begin{equation*}
            L_a+\log|1+aR_j e^{i\theta}|^2
\end{equation*}
for a uniform angle~$\theta$. The logarithmic term is bounded and has conditional mean zero by harmonicity. Orthogonality of the centred increments proves the second assertion of~\eqref{eq:walk}.

\emph{The ergodic averages.}
We recall the elementary argument for this Markov operator. The averages~$A_n u=n^{-1}\sum_{j<n}T^ju$ converge almost everywhere and in~$L^1(m)$ for~$u\in L^1(m)$. Indeed~$T$ preserves integrals and is a contraction on~$L^1$ and~$L^2$. The assertion holds for fixed vectors in~$L^2$ and for~$(I-T)v$ with bounded~$v$. Their span is dense in~$L^2$ and hence in~$L^1$, since the orthogonal complement of the range of~$I-T$ is the fixed space of~$T^*$, equal to that of~$T$ by the contraction inequality and Cauchy--Schwarz. This proves~$L^1$ convergence.

For the pointwise assertion, with~$w=|u|-\lambda$, take the maximum~$S$ of zero and the partial sums of~$T^jw$ through length~$N$. On~$\{S>0\}$ we have~$S\le w+TS$ by positivity. Integration gives~$\int_{\{S>0\}}w\,dm\ge0$. Letting~$N$ tend to infinity gives
\begin{equation*}
      m\{\sup_n A_n|u|>\lambda\}\le\|u\|_1/\lambda\qquad(\lambda>0).
\end{equation*}
Apply this to the difference from the dense class to make the oscillation of~$A_nu$ zero almost everywhere.

\emph{Passage to radii.}
Write~$B^*$ for the almost sure and~$L^1$ limit of~$A_n\mathcal B_a B$. For bounded~$B$, monotonicity of the kernels gives
\begin{equation*}
   |\mathcal U_r B(f)-\mathcal U_s B(f)|
       \le \|B\|_\infty |L_r-L_s|.
\end{equation*}
Taking~$n=\lfloor L_r/L_a\rfloor$ in~\eqref{eq:walk} gives a uniform difference~$O_a(\|B\|_\infty/\sqrt n)$ between~$\mathcal B_r B$ and~$A_n\mathcal B_a B$. This proves convergence to~$B^*$.

For~$B\ge0$ integrable, $\mathcal U_r B$ is finite almost surely simultaneously for all~$r<1$, by stationarity at rational radii and monotonicity. Truncation now gives~$\liminf_{r\to1}\mathcal B_r B\ge B^*$ almost everywhere. Indeed the limits for increasing bounded truncations increase to~$B^*$ by order and preservation of the integral. 

For the upper bound fix~$\epsilon>0$ and take~$n=\lceil(1+\epsilon)L_r/L_a\rceil$. Then
\begin{equation*}
   \Pr(R_n\ge r)\,\mathcal B_r B(f)
       \le \frac{nL_a}{L_r}\,A_n\mathcal B_a B(f).
\end{equation*}
The probability tends to one by~\eqref{eq:walk}. Take the upper limit and then let~$\epsilon$ decrease to zero. This argument also shows that a change on an~$m$-null set does not affect the conclusion. Subtraction gives the integrable case.

\emph{Extreme measures.}
For a countable dense set of continuous tests the limits hold simultaneously. Thus for almost every~$f$ the measures~$m_{r,f}$ converge weakly to a stationary probability by Lemma~\ref{lem:green}. Their limits have barycentre~$m$, by stationarity. If~$m$ is extreme, the limit must equal~$m$ almost surely. Otherwise a continuous test from the countable set separates the limits on a set of positive measure from their mean, giving a nontrivial convex decomposition by conditioning. 

Finally the map~$B\mapsto B^*$ is an~$L^1$ contraction. Approximation by continuous functions proves the assertion for~$B\in L^1(m)$.
\end{proof}

In the next theorem, extremality of a system refers to the convex set of currents. An extremal disk, on the other hand, maximizes the initial speed for a prescribed image germ. We relate the two by normalizing the measure in~\eqref{eq:weight} to have total mass one.

\begin{theorem}[Simultaneous realization]\label{thm:single}
Let~$R$ be extreme among the normalized compatible systems of finite degree with a fixed closure condition~$P\in\{\ddc,d\}$. For almost every extremal disk of its associated measure, simultaneously for all orders~$i$,
\begin{equation}\label{eq:single}
 R_i=\lim_{r\to1}\frac{(f_i)_*(G_r[\D])}{\int_\D G_r f^*\omega},
 \qquad
 \lim_{r\to1}\frac{\int_\D G_r f^*\omega}{L_r}=\frac{2}{t_\infty(R)}\,.
\end{equation}
The first limit is weak convergence of currents.
\end{theorem}
\begin{proof}
Normalize the measure in~\eqref{eq:weight} to a probability~$m$. It is extreme in~$\cS_P$. Indeed both terms of any nontrivial decomposition would be carried by extremal disks and have positive mean squared speed. Dividing each by its own mean and changing the convex coefficients proportionally to those means would decompose the system by the affine bijection.

An extreme invariant probability is also extreme among stationary probabilities. In fact if~$m$ is invariant and~$hm$ is a stationary probability with bounded density, put~$F=f\circ k_1\circ a_r\circ k_2$ with~$f$ sampled from~$m$ and the rotations independent uniform. For each fixed~$r$,
\begin{equation*}
 \E(h(F)-h(f))^2=2\int h^2\,dm-2\int h\,T_r h\,dm=0.
\end{equation*}
Thus~$hm$ is invariant under almost every such automorphism, by invariance of~$m$. Testing continuous functions and using full support of Haar measure on the rotations gives invariance for every choice. This applies to the bounded densities of the terms in any stationary decomposition of~$m$.

For a smooth test form~$\alpha$ on~$X_i$, use the observable~$B(f)=(f_i^*\alpha/\omega_P)(0)$ at regular centres, extended by zero elsewhere. It is integrable by the area induction. Its logarithmic average is~$L_r^{-1}\int_\D G_r f_i^*\alpha$, since critical points are isolated. Its mean is~$2R_i(\alpha)/t_\infty(R)$ by~\eqref{eq:GB} and~\eqref{eq:construct}. 

Apply Proposition~\ref{p:pointwise} to~$\omega$ at level zero and a countable uniformly dense family of test forms at each level, including the Hermitian forms. The latter give bounded normalized masses, so convergence extends to all continuous forms. Division by the limiting base mass gives~\eqref{eq:single}.
\end{proof}

\subsection{The largest mean speed}
A compatible system of finite limiting degree and base mass one corresponds to a measure of mass $t_\infty/2$. After division by this mass the mean squared speed is $2/t_\infty$. The converse construction in Theorem~\ref{thm:station} allows us to maximize over stationary or invariant probabilities on the full disk space.

\begin{theorem}\label{thm:maximum}
For either~$P$, with~$2/(+\infty)=0$, one has
\begin{equation}\label{eq:max}
 \frac{2}{H_P}=\max_{m\in\cS_P}\int_{\mathscr D}|f'(0)|_\omega^2\,dm(f)\,.
\end{equation}
The infimum defining~$H_P$ is attained whenever finite. Moreover~$H_P\ge 2/C_X^2$ and
\begin{equation*}
 H_{\ddc}=2/C_X^2
 \quad\Longleftrightarrow\quad
 \text{there is a directed }f\colon\D\to X\text{ with } f^*\omega=C_X^2\omega_P\,.
\end{equation*}
\end{theorem}
\begin{proof}
By Theorems~\ref{thm:station} and~\ref{thm:haar}, a compatible system of finite degree~$t_\infty$ with closure condition~$P$ gives a probability in~$\cS_P$ of mean squared speed~$2/t_\infty$. Conversely a probability in~$\cS_P$ of positive mean~$b$ gives a system of degree at most~$2/b$ after division by~$b$. The maximum exists by continuity of initial speed. These observations give the formula and attainment. In particular~$H_P\ge2/C_X^2$.

For the last assertion take~$P=\ddc$. If the maximum is~$C_X^2$, initial speed equals~$C_X$ almost surely. Stationarity gives the same assertion after a uniformly rotated recentering at each rational radius. Thus some disk has the equality at almost every angle on every such circle. Continuity gives the metric identity everywhere. Conversely if a disk satisfies the metric identity then~$g_0$ equals~$C_X^2$ on all its recenterings. Lemma~\ref{lem:green} gives a stationary probability attaining that value.
\end{proof}

For stationary measures we can eliminate the measures from the formula altogether. In particular we may either maximize at each radius or choose a single disk from the outset.

\begin{corollary}\label{cor:green}
One has
\begin{equation}\label{eq:green}
 \frac{2}{H_{\ddc}}
   =\lim_{r\to1}\max_{f\in\mathscr D}
     \frac{\displaystyle\int_\D G_r f^*\omega}{L_r}
   =\max_{f\in\mathscr D}\limsup_{r\to1}
     \frac{\displaystyle\int_\D G_r f^*\omega}{L_r}\,.
\end{equation}
When the value is positive, an extremal disk realizes the last maximum with an ordinary limit.
\end{corollary}
\begin{proof}
Take~$B=g_0$ in Lemma~\ref{lem:green} and use~\eqref{eq:max}. For the last equality take a maximizing stationary probability. The integrals of the displayed quotients against it are all~$2/H_{\ddc}$. The quotients are bounded by~$C_X^2$, and their pointwise upper limit is at most~$2/H_{\ddc}$. Proposition~\ref{p:pointwise} gives an ordinary limit almost surely, which must attain the bound since its integral does. If the maximum is positive, choose a minimizing system in Theorem~\ref{thm:maximum} and normalize its measure in~\eqref{eq:weight} to have mass one. This probability is carried by extremal disks.
\end{proof}

In particular, a compatible system of finite degree exists if and only if a single directed disk has strictly positive upper limit in~\eqref{eq:green}. This formulation also applies when no compact curve is tangent to~$V$.

\subsection{Products}
A disk in a product is given by two disks with the same parameter. Their areas add for the sum metric. This simple observation is less apparent on the tower, since even the first marked line in the product records the relative speeds of the two projections.

\begin{theorem}[Product formula]\label{thm:product}
For either closure condition and two compact hyperbolic directed manifolds with the product distribution and sum Hermitian form,
\begin{equation}\label{eq:prod}
 \frac1{H_P(X\times Y,V\oplus W,\omega+\eta)}
 =\frac1{H_P(X,V,\omega)}+\frac1{H_P(Y,W,\eta)}\,.
\end{equation}
Pullbacks by the two projections are understood.
\end{theorem}
\begin{proof}
For~$P=\ddc$, formula~\eqref{eq:green} reduces the assertion to addition of areas. For each fixed~$r$ one maximizes
\begin{equation*}
     \int_\D G_r f^*\omega+\int_\D G_r g^*\eta
\end{equation*}
over two independently chosen directed disks. The maximum is the sum of the two maxima. Divide by~$L_r$ and let~$r$ tend to one.

For~$P=d$, the marginals of an invariant probability are invariant, and the independent product of two invariant probabilities is invariant under the diagonal action. Apply~\eqref{eq:max} and add the two squared speeds.
\end{proof}

\subsection{Comparison with compact curves}

Take~$X=C_1\times C_2$ with~$C_i=\D/\Gamma_i$ compact hyperbolic curves, and~$\omega=a\omega_1+b\omega_2$ for their Poincar\'e forms and~$a,b>0$. Schwarz--Pick on the two factors gives~$C_X^2=a+b$. Equality holds everywhere on each projected graph~$z\mapsto(z,gz)$ for~$g\in G=\operatorname{Aut}(\D)$.

In this example one can exhibit a minimizing~$d$-closed system directly. Upstairs integrate the currents of the lifted graphs against Haar measure on~$G=\mathrm{PSL}_2(\R)$. This integral is locally finite. A graph meeting a given compact set must send a point of one compact subdisk into a second one. Such automorphisms lie in a compact set, by the disk automorphism formula, and their lifts have uniformly bounded derivatives there at each fixed order. 

The action of~$(\gamma_1,\gamma_2)$ changes~$g$ to~$\gamma_2g\gamma_1^{-1}$. Haar measure is bi-invariant since~$G$ is unimodular, so the currents descend. Projection commutes with the integral. The supports at fixed order avoid the boundary by the same local compactness. 

Normalize by the base area. On every such graph each marked line projects isomorphically to the first line. Give it the metric induced from that projection on the regular part. At fixed order the compact support downstairs avoids the boundary, so this metric may be extended smoothly after a cutoff. Its pullback on the source tangent bundle is~$(a+b)\omega_P$, and its dual has curvature~$2\omega_P$. Thus~$t_i=2/(a+b)$ at every order.

Even independently of the comparison arguments above, this is the minimum. At the first level the dual tautological curvature of the product metric on a directed tangent vector has nonnegative vertical part and horizontal part
\begin{equation*}
 \frac{2(ax^2+by^2)}{ax+by}\ge\frac{2(ax+by)}{a+b}\,,
\end{equation*}
where~$x,y$ are the squared speeds of its base projection in the two unscaled metrics. Indeed in normal coordinates differentiation of the logarithm of the squared length gives the Fubini--Study term in the fibre and the weighted average of the two dual curvatures on the marked line. For a vertical vector the horizontal term is zero. Integration and monotonicity prove optimality.

Suppose now that the lattices are not commensurable up to conjugacy. If a compact curve realized the minimum, equality in the first level estimate would give $x=y$ at every regular point of its normalization. In particular both projections would be nonconstant.

Lift the two projections to maps from the universal cover of the normalization to $\D$. Locally at a regular point these maps differ by an isometry for the Poincar\'e metric. Such a local isometry agrees with the disk automorphism having its value and derivative at one point, by uniqueness of geodesics. By the identity theorem the two lifts therefore differ by this automorphism everywhere. Equivariance identifies the two images of the fundamental group up to conjugacy. Each image has finite index, since the map to the corresponding covering surface is nonconstant, open and has compact image. This contradicts the choice of lattices.

Could we nevertheless find a sequence of compact curves whose normalized degrees tend to the minimum? For a very general pair of curves an estimate of Lazarsfeld and Martin gives a uniform gap.

\begin{proposition}\label{prop:curve-gap}
Let~$(C_1,C_2)$ be a very general pair of smooth projective curves of genera~$g_1,g_2\ge2$. On~$X=C_1\times C_2$ take~$\omega=\omega_1+\omega_2$. Then
\begin{equation*}
 H_{\ddc}=H_d=1
 <2-\frac{2}{3g_1+3g_2-4}
 \le\inf_{D\subset X}\frac{2g(Z)-2}{\int_Z\nu^*\omega}\,,
\end{equation*}
where~$\nu\colon Z\to X$ runs over the normalization maps of irreducible curves~$D$. In particular the infimum is at least~$7/4$.
\end{proposition}

\begin{proof}
The equalities were proved above. A fibre has quotient~$2$. Otherwise both projections~$p_i\colon Z\to C_i$ are nonconstant. Put
\begin{equation*}
 A_i=(2g_i-2)\deg p_i,\qquad n_i=3g_i-2,\qquad
 P=K_Z\otimes(p_1^*K_{C_1}\otimes p_2^*K_{C_2})^{-1}\,.
\end{equation*}
We have~$2\int_Z\nu^*\omega=A_1+A_2$. Thus we need a lower bound for~$\deg P$.

Let~$U_i$ be the restriction to~$C_i$ of the tangent bundle of the total space of a local universal deformation of~$C_i$. In the proof of~\cite[Proposition~3.9]{lm}, Lazarsfeld and Martin construct generically surjective maps~$p_i^*U_i\to P$ for~$i=1,2$. By their Remark~3.10 the rational twist of~$U_i$ by~$\frac{2g_i-2}{n_i}x_i$ is nef for~$x_i\in C_i$. Pull back to~$Z$ and take the image line bundle of the corresponding map. Since this is a quotient of~$p_i^*U_i$ and a subsheaf of~$P$, we get
\begin{equation*}
                        n_i\deg P\ge -A_i\qquad (i=1,2)\,.
\end{equation*}
Adding the two inequalities and using~$2g(Z)-2=A_1+A_2+\deg P$ proves the assertion.
\end{proof}

\subsection{Two different finite minima}\label{sec:gap}
The two optimizations in Theorem~\ref{thm:maximum} use different sets of probability measures. To see that the values can differ, we first construct a directed surface admitting a stationary measure of positive mean squared speed but no such invariant measure. A product with a curve will then make both minima finite.

Let~$B=\D/\Gamma$ be a compact curve of genus at least two. The standard action of~$\Gamma$ on~$\D$ extends by M\"obius transformations to~$\PP^1$. Consider the classical suspension (see~\cite[Section~1]{der})
\begin{equation*}
             S=(\D\times\PP^1)/\Gamma
\end{equation*}
for the diagonal action, with the horizontal line bundle~$V$ induced by~$T_\D$. This is a compact complex surface, locally a product over~$B$. Choose a Hermitian metric making the horizontal projection isometric for the Poincar\'e form of~$B$. Every directed disk lifts to~$(h,c)$ with~$c$ constant. Schwarz--Pick gives~$C_S=1$, and the disks~$(z,c)$ attain equality everywhere. Consequently~$H_{\ddc}(S,V)=2$.

There is no nonzero directed positive closed current on~$S$. Indeed, in a flat product chart a horizontal current integrates the horizontal coefficient of a form against a positive measure. Closedness annihilates both real horizontal derivatives of test functions. Disintegrating as in Section~\ref{sec:harm} gives planar area times a transverse measure, so intrinsically the current is the integral of the plaque currents against that measure. Uniqueness in overlapping boxes makes the transverse measures invariant under holonomy. A nonzero current would therefore give a~$\Gamma$-invariant probability on~$\PP^1$.

To see the impossibility, choose two hyperbolic elements with disjoint fixed point sets, for instance the deck translations along lifts of two intersecting closed geodesics through a common lift of their intersection. Such geodesics can be obtained from two simple curves of intersection number one by taking geodesic representatives. Each element is conjugate to~$z\mapsto\lambda z$ with~$|\lambda|>1$. An invariant finite measure is carried by its two fixed points, since the iterates of~$1\le|z|<|\lambda|$ are disjoint and exhaust~$\C^*$. Hence~$H_d(S,V)=+\infty$.

Now take the product with~$B$ in its Poincar\'e metric. As~$H_{\ddc}(B)=H_d(B)=2$, Theorem~\ref{thm:product} gives
\begin{equation*}
       H_{\ddc}(S\times B,V\oplus T_B)=1,\qquad
       H_d(S\times B,V\oplus T_B)=2\,.
\end{equation*}
Thus even for a regular directed structure with both minima finite, the closure condition changes the optimum. The subbundle in this example is proper. Can one have~$H_{\ddc}<H_d$ for~$V=T_X$ on a smooth projective hyperbolic manifold? By Theorem~\ref{thm:maximum}, equality holds precisely when some stationary probability of maximal mean squared speed is invariant under every automorphism of~$\D$.

\section{The moving part of the jet differentials}\label{sec:compact-reduction}

We return to an arbitrary compact complex manifold $X$ with a holomorphic subbundle $V\subset T_X$. Suppose that at arbitrarily high orders $l$ we are given positive directed $\ddc$-closed currents of base mass one, giving no mass to $\Delta_l$. We would like to pass to a compatible system without increasing a prescribed upper bound for the degrees.

There are two points to check. We need a bound for the masses of the projections at every fixed order. Even with this bound the limit may charge the vertical boundary. Removing this part leaves the base current unchanged, but can \emph{increase} the degree. For instance, the lift to $X_2$ of a line in a fibre of $X_1\to X$ has $u_2$-degree $-2$, since the marked line on the lift is the tangent bundle of $\PP^1$. Section~\ref{sec:example} shows that such components actually occur in limits of lifted disks.

We will use the linear system of invariant jet differentials to obtain a degree for which the upper bound passes to the limit. In the next section we compare it with the original degree.

\subsection{The evaluation map}

Put $w_i=i(i+1)/2$. Choose positive weights $m_i$ such that $i!\mid m_i$, $w_i\mid m_i$ and $m_i\mid m_{i+1}$. These conditions hold, for example, for $m_i=(i+1)!$. 

The relative sections of $m_i u_i$ form the vector bundle $\mathcal E_i=E_{i,m_i}V^*$ of invariant jet differentials by~\cite[Theorem~7.11(ii)]{dem} in rank at least two. In rank one the tower projections are isomorphisms. An immersed parametrization of a leaf can be changed to a leaf coordinate, so an invariant of weight $m_i$ is a multiple of the $m_i$th power of the first derivative in that coordinate.

We will need to restrict invariant polynomials in the ambient jets to directed jets. Let us see why this is possible also when $V$ is not integrable. Choose coordinates $(x,y)$ such that the differentials of the components of $x$ restrict to a frame of $V^*$. A directed germ satisfies
\[
                y'=A(x,y)x'
\]
for a holomorphic matrix $A$ (cf.~\cite[(5.10)]{dem}). Differentiating successively expresses $y^{(p)}$ as a polynomial of weight $p$ in $x',\ldots,x^{(p)}$ with holomorphic coefficients. These substitutions commute with reparametrization. Thus an ambient invariant restricts to a directed invariant of the same weight. We may also regard it as an invariant of any higher order by ignoring the additional derivatives.

On a regular jet, evaluation on a parametrization defines a line in the dual of $\mathcal E_i$. Changing the parameter just multiplies the functional by a nonzero scalar. The question is how to extend the resulting map when the local sections of $m_i u_i$ have common zeros.

In~\cite[Sections~2.3--2.4]{brotbek} Brotbek blows up the ideal generated by Wronskians on the \mbox{Demailly--Semple} tower. We use the full relative system. More precisely, we principalize the ideal of the evaluation map
\[
             \pi_{0i}^*\mathcal E_i\longrightarrow\cO_{X_i}(m_i)
\]
by a composition of blow-ups $\mu_i\colon Z_i\to X_i$ with smooth centres as in~\cite[Theorem~1.10]{bm}. We take $\mu_i$ to be an isomorphism over $X_i^{\reg}$, where powers of first derivatives already generate. Denote the effective divisor of the pulled-back ideal by $F_i$ and put
\begin{equation*}
 M_i=\mu_i^*u_i-F_i/m_i,\qquad p_i=\pi_{0i}\mu_i .
\end{equation*}
Dividing the evaluations by a local equation of $F_i$ gives the morphism $\Phi_i$ in the following diagram.
\[
 \begin{tikzcd}[column sep=large,row sep=large]
 Z_i \arrow[r,"\Phi_i"] \arrow[d,"\mu_i"'] &
       \PP(\mathcal E_i^*) \arrow[d] \\
 X_i \arrow[r,"\pi_{0i}"'] & X .
 \end{tikzcd}
 \qquad\qquad m_i M_i=\Phi_i^*\cO(1).
\]
Thus $\Phi_i$ records the evaluation line and $F_i$ records the common vanishing order. Fix a Hermitian metric on $\mathcal E_i^*$. For the induced curvature $\theta_i$ of $M_i$ we have
\begin{equation}\label{eq:corrected}
 \theta_i+b_i^{\rm FS} p_i^*\omega\ge0
\end{equation}
for some $b_i^{\rm FS}\ge0$, by the relative Fubini--Study formula on $\PP(\mathcal E_i^*)$. In Section~\ref{sec:criteria} we will use the norm of the evaluation functional itself along a parametrized curve.

The correction by a form from~$X$ in~\eqref{eq:corrected} is important. We use only relative positivity of the evaluation system. In fact Diverio~\cite{div} shows that~$E_{3,5q}T_X^*$ fails to be ample for every smooth hypersurface~$X\subset\PP^4$ and every~$q\ge1$.

Let $R_i$ be a positive $\ddc$-closed current of bidimension $(1,1)$ on $X_i$ giving $\Delta_i$ zero mass. Denote by $R'_i$ its strict transform on $Z_i$, whose existence we verify below. We call
\[
        d_i(R_i)=M_i\cdot R'_i
               =u_i\cdot R_i-\frac1{m_i}F_i\cdot R'_i
\]
the \emph{moving degree} of $R_i$. Even for a curve the last intersection may be positive, although the curve gives $F_i$ zero mass.

\subsection{Strict transforms of currents}

In passing to a modification we can transport the current on the open set where the map is an isomorphism. The question is whether the resulting current has locally finite mass at the exceptional divisor. We will also use the distinction between the two closedness conditions in Section~\ref{sec:criteria}.
\begin{lemma}\label{lem:strict}
Restriction to an analytic set and to its complement preserves positivity and $\ddc$-closedness for the above currents on a compact complex manifold. If the current is $d$-closed, so are both restrictions. Moreover, if $\tau:Z\to Y$ is a composition of blow-ups with smooth centres over an analytic set $B$ and $R$ gives $B$ zero mass, transport off $B$ followed by extension by zero gives a finite-mass strict transform with the same closedness property and pushforward $R$.
\end{lemma}
\begin{proof}
Let $T$ be a positive $\ddc$-closed current of bidimension $(1,1)$ off an analytic set, with finite mass near that set. An analytic set is locally complete pluripolar, so the extension by zero $\widetilde T$ satisfies $\ddc\widetilde T\le0$ by~\cite[Theorem~1.3]{ds} with $S=0$. On a compact manifold this nonpositive measure has total mass zero, hence vanishes. If $dT=0$, the Skoda--El Mir theorem gives $d\widetilde T=0$ as well~\cite{skoda,elmir}. For both extension statements see also~\cite[Theorems~5.9 and~5.10]{iva}. Given a current on the whole manifold, subtracting the extension of its restriction to the complement proves the assertion for the restriction to the analytic set.

Let $\tau:Z\to Y$ be a composition of blow-ups with smooth centres, isomorphic outside an analytic set $B\subset Y$. Take an effective exceptional divisor $E$ over $B$ such that $-E$ is relatively ample for $\tau$, by taking total transforms of successive exceptional divisors with rapidly decreasing positive rational coefficients and clearing denominators. We can take $B$ to contain the images of all centres. A metric with curvature $\theta_{-E}$ positive on $\ker d\tau$ can be obtained from local relative projective embeddings, interpolating weights by a partition of unity on $Y$. For Hermitian forms $\omega_Z,\omega_Y$ one has
\begin{equation*}
 \theta_{-E}+C\tau^*\omega_Y\ge c\omega_Z,\qquad C,c>0.
\end{equation*}
Off $E$, $\theta_{-E}=dd^c\log\|s_E\|^2$ in the dual metric. The logarithm descends off the exceptional images and tends to $-\infty$ there, taking $E$ with support the whole exceptional locus. Every point over an exceptional image lies in this locus, as follows successively for blow-ups. 

For a positive $dd^c$-closed current $R$ on $Y$ giving $B$ zero mass, truncate this descended function by a smooth convex function constant below $-n-1$, equal to the identity above $-n+1$, with derivative in $[0,1]$. Its Hessian plus $C\omega_Y$ dominates the truncation derivative times the transport of $c\omega_Z$ where $\tau$ is invertible. Integration and Fatou's lemma bound the lifted mass. Extension by zero gives the strict transform, with pushforward $R$. We use the same argument on common refinements. Blow-ups along Cartier divisors, being isomorphisms, can be omitted.
\end{proof}

\subsection{A mass estimate at fixed order}
The estimate~\eqref{eq:corrected} gives a lower bound for $d_i$ in terms of the base mass. To obtain an upper bound for the mass in the fibre directions we need more. We shall find a relatively ample bundle $L_i$ on $X_i$ for which a sufficiently large multiple of $M_i$ minus $\mu_i^*L_i$ is relatively generated over the regular locus. We first explain what can be deduced from such a generation statement, keeping the potential in the estimate for later use on a disk.

\begin{lemma}\label{lem:relative}
Let $p:Z\to X$ be a proper holomorphic map with $Z$ smooth and compact, and let $L$ be a line bundle on $Z$ with a smooth metric of curvature $\theta_L$. Denote the base locus of the relative evaluation by $B$. With the convention~$\log0=-\infty$, there is an extended real function~$\varphi$, bounded above, smooth off $B$, locally the logarithm of the squared norm of a tuple of holomorphic functions in a smooth positive matrix metric, such that
\begin{equation}\label{eq:relative-potential}
 \theta_L+\ddc\varphi\ge -C p^*\omega \qquad\text{off }B\,.
\end{equation}
The inequality persists on pullback to a disk not contained in $B$, in the sense of currents. For every positive $\ddc$-closed current $R$ giving $B$ zero mass,
\begin{equation}\label{eq:graph-bound}
                     L\cdot R\ge -C R(p^*\omega).
\end{equation}
\end{lemma}
\begin{proof}
Choose generators of the coherent sheaf $p_*L$ on a finite cover of $X$ and a subordinate smooth partition of unity. Let $\varphi$ be the logarithm of the sum of the squared norms of their evaluations weighted by the partition pulled back to $Z$. Near each base point select a generating tuple whose coefficient stays strictly positive. After shrinking, all other active generators are holomorphic linear combinations of that tuple with coefficients on $X$. Thus in a frame of $L$, after removing its metric factor, the sum is a squared norm with smooth positive definite matrix pulled back from $X$. Its curvature formula gives~\eqref{eq:relative-potential}. 

On a disk, factor out the common zero of the tuple at each exceptional point. The remaining logarithm is smooth and satisfies the inequality there by continuity. The removed factor contributes a nonnegative point mass.

Integrate the convex lower truncations from Lemma~\ref{lem:strict}. Their derivatives tend to one almost everywhere for $R$, and their second derivative terms are nonnegative. Dominated convergence for the smooth forms yields~\eqref{eq:graph-bound}. For a single nonzero global section, take its zero divisor as $B$ and assume that $R$ gives $B$ zero mass. The same argument then gives $C=0$. In particular an effective divisor has nonnegative degree against any such current giving it zero mass.
\end{proof}

We now apply this observation to the evaluation map. The point is that on a graph chart the evaluation line determines all the coefficients of the graph. The following proof gives the inverse explicitly.

\begin{lemma}\label{lem:mass}
At each fixed order $i$ there exist a relatively ample line bundle $L_i$ over $X$, a Hermitian form $\omega_i$ on $X_i$, an integer $n_i>0$ and positive constants such that
\begin{equation*}
 \theta_{L_i}\ge c_i\omega_i-C_i\pi_{0i}^*\omega,\qquad
 n_i m_i M_i-\mu_i^*L_i\quad\text{is relatively generated above }X_i^{\reg}.
\end{equation*}
Consequently every positive $\ddc$-closed current $R_i$ giving $\Delta_i$ zero mass satisfies
\begin{equation}\label{eq:mass-moving}
 c_i R_i(\omega_i)\le n_i m_i d_i(R_i)+C_i'R_i(\pi_{0i}^*\omega)\,.
\end{equation}
\end{lemma}
\begin{proof}
Choose small connected base charts with coordinates $x_1,\ldots,x_n$ such that $dx_1,\ldots,dx_r$ restrict to a frame of $V^*$, $r=\operatorname{rank} V$. In what follows take $x$ among $x_1,\ldots,x_r$. In particular over each base point there is a marked line on which $dx$ is nonzero. For $i+1$ local functions $b_0,\ldots,b_i$, let
\begin{equation*}
 W(b_0,\ldots,b_i)=\det\big((b_j\circ f)^{(p)}(0)\big)_{0\le p,j\le i}\,.
\end{equation*}
The triangular chain rule gives an invariant of weight $w_i$~\cite[Proposition~2.2]{brotbek}. In particular $W_x=W(1,x,\ldots,x^i)$ is a nonzero constant times $(x')^{w_i}$. The choice $w_i\mid m_i$ ensures that
\begin{equation*}
  W_x^{m_i/w_i}\quad\text{and}\quad
  W(b_0,\ldots,b_i)W_x^{m_i/w_i-1}
\end{equation*}
belong to the same system. Divide out the common fixed divisor. Wherever the first resulting section is nonzero, the quotient of the second by the first recovers the ratio of the two minors.

On regular jets with $x'\ne0$, replace in turn one column of $W_x$ by the derivatives of a coordinate $y$. If $t$ is the source variable, the resulting ratios are, by Cramer's rule, the coefficients $c_j$ in
\begin{equation*}
 y(t)=\sum_{j=0}^i c_j x(t)^j+O(t^{i+1}).
\end{equation*}
Since $x'(0)\ne0$, expanding this polynomial in powers of $x-x(0)$ recovers exactly the first $i$ Taylor coefficients of the graph. 

The same holomorphic formulas therefore give a regular ambient graph wherever the divided section of $W_x^{m_i/w_i}$ is nonzero. Its image in the ambient tower equals the projection of the original point of $Z_i$ by continuity from the dense regular set. Thus the nonvanishing locus of the divided section is exactly the inverse image of the regular graph chart $x'\ne0$. In particular it misses the exceptional locus.

Choose $L_i=\sum_{j=1}^i b_j u_j$ with positive integral weights, taking each successive weight sufficiently small relative to the preceding ones before clearing denominators. By successive projectivization $L_i$ is relatively ample. A smooth metric of the indicated curvature is obtained by local relative embeddings and interpolation of weights with a partition from the base. We show that for $n$ sufficiently large the line bundle
\begin{equation*}
                         n m_i M_i-\mu_i^*L_i
\end{equation*}
is generated by relative sections above $X_i^{\reg}$. On one of the chosen base charts let $\alpha_j$ be the section of $u_j$ given by evaluating $dx$ on the projected marked line. Write $\sigma_x$ for the section of $m_iM_i$ obtained from $\alpha_i^{m_i}$ after removal of the fixed divisor. It is the divided section of $W_x^{m_i/w_i}$ up to a nonzero constant. The graph description proves that every $\alpha_j$ is nonvanishing on $\{\sigma_x\ne0\}$. Consequently the quotient
\begin{equation*}
 \frac{\sigma_x^n}{\prod_{j=1}^i \alpha_j^{b_j}}
\end{equation*}
is holomorphic over a relatively compact smaller chart for large $n$, by comparison of zero divisors. Only finitely many components meet the relevant compact set. A finite cover and these $r$ coordinate choices give a common $n_i$. 

At each regular jet some coordinate has nonzero first derivative, so the resulting sections generate there. Apply Lemma~\ref{lem:relative} to this bundle and $R_i'$ and use the lower bound for $\theta_{L_i}$ to obtain~\eqref{eq:mass-moving}.
\end{proof}

\subsection{Comparison and compactness}
We next check that a bound for the moving degree at a high order gives the bound required in the preceding lemma at each lower order. Let $R_l$ be a positive $\ddc$-closed current of bidimension $(1,1)$ giving $\Delta_l$ zero mass and set $R_i=(\pi_{il})_*R_l$ for $1\le i\le l$. We claim that
\begin{equation}\label{eq:increasing-moving}
                        d_i(R_i)\le d_l(R_l).
\end{equation}
To compare two linear systems, we must first put them on the same manifold. Pull back the lower resolution by the submersion $X_l\to X_i$ and then resolve the remaining rational lift to $Z_l$ by principalizing the successive centre ideals. This gives a common resolution by blow-ups over $X_l$, isomorphic over $X_l^{\reg}$. 

On this resolution the subsystem of products of $m_l/m_i$ lower-order invariant polynomials has fixed divisor $(m_l/m_i)F_i+m_l(u_l-u_i)$, using the marked-line maps to identify the latter divisor. The full system has smaller or equal fixed divisor. Hence $M_l-M_i$ is represented by an effective rational boundary divisor. Pair it with the strict transform of $R_l$, whose pushforwards give the required strict transforms by zero mass on the boundary. We shall also use
\begin{equation}\label{eq:fixed-order}
 d_i\le t_i,\qquad t_i\le t_l \quad(i\le l)\,.
\end{equation}
Indeed, $t_i-d_i=F_i\cdot R_i'/m_i$, and the second difference is the degree of the marked-line divisor. Both are nonnegative by Lemma~\ref{lem:relative}.

\begin{lemma}[Passage to a compatible system]\label{lem:compactness}
Suppose for an unbounded sequence of orders $l$ there are positive directed $\ddc$-closed currents $R_l^{(l)}$ of unit base mass, giving the boundary zero mass and satisfying $d_l(R_l^{(l)})\le b+o(1)$ for some $b\in\mathbb R$. Then there is a compatible system with $d_i\le b$ for every $i$. The system may be chosen so that its base trace probabilities at every fixed order are simultaneous subsequential limits of the corresponding projections. If the starting currents are $d$-closed, the system can be taken $d$-closed.
\end{lemma}
\begin{proof}
Project $R_l^{(l)}$ to $R_i^{(l)}$ for each $i\le l$. The projections are directed, and a point over $\Delta_i$ belongs to $\Delta_l$. Equations~\eqref{eq:mass-moving} and~\eqref{eq:increasing-moving} give uniform mass bounds at each fixed $i$. Pass to diagonal weak limits~$S_i$, retaining the index~$l$ for the subsequence. They commute with projection and have unit base mass. Directedness passes to the limit by testing with the squared norms of forms annihilating the distribution. Closedness of either kind passes to weak limits.

Why do we need to take some care in removing the vertical part? For $i\ge1$, a line chosen at order $i+1$ can be vertical over $X_{i-1}$ at a regular point of $X_i$. It can still contribute a nonzero tangent direction to $S_i$. Simply restricting $S_i$ to $X_i^{\reg}$ at every level would therefore give no reason for the resulting currents to agree under projection.

Instead, we remove the vertical part one level higher and put
\begin{equation}\label{eq:trim}
 R_i=(\pi_{i,i+1})_*\big({\bf1}_{X_{i+1}^{\reg}} S_{i+1}\big)\,.
\end{equation}
Restriction preserves the required closedness by Lemma~\ref{lem:strict}. The difference~$R_i-(\pi_{i,i+1})_*R_{i+1}$ comes from points regular through~$i+1$ and vertical at~$i+2$. Their last marked line is tangent to a fibre of~$X_{i+1}\to X_i$, so~$d\pi_{i,i+2}$ kills~$V_{i+2}$ there. This gives compatibility. 

We have~$R_i\le{\bf1}_{X_i^{\reg}} S_i$. The discarded directions project to zero in~$X$, so the entire projected base current, and even the measure~$S_i\wedge\pi_{0i}^*\omega$ on~$X_i$, are unchanged. This construction applies to any directed family commuting with projection and satisfying the given closedness condition.

It remains to show that we have kept the upper bound for the degrees. Here it is useful that the moving class has a representative which becomes semipositive after adding a form from the base. Transport the form in~\eqref{eq:corrected} to the regular locus and denote it by $\gamma_i$. Integrate against cutoffs $0\le\lambda_\nu\le1$ of compact support in that locus increasing to one. Then
\begin{equation}\label{eq:lsc}
 \begin{aligned}
 d_i(R_i)+b_i^{\rm FS}&=\int_{X_i^{\reg}}\gamma_i\wedge R_i
 \le \sup_\nu S_i(\lambda_\nu\gamma_i)\\
 &\le\liminf_{l\to\infty}\int_{X_i^{\reg}}\gamma_i\wedge R_i^{(l)}
 \le b+b_i^{\rm FS}\,.
 \end{aligned}
\end{equation}
The equality uses the strict transform and the normalization. This proves the lemma.
\end{proof}

\section{Comparison of the two degrees}\label{sec:local-degrees}

The compactness argument gives an upper bound for $d_i$, whereas the radius estimate of Section~\ref{sec:radius} uses $t_i$. At any fixed level the inequality $d_i\le t_i$ goes in the wrong direction for our purpose. We will prove that a bound for the moving degrees at \emph{all} levels suffices.

\begin{theorem}[Equality of limiting degrees]\label{prop:raw-compact}
For the weights chosen in Section~\ref{sec:compact-reduction}, every compatible system satisfies
\begin{equation*}
 \lim_{i\to\infty}u_i\cdot R_i=\lim_{i\to\infty}M_i\cdot R_i'
 \quad\text{in }\mathbb R\cup\{+\infty\}\,.
\end{equation*}
If the common limit is finite, then $F_i\cdot R_i'/m_i\to0$.
\end{theorem}

Write $d_\infty=\lim d_i$ and $t_\infty=\lim t_i$. By~\eqref{eq:increasing-moving} and~\eqref{eq:fixed-order} both limits exist and $d_\infty\le t_\infty$. We make no finiteness assumption on either limit. The estimate we will prove is, for each fixed $l$,
\[
           d_i-t_1\ \ge\ \frac{k-1}{k+2E_l}(t_l-t_1)
                  \qquad\text{for }i\ge 2k(k+E_l),
\]
where $k\ge2$ and $E_l$ depends only on $l$ (see Proposition~\ref{prop:quant}). Thus we can first fix the degree we want to estimate and then choose the order of the jet differentials.

Let us fix $l\ge1$. We want to prove $t_l\le d_\infty$. Subtracting $t_1$ from both sides allows us to work with two effective divisors. Set $H_i=u_i-u_1$, viewed as the divisor of the projection of the $i$th line to the first. On $Z_i$ put
\begin{equation*}
 B_i=\mu_i^*H_i-F_i/m_i\,.
\end{equation*}
This is effective of class $M_i-u_1$, since the subsystem of products of first derivatives has fixed divisor $m_i\mu_i^*H_i$. The required inequality is
\begin{equation}\label{eq:target-HB}
             H_l\cdot R_l\le\lim_i B_i\cdot R_i'.
\end{equation}
\subsection{The calculation at a cusp}

For the normalization of a compact curve the intersection on the left of~\eqref{eq:target-HB} is a sum of orders of vanishing divided by the base area. Let us see how an invariant differential of high order can account for one of these orders.

Consider once more the cusp $x=s^2$, $y=s^3$ and take $l\ge2$. The contribution to $H_l$ at the origin is one. On the other hand both $x'$ and $y'$ vanish at the origin. To find an invariant differential with small vanishing order compared with its weight, fix an integer $M\ge0$ and consider the $n=2(M+1)$ expressions
\[
        x^p x',\quad \tfrac23 x^p y',\qquad 0\le p\le M .
\]
On the normalization, taken in the indicated order for successive $p$, these are $2s,2s^2,\ldots,2s^n$. Take their Wronskian with derivative orders $0,\ldots,n-1$. Factoring the common function $2s$ from the entries by the Leibniz rule gives
\[
 \Wr_s(2s,2s^2,\ldots,2s^n)
     =(2s)^n\Wr_s(1,s,\ldots,s^{n-1})
     =(2s)^n\prod_{j=0}^{n-1}j! .
\]
Under a change of parameter the diagonal factors in the rows have weights $1,\ldots,n$. Hence this is an invariant jet differential of weight $d=n(n+1)/2$ and order at most $n$. As soon as $i\ge n+1$, we have $d\mid i!\mid m_i$ and the $(i-1)$st lift is immersed at the origin. Taking the power $m_i/d$ shows that the contribution of the fixed divisor $F_i/m_i$ there is at most
\[
                         \frac nd=\frac{2}{n+1}.
\]
For every even $n$ this bound holds at all orders $i\ge n+1$. Letting $n$ increase, we see that the contribution to $B_i$ tends to one. The point of adjoining the powers of $x$ is that they increase the size of the determinant without increasing the weight of an individual column.

For a general current we have neither a discrete set of intersection points nor a local uniformizing parameter $s$. We first replace the sum over points by an integral of mass $H_l\cdot R_l$. We then show that almost every point for the resulting measure gives an order function on expressions in the graph derivatives. This will allow us to repeat the Wronskian calculation. From now on we may assume $H_l\cdot R_l>0$, since otherwise~\eqref{eq:target-HB} follows from the effectivity of $B_i$.

\subsection{Counting zeros by integration}
Recall~\eqref{eq:base-trace-formula}. For a real smooth function $f$ on the regular locus at some finite level, use $Lf$ and $\Gamma(f)$ for the measures (in particular $Lf=(\mathcal L f)\mu$) obtained by inserting $dd^cf$ and $(i/2\pi)\partial f\wedge\bar\partial f$ in~\eqref{eq:base-trace-formula}. Write $|\alpha|_\mu^2$ for the analogous measure for a $(1,0)$-form $\alpha$.

In one variable, if $G=1-\log|s|^{2a}$ with $a$ a positive integer, a change to polar coordinates gives
\[
    \int_{\{u<G<v\}}\frac{i}{2\pi}\partial G\wedge\bar\partial G
                     =a(v-u)\qquad(1<u<v)
\]
on the unit disk. Thus the vanishing order is the density of a measure on the real line. This description also makes sense for a current.

Let $E$ be an effective divisor disjoint from the regular locus and write $J_E=1-\log\|s_E\|^2\ge1$ for a suitable smooth metric. For a rational divisor take a multiple and divide the logarithm by that multiple. By the curvature identity off $E$, $LJ_E$ is a finite signed measure of integral $E\cdot R$. We claim that the pushforward of $\Gamma(J_E)$ by $J_E$ has density
\begin{equation*}
                    t\longmapsto\int_{\{J_E\le t\}} LJ_E
                    \qquad\text{for almost all }t\ge1 .
\end{equation*}
Indeed, for a smooth weight $w$ of compact support take $\Phi'(t)=\int_t^\infty w(s)\,ds$. Integrating the Hessian of $\Phi(J_E)$, which is smooth across $E$, gives the formula by Fubini. This density is bounded and tends to $E\cdot R$.

Use $G=1-\log\|s_{H_l}\|^2$, taking the norm of the projection between marked lines up to a constant. Set
\begin{equation*}
 d\nu_R=\frac{\mathbf 1_{\{1\le G\le R\}}}{\log R}\,\frac{\Gamma(G)}G,\qquad R>1.
\end{equation*}
The factor $1/(G\log R)$ averages the preceding density over logarithmic scales. It follows that $\nu_R(\cJ)\to H_l\cdot R_l$ and that the mass on each bounded range of $G$ tends to zero. To localize the calculation in a coordinate chart of $X$ we will use the estimate
\begin{equation}\label{eq:compact-local-exp}
                         \int e^G\,d\mu<\infty .
\end{equation}
In fact, if the $l$th marked vector has unit length in $TX_{l-1}$, the squared norm of its projection to $X$ is comparable with $e^{-G}$. Formula~\eqref{eq:base-trace-formula} for a Hermitian form on $X_{l-1}$ proves the estimate.

\subsection{Comparison of logarithmic derivatives}

For a meromorphic function $f=s^b u(s)$ with $u(0)\ne0$ and $G=1-\log|s|^{2a}$ we have
\[
  \lim_{s\to0}\frac{-\log|f|^2}{G}=\frac ba,\qquad
  \lim_{s\to0}\frac{f'}{f\,\partial_s G}=-\frac ba .
\]
In particular we can read off the same order from growth and from differentiation. For logarithmic derivative estimates along holomorphic curves on directed projective manifolds see, for example, Lin~\cite{lin}. In our case there is no parametrized curve on which to make this calculation. We prove an integral estimate for the difference of the two ratios on the set where the first is bounded.
Let $F=1-\log\|P\|^2\ge1$, locally over a base coordinate ball, with $P$ a holomorphic section of a line bundle on a finite level, and smooth reference metric. Shrink the ball and rescale if necessary. We allow mass on its zero set, where we put $F=+\infty$. Also allow the global divisor logarithms just used. For every finite $M$ and every smaller compact base set $K$ in this ball we claim
\begin{equation}\label{eq:compact-align}
 \int_{\{F/G\le M\}\cap\pi_0^{-1}(K)}
       \frac{1}{G}\left|\partial F-\frac{F}{G}\partial G\right|_\mu^2<\infty .
\end{equation}
Here $\pi_0$ is the projection to $X$. This does not require local integrability of $F$ against the trace.

To see this, put $u=F/G$ and choose $\psi(0)=1$ with $\psi'(t)=\exp(-1/(M+1-t))$ for $0\le t<M+1$ and zero beyond. Then $\psi$ is bounded, $-\psi''$ is strictly positive on $[0,M]$, and $(\psi')^2\le C(-\psi'')$. Put $h=G\psi(u)$, so $G\le h\le C G$. Its value near a zero of $P$ with $G$ finite is a constant multiple of $G$. With $E=|\partial F-u\partial G|_\mu^2$ on $F<\infty$, we have
\begin{equation*}
 Lh=\psi' LF+(\psi-u\psi') LG+\frac{\psi''}{G}E,\qquad
 \partial h=\psi\partial G+\psi'(\partial F-u\partial G),
\end{equation*}
with the terms involving derivatives of $F$ set to zero at $F=\infty$. The first two Hessian terms are integrable on compact base subsets, since off its poles $dd^c F$ is a smooth curvature form. 

Choose a smooth base cutoff $\zeta$ supported in the ball, equal to one on $K$, and smooth increasing concave truncations $\Phi_n$ equal to the identity through $n$ and constant above $2n$, with $0\le\Phi_n'\le1$. Integrate the Hessian of $\zeta^2\Phi_n(h)$ against the current. This test is smooth even across $G=\infty$ because $h\ge G$. For a divisor logarithm $F$ on a separate resolution one may perform this test on a common resolution, or on that resolution at order $i\ge l$ with $G$ pulled back. We need the $H_i$ for all $i$ and the $B_i$ only for $i\ge l$.

The term with $\Phi_n''$ is nonpositive. The term with $dd^c\zeta^2$ is bounded in integral by $C\int G\,d\mu$. The mixed terms involving $\partial G$ are bounded by a constant times
\begin{equation*}
 \left(\int e^{-G/2}\Gamma(G)\right)^{1/2}
 \left(\int e^{G/2}d\mu\right)^{1/2},
\end{equation*}
finite by the bounded density above and~\eqref{eq:compact-local-exp}. The remaining mixed terms are bounded by
\begin{equation*}
 \frac12\int\zeta^2\Phi_n'(h)\frac{-\psi''}{G}E+C\int G\,d\mu
\end{equation*}
by Cauchy--Schwarz and the bound on $(\psi')^2$. Absorbing the first integral gives~\eqref{eq:compact-align} by Fatou.

Write $\partial_\eta f$ for differentiation in the marked direction, with a common normalization when several levels occur. Formula~\eqref{eq:compact-align} gives
\begin{equation}\label{eq:compact-ratio}
 \int_{\{u\le M\}\cap\pi_0^{-1}(K)}
 \left|\frac{\partial_\eta F}{\partial_\eta G}-u\right|^2d\nu_R
 \longrightarrow0 .
\end{equation}
The denominator is nonzero $\nu_R$-almost everywhere by the definition of the sampling measure. A fixed smooth correction~$b$ to~$F$ changes the first ratio by~$b/G$, which tends to zero in~$\nu_R$-measure on compact chart pieces. For the second ratio, on any such piece~$K'$ we have
\begin{equation*}
 \int_{K'}\left|\frac{\partial_\eta b}{\partial_\eta G}\right|^2d\nu_R
 \le \frac{1}{\log R}\int_{K'}|\partial b|_\mu^2\longrightarrow0\,,
\end{equation*}
by the definition of~$\nu_R$ and~\eqref{eq:base-trace-formula}.

\subsection{An integral estimate for divisors}

The local estimate compares two ratios where $F/G$ is bounded. It gives no bound on the size of $F/G$ itself. For the logarithm of a global divisor we now show that the integral of the limiting order is at most the degree of the divisor. We will apply this in particular to the denominators of the graph expressions.
For $F$ the global logarithm of a divisor $E_0$ as above let $\psi$ now be smooth increasing concave, equal to $t$ up to $M$ and constant beyond $2M$. Put $h=G\psi(F/G)$. We claim that
\begin{equation*}
                 0\le\int Lh\le\int LF=E_0\cdot R_{\rm cur},
\end{equation*}
where $R_{\rm cur}$ is the current on the model carrying $E_0$. To see this, note that $\min(F,MG)\le h\le F$. Near a pole of $G$ alone we have $h=F$, and near a pole of $F$ alone we have $h=\psi(\infty)G$. At common poles $h$ tends to infinity. Thus $\Phi_n(h)$ is smooth for the concave truncations of the preceding subsection. We obtain
\begin{equation*}
 0=\int\Phi_n'(h)Lh+\int\Phi_n''(h)\Gamma(h),
 \qquad
 \int\Phi_n'(h)(Lh)^-\le\int(Lh)^+.
\end{equation*}
The right hand side is finite by the formula for $Lh$. Fatou's lemma gives integrability of $(Lh)^-$, and passage to the limit gives $\int Lh\ge0$. For $0<\epsilon<1$ apply the same argument to $F-(1-\epsilon)h\ge\epsilon F$. Its positive Hessian part is integrable by what we just proved, and its upper truncations are smooth for the same reasons. Letting $\epsilon$ decrease to zero proves the claim. 

For $h$ the density formula for $\Gamma(h)$ remains valid with limiting density $\int Lh$. Also
\begin{equation*}
 \int_{\{G\le R\}}\frac1G|\partial h-\psi(F/G)\partial G|_\mu^2=O_M(1)
\end{equation*}
by~\eqref{eq:compact-align}. Since $h\le 2MG$, for fixed $0<a<M$ we obtain
\begin{equation*}
 \limsup_{R\to\infty}\int_{\{F/G>a\}}\psi(F/G)\,d\nu_R
 \le \lim_{R\to\infty}\frac1{\log R}
             \int_{\{h\le2MR\}}\frac{\Gamma(h)}h
 \le E_0\cdot R_{\rm cur}.
\end{equation*}
Indeed on $F/G>a$ the factor $G/h$ is at most $1/a$, and $\partial h-\psi\partial G$ has bounded squared integral with weight $1/G$. The integral of $\Gamma(G)/G$ on $G\le R$ is $O(\log R)$. Thus the total error in replacing $\Gamma(h)/h$ by $\psi\Gamma(G)/G$ on this range is $O_{a,M}(1+\sqrt{\log R})$ before division by $\log R$. Letting $a$ decrease to zero in this estimate costs at most $a\nu_R(\mathcal J)$ on the omitted range. We conclude that
\begin{equation}\label{eq:compact-global-bound}
 \limsup_{R\to\infty}\int\min(F/G,M)\,d\nu_R
 \le E_0\cdot R_{\rm cur}.
\end{equation}

\subsection{Orders of graph derivatives}
We have not yet chosen the differential playing the role of the Wronskian in the example. Its columns will depend on the orders we find. We must therefore arrange at this stage that all the graph expressions we may use admit limits along the \emph{same} sequence.

Cover $X_1$ by finitely many compact subsets of charts with base coordinates $z,y_2,\ldots,y_n$ in which $dz$ is nonzero on the first marked line on a neighbourhood of the chosen compact set. Use a subordinate Borel partition to split the measures $\nu_R$. On each piece take the countable algebra
\[
 \mathcal A=\mathbf Q[z,y_2,\ldots,y_n,D_z^p y_j:
                  p\ge1,\ 2\le j\le n].
\]
Here we take formal polynomials and evaluate them on the given jets. Total differentiation $D_z$ is differentiation in the next marked line normalized by $dz=1$. The contact equations make it a derivation on $\mathcal A$.

Each $f\in\mathcal A$ at order $i$ is a ratio $P/(z')^d$ of invariant polynomials of weight $d$ on the parametrized jets, with local holomorphic coefficients. Indeed repeated application of $(z')^{-1}d/dt$ gives this assertion for graph derivatives, and homogenization gives it for polynomials. Restricting to directed jets as in Section~\ref{sec:compact-reduction} gives two holomorphic sections of $d u_i$ over the base ball. 

We use the same smooth metric for the two sections so the metric terms cancel in the difference of their logarithmic derivatives. On the chosen chart piece the denominator has negative log squared norm equal to $d$ times the logarithm of $H_i$ up to a bounded smooth term. This follows by factoring $z'$ through the first marked line. The logarithmic rate of the denominator is therefore finite in almost every limit by~\eqref{eq:compact-global-bound}.

For each piece record the tower points, $1/G$, and the pairs of ratios
\begin{equation*}
 (a_F,b_F)=\left(\frac FG,\frac{D_zF}{D_zG}\right)
   \in [0,\infty]\times\PP^1
\end{equation*}
for the countably many numerator and denominator logarithms and the global logarithms of $H_i$ and $B_i$ needed above. Here $D_z$ on smooth functions means the $(1,0)$ derivative in the marked direction, normalized by $dz=1$. At poles or where the denominator vanishes we assign the second coordinate the value zero, so that each pair is Borel. The set $D_zG=0$ has zero $\nu_R$-mass. Include the piece labels, with their compact chart sets, in the data. The pushforwards of $\nu_R$ to this finite union of compact metrizable products have bounded mass. Take a weak limit $\nu$ along a sequence $R\to\infty$.

\begin{lemma}[Sampling logarithmic orders]\label{lem:realize}
The limit measure has mass $H_l\cdot R_l$. For each recorded global divisor logarithm, the coordinate $a_F$ is finite almost everywhere and its integral is at most the degree of that divisor. For $\nu$-almost every tuple there is one sequence of regular infinite jets in the selected piece with $G\to\infty$ and $D_zG\ne0$, along which, for every $f\in\mathcal A$,
\begin{equation}\label{eq:compact-valuation}
 v(f)=\lim\frac{-\log|f|^2}{G}\in\mathbf R\cup\{+\infty\},
 \qquad
 \frac{D_z f}{fD_zG}\longrightarrow -v(f)
                  \quad\text{if }v(f)<\infty.
\end{equation}
\end{lemma}
\begin{proof}
The density formula gives the mass and concentration on $1/G=0$. For a global logarithm pass to the limit in~\eqref{eq:compact-global-bound} for the bounded continuous function $\min(a_F,M)$, and then use monotone convergence. For each of the recorded pairs and each integer $M>0$ and rational $\varepsilon>0$, consider the open set
\begin{equation*}
 \{a_F<M,\ \dist_{\PP^1}(a_F,b_F)>\varepsilon\}\,.
\end{equation*}
Its original masses tend to zero by~\eqref{eq:compact-ratio}, since spherical distance is bounded by a constant times Euclidean distance on the finite chart. The open-set inequality for weak convergence shows that it is null for $\nu$. Thus $a_F=b_F$ whenever $a_F$ is finite, simultaneously for all the recorded pairs outside a null set. 

Smooth local changes in the logarithms contribute at most $(\log R)^{-1}\int|\partial b|_\mu^2$ to the squared derivative error for a fixed smooth correction $b$ on the compact chart piece. The factor $\Gamma(G)$ in the sampling cancels its denominator.

Choose a tuple with these properties in the support of $\nu$. For each $n$ its open ball of radius $1/n$ has positive mass for all sufficiently late pushforwards in the weakly convergent subsequence. Choose successively increasing indices and a regular jet in the preimage of each such ball with $D_zG\ne0$. The one sequence so obtained works for all coordinates at once. 

All denominator coordinates have finite limits by the comparison with $H_i$. Subtract their logarithms from the numerator logarithms. The metric terms cancel, and $\partial\log|f|^2=\partial f/f$ wherever $f$ does not vanish. This proves~\eqref{eq:compact-valuation}, including the sign. Finite value implies eventual nonvanishing. All bounds used here are for one divisor at a time. No uniform bound on their degrees, or analytic arc realizing the sample, is required.
\end{proof}

\subsection{Changing the parameter}

Fix a tuple and a sequence as in Lemma~\ref{lem:realize}. At the cusp a suitable parameter was given by the slope. In general we will look for a coordinate $w$ on $X_{l-1}$ whose differential does not vanish on the limiting marked line. We will need to differentiate expressions in this coordinate even after identifying two expressions whose difference has infinite order.

The triangle inequality and multiplication give
\begin{equation*}
 v(f+g)\ge\min\{v(f),v(g)\},\qquad v(fg)=v(f)+v(g)\,.
\end{equation*}
Hence $\mathfrak p=\{f:v(f)=+\infty\}$ is prime. First work in the localization $\mathcal A_{\mathfrak p}$, that is, fractions whose denominators have finite value. It is stable under $D_z$ by the quotient rule, and~\eqref{eq:compact-valuation} holds for these fractions. The value passes to a valuation on $K=\operatorname{Frac}(\mathcal A/\mathfrak p)$, since representatives differing by a term of infinite value have the same value. We still have to show that differentiation passes to $K$.

We need a coordinate $w$ at the limiting point on $X_{l-1}$ such that $g=D_z w$ has $v(g)=-1$ and $v(w)\ge0$, with $w,g$ represented by such quotients. We give the construction since a change of parameter at just the first level need not suffice. Use the ambient \mbox{Demailly--Semple} tower of $T_X$, in which the tower of $V$ embeds by successive inclusion of subbundles.

Starting with the chosen base coordinates, at each projectivization select a coordinate $w_{i-1}$ on the preceding ambient level with differential nonzero on the limiting $i$th marked line. Use the old coordinates and ratios $D_z b/D_z w_{i-1}$ of the other coordinate derivatives as local coordinates, discarding redundant ones. This is the usual affine chart on the projectivized tangent bundle restricted to the directed bundle, so a subset gives a coordinate system.

Near the limiting marked line the absolute value $|D_z w_{i-1}|$ is comparable with the norm of the $i$th marked vector normalized by $dz=1$, hence with the exponential of half the logarithm of $H_i$. Its value is finite by the global divisor bound. Inductively each new ratio therefore has a denominator of finite value. 

At $i=l$ take $w=w_{l-1}$. Since the logarithm of $H_l$ is $G$, we get exactly $v(g)=-1$.

\begin{lemma}\label{lem:differential}
The derivation $D_z$ descends to $K$, and in $K$ we have $0\le v(w)<\infty$ and $v(D_zw)=-1$.
\end{lemma}
\begin{proof}
First work in~$\mathcal A_{\mathfrak p}$, before passing to the residue field. The element~$D_zg/g$ has a rate in~$\R\cup\{+\infty\}$ by localization. By~\eqref{eq:compact-valuation}, $D_zg/(gD_zG)\to1$, so~$-\log|D_zG|^2/G$ has the same limit~$a$. Take a rational constant~$r$ such that~$z+r$ has nonzero limit. Applying~\eqref{eq:compact-valuation} to~$z+r$ gives~$1/D_zG\to0$. This excludes~$+\infty$ and gives~$a\le0$.

If $f$ has infinite value, $1+fg^N\to1$ for every positive integer $N$. Apply~\eqref{eq:compact-valuation} to this expression and use boundedness of $D_zg/(gD_zG)$ to get
\begin{equation*}
 g^N D_zf/(D_zG)\longrightarrow0\,.
\end{equation*}
Its logarithmic rate is nonnegative, so $v(D_zf)\ge N+a$ for every $N$. This proves stability of the ideal of elements of infinite value. It also proves finiteness of $v(w)$ since $D_zw=g$ has finite value.
\end{proof}

\subsection{A differential of large order along the boundary}

We return to the inequality~\eqref{eq:target-HB}. The sections defining $B_i$ are products of first derivatives after division by the common fixed divisor of the full system. We will compare one of these sections with a Wronskian. In the graph parameter $z$ this amounts to finding a differential with a large pole relative to its weight.

By Lemma~\ref{lem:differential}, $K$ is the field of graph expressions modulo infinite value, $v$ is its real valuation, and a coordinate $w$ on the lifted chart satisfies
\begin{equation*}
 v(w)\ge0,\qquad g=D_z w,\qquad v(g)=-1 .
\end{equation*}
The alignment formula of Lemma~\ref{lem:realize} gives $D_zg/(gD_zG)\to1$ along the realizing sequence. The proof of Lemma~\ref{lem:differential} shows $D_zg$ has finite value. Set
\begin{equation*}
 \theta_0=g/(D_zg),\qquad D=\theta_0D_z,\qquad
 c=v(Dz)=v(\theta_0),\qquad b_0=v(Dw)=c-1 .
\end{equation*}
Along the realizing sequence we have~$\theta_0D_zG\to1$. Applying~\eqref{eq:compact-valuation} to a representative of~$f\in K^\times$ therefore gives~$Df/f\to-v(f)$. It follows that $v(Df)\ge v(f)$, with equality whenever $v(f)\ne0$. In particular $b_0\ge v(w)\ge0$ and $c>0$.

For an invariant differential $P$ of weight $d>0$ with rational polynomial coefficients in the base coordinates let $P_z$ denote evaluation in the graph parameter. If $\beta_i$ is the limiting ratio for the moving divisor $B_i$ in~\eqref{eq:target-HB}, the comparison of the divided sections $P^{m_i/d}$ and $(z')^{m_i}$ gives
\begin{equation}\label{e:beta}
 \beta_i\ge -v(P_z)/d
\end{equation}
once $i\ge\operatorname{ord}(P)$ and $d\mid m_i$, hence for all sufficiently large $i$ at fixed $P$. Indeed, in a common local frame on~$Z_i$ write
\[
        \sigma=\frac{(z')^{m_i}}{s_{F_i}},\qquad
        \tau=\frac{P^{m_i/d}}{s_{F_i}}\,.
\]
Since~$dz$ is nonzero on the limiting first line, the divisor identity~$m_i B_i=m_i\mu_i^*H_i-F_i$ gives~$-\log|\sigma|^2=m_i J_{B_i}+O(1)$ along the sequence. Now~$\tau/\sigma=P_z^{m_i/d}$ and~$\tau$ is locally bounded. Dividing~$-\log|\tau|^2$ by~$G$ and passing to the limit gives~$0\le m_i\beta_i+(m_i/d)v(P_z)$, as claimed. We seek polynomials for which this lower bound approaches one, with a bound on the order independent of the sample.

\subsection{The Wronskian}
At the cusp we obtained distinct orders by adjoining powers of $x$ to two columns. Here we know the value $c$ of $Dz$, but the coordinate $z$ itself can have a nonzero constant term. We shall use the fact that translating $z$ leaves the determinant unchanged. This allows us to assign weight $c$ to an auxiliary variable in its place.

Write $A=\gr_v K$ for the graded ring of initial terms. Its degree $s$ part consists of elements of value at least $s$ modulo those of value strictly greater than $s$. Each nonzero homogeneous element is invertible. The derivation induced by $D$ will be denoted by $\partial$. It preserves degrees and kills no nonzero homogeneous element of nonzero degree. Let $K_0=A_0$ and let $C$ be the field of constants of $(K_0,\partial)$.

\begin{lemma}\label{l:det}
Suppose $h_0,\ldots,h_{N-1}\in K^\times$ have values in $[0,c)$ and their initial terms are linearly independent over $C$. For an integer $M\ge0$ the determinant with columns $h_i z^p$, $0\le i<N$, $0\le p\le M$, and rows of successive $D$-derivatives starting at zero satisfies
\begin{equation}\label{e:det}
 v\left(\Wr_D(h_i z^p)_{i,p}\right)
       =\sum_{i,p}(v(h_i)+pc).
\end{equation}
\end{lemma}

\begin{proof}
Introduce $T$ in $K[T]$ with $DT=Dz$ and give a polynomial $\sum a_j T^j$ the weight $\min_j(v(a_j)+jc)$. The derivation preserves this filtration. On the associated graded ring $A[S]$ it acts by $\partial S=\alpha:=\ini(Dz)$, of degree $c$. 

The determinant $\Wr_D(h_i T^p)$ is independent of $T$. Indeed $T\mapsto T+r$ for $r\in\mathbf Q$ commutes with $D$ and acts on the columns by triangular matrices with diagonal one. Evaluation at $T=z$ is a differential homomorphism, so this constant polynomial equals the determinant in~\eqref{e:det}.

Put $U_i=\ini(h_i)$. In the degree on the right of~\eqref{e:det} the component of the determinant is $\Wr_\partial(U_i S^p)$. We must check that it is nonzero. We use the elementary criterion that a Wronskian in a differential field of characteristic zero vanishes exactly for dependence over the field of constants. Indeed dividing the inputs by the first multiplies the determinant by a nonzero factor. Expansion along the column of $1$ reduces the assertion to the derivatives of the remaining ratios, by induction.

Let $E=\Frac A$. The least degree of a nonzero finite sum extends by subtraction to a valuation on $E$. The leading term of a fraction is a homogeneous element of $A$, since homogeneous denominators are invertible. The quotient rule shows that if the derivative of this leading term is nonzero it is the leading term of the derivative. The constants of $E$ are exactly $C$. In fact a constant must have initial term killed by $\partial$, hence of degree zero and in $C$. Subtract that term. Any nonzero remainder would have positive degree and could not be constant.

If $\alpha$ has a primitive in $E$, it has a homogeneous primitive $u$ of degree $c$. Indeed a leading term of degree below $c$ must be killed by $\partial$, hence can be subtracted as a constant. The remaining leading term must have degree $c$ and derivative $\alpha$. Specializing $S=u$ is now a differential homomorphism. The elements $U_i u^p$ are independent over $C$, since different $p$ give disjoint degree intervals $[pc,(p+1)c)$ and multiplication by $u^p$ preserves independence within each interval. Their Wronskian is nonzero.

If $\alpha$ has no primitive in $E$, the constants of $E(S)$ are still $C$. Otherwise expand a nonconstant rational first integral at infinity as $a_nS^n+a_{n-1}S^{n-1}+\cdots$. The leading coefficient belongs to $C$, and after subtracting it if $n=0$ we may take $n\ne0$. The next coefficient satisfies $\partial a_{n-1}=-n a_n\alpha$, giving a primitive. This contradiction proves the assertion. Now the $U_i S^p$ are independent over $C$ by polynomial independence. This proves~\eqref{e:det} in both cases.
\end{proof}

\subsection{The choice of the columns}
Fix an integer $L\ge2$. We want independent initial terms of values in $[0,c)$, with at most $L$ columns before adjoining the powers of $z$. Recall that $v(Dw)=b_0=c-1$. If $b_0>0$, put
\begin{equation*}
 N=\min\{L,\lceil c/b_0\rceil\},\qquad h_i=(Dw)^i,\qquad 0\le i<N .
\end{equation*}
Their values $ib_0$ are distinct and less than $c$, so their initial terms are independent.

If $b_0=0$ we cannot separate the columns by their values. Take $N=L$ and $h_i=w^i$. Since $0\le v(w)\le v(Dw)=0$, we have
\[
             \ini(w)\in K_0,\qquad \partial\ini(w)=\ini(Dw)\ne0 .
\]
Thus $\ini(w)$ is transcendental over $C$. Indeed, in characteristic zero an element algebraic over a field of constants has zero derivative. This proves independence also in this case. In both cases Lemma~\ref{l:det} applies with $v(h_i)=i(c-1)$.

For the cusp~$z=s^2$, $w=s$, take the order in~$s$. The normalization gives~$D=-s\,d/ds$, $b_0=1$ and~$c=2$. The two columns before multiplication by powers of~$z$ are~$1,-s$. Adjoining the powers of $z$ gives the even and odd powers of $s$ used at the beginning of the section, up to signs and a common factor.

For fixed $N$ present the finitely many $h_i$ as ratios $(P_i)_z/Q_z$ of invariant polynomials of one weight $d$ with $Q_z\ne0$, by the homogenization of graph expressions above. Set $n=N(M+1)$ and $m=n(n-1)/2$. The ordinary source Wronskian $W$ of the $P_i z^p$, with derivative orders $0,\ldots,n-1$, has weight $nd+m$ by the triangular chain rule. Here $z$ is a base coordinate, so its powers cost no jet weight. Evaluation in graph parameter, the Leibniz rule and $D=\theta_0D_z$ give
\begin{equation*}
 W_z=Q_z^n\theta_0^{-m}\Wr_D(h_i z^p)_{i,p}.
\end{equation*}
Both changes are triangular row operations with the displayed diagonal factors. Since~$\sum_i v(h_i)=N(N-1)(c-1)/2$, Lemma~\ref{l:det} gives the exact identity
\begin{align*}
 \frac{-2v(W_z)}{n}
 &= (n-1)c-2v(Q_z)-(N-1)(c-1)-Mc\\
 &= (N-1)(Mc+1)-2v(Q_z).
\end{align*}
Dividing by the weight of the Wronskian we therefore obtain
\[
  \frac{-v(W_z)}{nd+m}
    =\frac{(N-1)(Mc+1)-2v(Q_z)}{n-1+2d}.
\]
We have kept the term involving the common denominator. On the original tower we can choose a presentation for which $v(Q_z)\le0$. When we blow up a point in Section~\ref{sec:blow}, this term will account for the intersection with the exceptional divisor.

\subsection{The estimate at finite order}\label{sec:finite}

The choice of the columns depended on the tuple. To integrate~\eqref{e:beta} we have to use the same order $i$ for all tuples. We now bound the required weight in terms of $l,L$ and $M$ alone.
Set~$r_0=0$, $r_{j+1}=4r_j+1$ and~$E_l=4r_{l-1}+3$. Write
\begin{equation*}
 \lambda_{l,L,M}=\left(1-\frac1L\right)\frac{M+1}{M+1+2E_l}\,.
\end{equation*}

\begin{proposition}\label{prop:quant}
For any compatible system, $l\ge1$ and integers~$L\ge2$, $M\ge0$,
\begin{equation*}
 d_i-t_1\ge\lambda_{l,L,M}(t_l-t_1)
 \qquad\text{if }\ i\ge2L(M+1+E_l)\,.
\end{equation*}

\end{proposition}
\begin{proof}
If~$t_l=t_1$, use~$d_i\ge t_1$. Otherwise work at a sample for~$H_l$. We first bound the weight of the common denominator and then its order of vanishing.

\emph{Denominators.} The initial coordinates are polynomials of weight zero with denominator one. For use in Section~\ref{sec:blow}, allow more generally ratios of base polynomials with denominators of value at most~$e\ge0$, provided the chosen chart derivatives~$D_z w_{j-1}$ still have finite nonpositive values and~$v(D_z w)=-1$. Here we take~$e=0$.

Each chosen affine coordinate at level~$j\le l-1$ is a ratio~$P_z/Q_z$ of equal weights at most~$r_j$, with~$v(Q_z)\le4^j e$. Indeed, given coordinates represented by~$P/Q$ and~$R/S$, taking the second as the next parameter gives the derivative ratio
\begin{equation*}
            \frac{\Wr(Q,P) S^2}{\Wr(S,R) Q^2}\,.
\end{equation*}
The two weights are equal and at most~$4r_j+1$. In graph parameter the denominator is~$S_z^2Q_z^2D_z(R_z/S_z)$, of value at most~$4^{j+1}e$. Old coordinates satisfy the same enlarged bounds. This proves the induction.

In particular, if~$P/Q$ represents~$w$, then~$g=D_z w$ is represented by
\begin{equation*}
 \frac{P_g}{Q_g}=\frac{\Wr(Q,P)}{z'Q^2},
 \qquad Dw=\frac{g^2}{D_zg}
       =\left(\frac{z'P_g^2}{\Wr(Q_g,P_g)}\right)_{\!z}.
\end{equation*}
The first pair has weight at most~$2r_{l-1}+1$ and denominator value at most~$2\cdot4^{l-1}e$. The second has weight at most~$E_l$ and denominator value at most~$4^l e$, since~$v(D_zg)=-1-c$. The same bounds hold for~$w$. Raising the denominator of the chosen generator to the power~$N-1$ gives the common presentation above with
\begin{equation*}
                 d\le(N-1)E_l,\qquad v(Q_z)\le(N-1)4^l e .
\end{equation*}

\emph{The order detected by the determinant.} The exact identity gives
\begin{equation}\label{eq:denominator-cost}
 \frac{-v(W_z)}{nd+m}
 =\frac{(N-1)(Mc+1)-2v(Q_z)}{n-1+2d}
 \ge \lambda_{l,L,M}-\frac{2\cdot4^l e}{M+1}.
\end{equation}
For the first term, if~$N=L$, use~$c\ge1$ and~$n-1+2d\le L(M+1+2E_l)$. If~$N<L$, then~$(N-1)c\ge N$, so the numerator without the denominator cost is at least~$n-1$. Now~$n-1\ge(N-1)(M+1)$ and~$d\le(N-1)E_l$. The same lower bound on~$n-1$ controls the cost in both cases.

The order of~$W$ is at most~$d+n-1$, since each derivative variable has order equal to its weight. Its weight~$nd+m=n(2d+n-1)/2$ divides~$i!$ if~$i\ge 2n+2d$, since~$n!(2d+n-1)!$ divides~$(2n+2d-1)!$. The hypothesis on~$i$ ensures both conditions and~$i\ge l$. 

Thus~\eqref{e:beta} applies to~$W$. All graph expressions used here lie in the localization of the countable algebra sampled in Lemma~\ref{lem:realize}. The polynomial can depend on the tuple, but the bound is for the same measurable function~$\beta_i$ at every tuple. With~$e=0$ we obtain
\begin{equation*}
 d_i-t_1=B_i\cdot R_i'\ \ge\int\beta_i\,d\nu
       \ge\lambda_{l,L,M}\,\nu(1)=\lambda_{l,L,M}(t_l-t_1),
\end{equation*}
by~\eqref{eq:compact-global-bound}. This proves the proposition.
\end{proof}

\begin{proof}[Proof of Theorem~\ref{prop:raw-compact}]
For fixed~$l$ take~$L=k$, $M=k-1$ with~$k\ge2$ in Proposition~\ref{prop:quant}. Then
\begin{equation*}
 d_i-t_1\ge\frac{k-1}{k+2E_l}(t_l-t_1)
       \qquad\text{for }\ i\ge 2k(k+E_l).
\end{equation*}
Let~$i\to\infty$ and then~$k\to\infty$. This gives~\eqref{eq:target-HB}, that is, $d_\infty\ge t_l$ for every~$l$. Taking the supremum over~$l$ gives equality of the two limits, even when they are infinite. In the finite case~$F_i\cdot R_i'/m_i=t_i-d_i\to0$.
\end{proof}

\section{Curvature and degree}\label{sec:dual}

Let $C$ be a smooth compact directed curve in $X$. If a metric on $u_i$ is smooth along the lift of $C$ and its curvature there dominates $\delta\pi_{0i}^*\omega$ in the directed directions, integration gives
\[
                   \delta\le\frac{2g(C)-2}{\int_C\omega}.
\]
Suppose we want a better lower bound in some tangent directions than in others. We can replace $\delta$ by $\delta+q$, where $q$ is a continuous function on $X_1$. We then have to subtract from the right hand side the mean of $q$ on the tangent lift, taken with respect to the area of $C$.

We ask to what extent these necessary conditions become sufficient if we test on all compatible systems in place of compact curves. We allow $q$ to be a real continuous function on $X_j$ for any fixed $j\ge0$. Use the same letter for its pullbacks to higher orders, their modifications and $\cJ$. For $i\ge\max(1,j)$ let $\kappa_i(q)$ be the supremum of the real numbers $\delta$ for which $u_i$ admits a metric with quasi-plurisubharmonic weights, smooth on $X_i^{\reg}$, and
\begin{equation}\label{eq:k}
 \Theta(u_i)\ge(q+\delta)\pi_{0i}^*\omega+b_i\omega_i
 \quad\text{along } V_i,\qquad b_i>0\,.
\end{equation}
Here~$\omega_i$ is a smooth Hermitian form. The inequality means that contraction of the difference with~$\xi,\bar\xi$ gives a nonnegative measure for every smooth local section~$\xi$ of~$V_i$. The curvature has measure coefficients since the weights are quasi-plurisubharmonic. Write~$\kappa(q)=\sup_i\kappa_i(q)$ and~$\kappa_i=\kappa_i(0)$. We allow empty suprema to be~$-\infty$.

For~$P\in\{\ddc,d\}$ write~$\cG_i^P$ for the positive directed currents at level~$i$ with unit base mass, zero boundary mass and~$PR=0$. Define
\begin{align*}
 Q_i(R)&=R(q\pi_{0i}^*\omega),\\
 a_i^P(q)&=\inf_{R\in\cG_i^P}\bigl(d_i(R)-Q_i(R)\bigr),\\
 h_i^P(q)&=\inf_{R\in\cG_i^P}\bigl(u_i\cdot R-Q_i(R)\bigr).
\end{align*}
The cost~$Q_i$ is unchanged by projection down to any order at least~$j$. Thus both sequences increase. On a compatible system~$Q_i=\int q\,d\mu$.

The two degrees enter in different ways. Integrating a metric inequality tests the degree of $u_i$. To construct a metric we will work on $Z_i$ and use the moving class $M_i$. The two estimates need only agree in the limit.

\begin{theorem}[Curvature duality]\label{thm:dual}
For every compact directed manifold as above and either closure condition,
\begin{equation}\label{eq:var}
 \sup_i a_i^P(q)=\sup_i h_i^P(q)
 =H_P(q):=\inf_{R:\,PR_i=0}\left(t_\infty(R)-\int q\,d\mu_R\right),
\end{equation}
where the last infimum runs over compatible systems and is attained if finite. Moreover
\begin{equation}\label{eq:vari}
 a_i^{\ddc}(q)\le\kappa_i(q)\le h_i^{\ddc}(q),\qquad
 \lim_i\kappa_i(q)=\kappa(q)=H_{\ddc}(q)\le H_d(q)\,.
\end{equation}
\end{theorem}

\begin{proof}
\emph{The two infima.} The first two quantities in~\eqref{eq:var} are bounded above by the third, and the first is at most the second. 

Suppose~$A=\sup_i a_i^P(q)$ is finite. Choose currents with~$d_i-Q_i\le A+1/i$. The moving degrees are bounded above by~$A+1+\|q\|_\infty$. In Lemma~\ref{lem:compactness} the base trace probabilities at order~$j$ pass to the limit unchanged by the removal of vertical mass. Hence~$Q_i$ along the chosen subsequence tends to~$\int q\,d\mu$. The same lower semicontinuity argument~\eqref{eq:lsc} gives~$d_k\le A+\int q\,d\mu$ for each fixed~$k$. 

Theorem~\ref{prop:raw-compact} gives~$t_\infty\le A+\int q\,d\mu$. This proves attainment and equality. The lower bound for~$u_1$ excludes~$A=-\infty$ since~$M_1=u_1$ and~$M_i-u_1$ is effective on the resolution. The case~$A=+\infty$ follows from the initial inequalities.

\emph{From a metric to a degree bound.} Fix a metric satisfying~\eqref{eq:k} and a smooth reference curvature~$\theta_i^0$. The weight may have poles on the boundary. To arrange that its lower truncations are smooth there, add to the relative weight a small positive multiple of~$\log\|s_{\Delta_i}\|^2$ for the reduced boundary divisor, omitting this term if the boundary is empty. The strict positive term absorbs its smooth curvature error on the regular part. The modified weight tends to~$-\infty$ at the boundary, since the original weight is bounded above locally. 

Truncate smoothly and convexly from below relative to the reference metric. The resulting smooth curvature on the regular locus dominates
\begin{equation*}
 (1-\lambda)\theta_i^0+\lambda(q+\delta)\pi_{0i}^*\omega
 \qquad\text{on }V_i\,,
\end{equation*}
where the derivative~$\lambda$ of the truncation lies in~$[0,1]$ and tends to one there. Pair with~$R\in\cG_i^{\ddc}$ and use dominated convergence in this lower bound. This proves~$u_i\cdot R\ge Q_i(R)+\delta$.

\emph{From a degree bound to a metric.} Fix~$\delta<a_l^{\ddc}(q)$ at an order~$l\ge\max(1,j)$ and suppose there is no metric satisfying~\eqref{eq:k}. We would like to apply separation to $M_l$ in the directions
\begin{equation*}
 W_z=\{\xi\in T_{Z_l,z}\mid d\mu_l(\xi)\in (V_l)_{\mu_l(z)}\}.
\end{equation*}
The difficulty is that $\Phi_l$ may contract a curve in the exceptional locus. The integral of the curvature of $M_l$ over such a curve would be zero, as would the integral of a form pulled back from $X$. A separating current supported on this curve would give no information about the infimum defining $a_l^{\ddc}(q)$. We first perturb $M_l$ to make its curvature strictly positive in every direction vertical over $X$.

Choose a rational line bundle $A_l$ with smooth curvature strictly positive on $\ker dp_l$ and with $\mu_l^*u_l-A_l$ represented by an effective boundary divisor. Start with a weighted average of the $u_i$, $i\le l$, with rapidly decreasing positive rational weights. It is relatively ample over $X$ by successive projectivization. Pull it back and subtract a small positive rational multiple of an effective exceptional divisor whose negative is relatively ample over $X_l$. This gives the desired bundle by the marked-line divisor identities. 

With~$l$ fixed, choose~$C_l$ independently of the perturbation parameter~$a$ below so that~$\theta_{A_l}\ge-C_l p_l^*\omega$. The metric on $M_l$ induced from a Hermitian metric on $\mathcal E_l$ has semipositive curvature along $\ker dp_l$. Thus $L=(1-a)M_l+aA_l$ has a reference curvature~$\Theta_L^0$ positive there for any rational $0<a<1$.

\emph{Descent of the metric.} Let us check that a metric on $L$ suffices. Suppose a smooth representative $\Theta_L$ of the curvature of $L$, obtained by changing its metric, satisfies $\Theta_L-(q+\delta)p_l^*\omega>0$ on $W$. Write $\beta$ for the squared norm form of orthogonal projection onto $V_l^\perp$ for $\omega_l$. There are $C,c>0$ with
\begin{equation*}
 \Theta_L-(q+\delta)p_l^*\omega+C\mu_l^*\beta\ge c\mu_l^*\omega_l\,.
\end{equation*}
Indeed the kernel of the correcting form is $W$ and the unit tangent bundle is compact. Let $D$ be the effective rational divisor representing $\mu_l^*u_l-L$. Fix a smooth reference metric on $u_l$ of curvature $\theta$ and give $D$ the induced metric. Poincar\'e--Lelong gives
\begin{equation*}
 \Theta_L+[D]=\mu_l^*\theta+\ddc\log\|s_D\|^2\,,
\end{equation*}
where we take a multiple of $D$ and divide the logarithm by the same multiple. The pushforward $\varphi=(\mu_l)_*\log\|s_D\|^2$ is locally integrable, as one sees by pulling back a smooth volume form. Adding $[D]$ to the left hand side of the preceding curvature inequality and pushing forward gives
\begin{equation*}
 \theta+\ddc\varphi\ge (q+\delta)\pi_{0l}^*\omega+c\omega_l-C\beta\,.
\end{equation*}
Thus $\varphi$ has a quasi-plurisubharmonic representative, smooth on the regular locus. The term $C\beta$ vanishes along $V_l$, giving the desired lower bound.

\emph{Separation.} By hypothesis no such representative exists. We can therefore separate the affine space of evaluations of $\Theta_L^0-(q+\delta)p_l^*\omega+\ddc f$, for real smooth $f$, from the open cone of strictly positive continuous functions on the compact space of unit directions in $W$. This space is closed in the unit tangent bundle even where the dimension of $W$ changes. Hahn--Banach separation gives a nonzero positive measure, since the second set is an open positive cone. Its integral against $\ddc f$ is zero by arbitrary real scaling of $f$. Evaluation of forms therefore gives a positive $\ddc$-closed current $S$ directed by $W$ with
\begin{equation*}
 L\cdot S\le S((q+\delta)p_l^*\omega)\,.
\end{equation*}

We now use the perturbation. Above the boundary every direction in $W$ lies in $\ker dp_l$. The restriction there has zero base mass and strictly positive $L$-degree if nonzero. Discard it by Lemma~\ref{lem:strict}. 

The remaining current is nonzero and has positive base mass, since otherwise it too would be vertical. Normalize it to base mass one and push it forward by $\mu_l$ to obtain $R_l^{(l)}$. Its strict transform is the normalized current. Thus
\begin{equation*}
 d_l(R_l^{(l)})-Q_l(R_l^{(l)})\le
 \frac{\delta+a(C_l+\|q\|_\infty)}{1-a}\,.
\end{equation*}
Taking~$a$ sufficiently small contradicts~$\delta<a_l^{\ddc}(q)$. This proves the other fixed-order inequality. The two increasing bounds have the same limit, and~$\cG_i^d\subset\cG_i^{\ddc}$, proving~\eqref{eq:vari}.
\end{proof}

\subsection{Recovering individual measures}
For $q=0$ the theorem recovers the least limiting degree. By varying $q$ we can prescribe the trace itself. In fact, for a probability $\lambda$ on $\cJ$, put $\mathcal E_P(\lambda)=t_\infty(R)$ if $\lambda$ is the trace of a compatible system with closure condition $P$, and $+\infty$ otherwise. This is well defined by~\eqref{eq:st0}.

\begin{corollary}\label{cor:recover}
The finite sublevel sets of~$\mathcal E_P$ are compact and convex. For every probability~$\lambda$ on~$\cJ$,
\begin{equation}\label{eq:recover}
 \mathcal E_P(\lambda)
   =\sup_{q\ \mathrm{continuous\ cylinder}}\left(H_P(q)+\int q\,d\lambda\right).
\end{equation}
In particular when~$P=\ddc$ all terms in this supremum can be obtained from finite-order metric inequalities.
\end{corollary}

\begin{proof}
A sequence of systems of degree at most~$B$ has moving degrees at most~$B$ at the diagonal orders. Apply Lemma~\ref{lem:compactness}. Every fixed trace marginal converges along the subsequence to the marginal of the resulting system, whose degree is at most~$B$ by Theorem~\ref{prop:raw-compact}. Density of cylinders gives compactness. Linearity of the trace and of the degrees before passage to the limit gives affinity on the finite domain. Thus the epigraph, extended by~$+\infty$ outside probabilities, is closed and convex in the product of the weak star space of signed measures with~$\R$.

The inequality from right to left follows from~\eqref{eq:var}. If the epigraph is empty both sides are infinite. Otherwise strictly separate~$(\lambda,c)$ below it from the epigraph by a continuous linear functional. With the larger values on the epigraph, the coefficient of height is nonnegative. It may be made positive by an arbitrarily small perturbation since the heights there are bounded below. Normalize the functional to~$(\mu,t)\mapsto t-\int q\,d\mu$. Approximation of~$q$ uniformly by continuous cylinders preserves strict separation since the measures are probabilities. Thus~$c<H_P(q)+\int q\,d\lambda$ for some cylinder. Let~$c$ tend to~$\mathcal E_P(\lambda)$.
\end{proof}

\subsection{The cost of prescribing a jet}
Suppose~$C_X<\infty$. Combining~\eqref{eq:GB} with~\eqref{eq:var} gives
\begin{equation}\label{eq:cost}
 \kappa(q)=\inf_R\int_{\cG}\left(\frac{2}{s(J)^2}-q(J)\right)d\mu_R(J)\,,
\end{equation}
over compatible systems of finite degree. For example, take~$q\in C(X_j,\R)$ satisfying~$q\le 2/s_j^2$ on the regular part, where~$s_j$ prescribes only the first~$j$ marks. Since~$s_j\ge s$, we have~$\kappa(q)\ge0$. For every~$\varepsilon>0$ and all sufficiently high orders there is therefore a metric with curvature at least~$(q-\varepsilon)\pi_{0i}^*\omega+b_i\omega_i$ along~$V_i$. 

At order one~$1/s_1$ is the directed Kobayashi--Royden norm of an~$\omega$-unit vector in the prescribed line, by the disk definition~\cite[Definition~2.1]{dem}. This permits different curvature bounds in different directions. The metric varies with the bound and the order. The curvature of the Grauert metric itself is a separate question~\cite[Problem~8.14]{dem}.

There is also a formula with no currents in the minimization. Extend~$q(J(f))g_0(f)$ by zero at critical centres and constant disks. This defines a continuous function since~$q$ is a bounded cylinder. For either closure condition,
\begin{equation}\label{eq:weighted-disk}
 H_P(q)=\inf_{\substack{m\in\cS_P\\ \int g_0\,dm>0}}
      \frac{2-\int q(J(f))g_0(f)\,dm(f)}{\int g_0\,dm}\,.
\end{equation}
In fact the reconstruction~\eqref{eq:construct} divided by its base mass gives a system of cost at most the displayed quotient. Conversely~\eqref{eq:weight} followed by normalization to probability gives exactly the cost of the original finite-degree system, by~\eqref{eq:GB} and Theorem~\ref{thm:haar}. In particular the infimum is attained if finite.

Combining this with Lemma~\ref{lem:green} gives a test for the curvature bound using just disks. Define
\begin{equation*}
 A(q,\delta)=\lim_{r\to1}\max_{f\in\mathscr D}
 \frac{1}{L_r}\int_{\D}G_r(z)\big(q(f_j(z))+\delta\big)f^*\omega(z)\,,
\end{equation*}
with value zero inside the maximum for constant maps. This limit exists by~\eqref{eq:green-limit} applied to~$(q(J(f))+\delta)g_0(f)$. Then
\begin{equation}\label{eq:disk-test}
                 \delta\le\kappa(q)\quad\Longleftrightarrow\quad A(q,\delta)\le2\,.
\end{equation}
Indeed, by~\eqref{eq:weighted-disk} the inequality on the left says precisely that the integral of this continuous function is at most two for every stationary probability. Measures of zero mean squared speed impose no constraint. Thus the threshold is sharp, even though a metric at the threshold need not occur at any prescribed order.

\section{Two criteria for hyperbolicity}\label{sec:criteria}

The curvature estimate and the degree estimate of the preceding section give two ways of expressing hyperbolicity. In the first we ask for a metric at some finite level. In the second we test on all geometric lifts of currents. We begin with the metric since in this case the converse is already known.

\subsection{The metric criterion}
At an immersed centre the marked line~$\cO_{X_j}(-1)_{f_j(0)}$ is generated by~$f_{j-1}'(0)$. At a critical centre of~$f_{j-1}$ we first divide the components of its derivative by their common vanishing factor and then evaluate at zero, as in~\cite[(4.6)]{dem97}. For example, if~$f(t)=\gamma(t^2)$ with~$\gamma$ immersed, the derivative at zero vanishes at every level, whereas the marked lines agree with those of~$\gamma$. 

Following~\cite[Definitions~8.3, 8.4 and 8.12]{dem}, we say that $(X,V)$ has \emph{nondegenerate negative $j$-jet curvature} if there is a metric $h$ on this bundle whose dual has quasi-plurisubharmonic weights, locally bounded on $X_j^{\reg}$, and satisfies
\begin{equation*}
        \Theta_{h^{-1}}\big(\cO_{X_j}(1)\big)\ge b\,\omega_j
                  \quad\text{along } V_j
\end{equation*}
in the sense of currents for a Hermitian form $\omega_j$ on $X_j$ and a number $b>0$. The metric may degenerate along $\Delta_j$. The condition of negative \emph{total} jet curvature would require the inequality in every tangent direction of $X_j$. For the stronger total curvature hypothesis and its relation to ampleness of~$K_X$ in the projective case, see Golota~\cite{gol}.

\begin{corollary}[Demailly's curvature criterion]\label{thm:main}
A compact directed manifold~$(X,V)$ as in Section~\ref{sec:idea} is hyperbolic if and only if it has nondegenerate negative~$i$-jet curvature for all sufficiently large~$i$. If~$C_X<\infty$, then for each~$\delta<2/C_X^2$ and all sufficiently large~$i$ one may impose~\eqref{eq:k} with~$q=0$ and smoothness on the regular part.
\end{corollary}

\begin{proof}
Suppose~$(X,V)$ is hyperbolic, so that~$s\le C_X<\infty$. For every compatible system of finite degree, Proposition~\ref{p:upper} gives
\begin{equation*}
 t_\infty\ge 2\int_{\cG}s^{-2}\,d\mu\ge2/C_X^2\,.
\end{equation*}
The same lower bound holds for infinite degree. By Theorem~\ref{thm:dual}, $\lim_i\kappa_i=H_{\ddc}\ge2/C_X^2$. Thus each~$\delta<2/C_X^2$ is admissible at every sufficiently large order.

Conversely, Demailly's Ahlfors--Schwarz argument~\cite[Theorem~8.8]{dem} gives hyperbolicity from such a metric at any one order. Let us explain the restriction of the curvature inequality to a directed disk. Work first near a point at which the disk is immersed. Extend the tangent of its lifted disk locally to a nonvanishing holomorphic section of~$V_i$ and straighten this section. 

In these coordinates the curvature inequality in that direction has constant differential operator~$\partial_1\bar\partial_1$. Convolve the weight with radial smooth approximate identities and restrict to the coordinate disk. Local boundedness there and pointwise convergence of the regularizations of the quasi-plurisubharmonic weight give the asserted inequality in the limit. 

Across isolated critical points use the subharmonic extension theorem after subtracting a local potential for the smooth lower bound. The weight is locally bounded above and the disk is regular off these points.
\end{proof}

This addresses~\cite[Conjecture~7.13]{dem97} and~\cite[Conjecture~8.13]{dem} for holomorphic subbundles. Demailly's examples~\cite[Theorem~8.2]{dem97} show that the order cannot be fixed uniformly even for projective surfaces. On a compact hyperbolic curve with its Poincar\'e form the tower is constant and~$u_i=K_X$. Integration excludes an extra strictly positive term at~$\delta=2$, so the strict endpoint matters.

\subsection{Disks tangent to an analytic cone}
In constructing the tower we used that $V$ is a subbundle. In applying the curvature criterion we may want to restrict only the disks. To distinguish these two uses, consider the absolute tower, i.e. the tower of $T_X$, and impose an analytic condition on the velocities of the disks. The metric in the following statement is defined on an open subset of this smooth ambient tower.

\begin{corollary}\label{cor:cone}
Let $\mathcal C\subset T_X$ be a closed complex analytic cone, invariant under complex scalar multiplication, on a compact complex manifold. Suppose there is no nonconstant entire curve with velocity in $\mathcal C$. In the absolute tower of $X$, let $S_i$ be the closure in the ordinary topology of the regular lifts of germs with velocity in $\mathcal C$. For some $i\ge1$ there is a metric on $\cO_{X_i}(-1)$ on a neighbourhood of $S_i$, smooth on the regular locus there, with quasi-plurisubharmonic dual weights and with dual curvature strictly positive along the absolute directed bundle on that neighbourhood.
\end{corollary}
\begin{proof}
If there are no regular constrained germs, the neighbourhood condition is vacuous. Otherwise let~$C_{\mathcal C}>0$ be the supremum of~$|f'(0)|_\omega$ over disks with velocity in~$\mathcal C$. We have~$C_{\mathcal C}<\infty$. Otherwise Brody reparametrization~\cite[Lemma~1.7 and Corollary~1.8]{dem} yields a nonconstant entire limit, whose velocity stays in $\mathcal C$ by scalar invariance, closedness and local convergence of derivatives.

Use the absolute tower in Section~\ref{sec:compact-reduction}. In the separation proof of Theorem~\ref{thm:dual} restrict the compact set of directions to points over~$S_l$, with~$q=\delta=0$. Strict positivity there suffices on a neighbourhood by compactness and properness of the modification. If the conclusion fails at every order, the obstruction currents can be chosen supported over~$S_l$ with moving degree at most~$1/l$. Lemma~\ref{lem:compactness} and Theorem~\ref{prop:raw-compact} give a compatible system with~$t_\infty\le0$ supported at each level on~$S_i$, since projections send~$S_l$ into~$S_i$.

An immersed convergent germ whose successive lifts are in $S_i$ has velocity in $\mathcal C$. In graph coordinates its normalized finite jets are limits of jets of constrained graphs, since the chosen coordinate is a valid parameter for nearby first marks. Every Taylor coefficient of every local defining equation of $\mathcal C$ applied to the position and velocity depends on only finitely many of these coefficients. All these equations therefore vanish identically on the germ. 

On its continued surface in $X_\ell$, the projected map remains constrained by the identity theorem for the analytic inverse image of $\mathcal C$ in local tangent coordinates. This includes points of ramification by closedness.

By Proposition~\ref{prop:radius} almost every mark therefore represents a constrained germ. For these germs the proof of Lemma~\ref{l:cover} applies with the constrained disk family. The projection of the uniformizing disk is constrained, by the same continuation argument. 

To apply Proposition~\ref{p:upper} set~$\Lambda=0$ on all relative graphs whose projection is constant or fails the constraint. Membership is Borel by the countably many Taylor equations and is constant along each connected graph disk. Thus the same uniform derivative bounds hold and the curvature inequality is needed only almost everywhere. The upper area estimate yields~$t_\infty\ge 2/C_{\mathcal C}^2>0$, a contradiction.
\end{proof}

For an arbitrary analytic cone the metric is defined near $S_i$ in the absolute tower. Suppose $\mathcal C=V$ is an analytic linear structure, a subbundle on the dense open set $X^\circ=X\setminus\operatorname{Sing}(V)$. Demailly's tower is the closure of the tower over $X^\circ$~\cite[Definition~6.12]{dem}. Its $i$th level lies in $S_i$ by density of regular jets over~$X^\circ$.

Here is a local example in which the inclusion is strict. In coordinates $(z,u,v)$ take the closure of the span of $u\partial_z+v\partial_u+u^2\partial_v$. At $u=v=0$ its fibre is the plane spanned by $\partial_z,\partial_u$, as is seen by taking limits of the lines $[u:v:u^2]$. Thus the straight $z$-axis is constrained. Off the singular axis a graph over $z$ must have $u\ne0$, and its components satisfy $u u'=v$ and $v'=u$. Differentiation gives
\begin{equation*}
 (u')^2/u=1-u'',\qquad 3u'u''+uu'''=u'\,.
\end{equation*}
For jets tending to the straight third jet one would have $u'\ne0$ eventually and $u/u'\to0$ by the first identity. Dividing the second by $u'$ gives a contradiction. Thus the third jet of this constrained germ need not belong to the tower obtained by closure over the nonsingular locus.

\subsection{The geometric index}
Take now $V=T_X$ and let $X$ be a compact K\"ahler manifold of dimension $n\ge1$ with K\"ahler form $\omega$. For the lifts of the normalization of a curve the negative of the limiting tautological degree, before normalization by area, is the Euler characteristic of the normalization. Dinh, Nguyen and Vu extend the definition to currents by considering all possible lifts at a given order.
We recall the conventions of Dinh, Nguyen and Vu~\cite[Definition~4.4, Sections~5.1 and~6]{dnv}. A geometric $k$-lift of a nonzero positive closed current $T$ of bidimension $(1,1)$ on $X$ is a positive closed current $S$ of the same bidimension on $X_k$, directed by $V_k$, satisfying
\begin{equation*}
 (\pi_{0k})_*S=T,\qquad {\bf1}_{\Delta_k}S=0\,.
\end{equation*}
Directedness is equivalent to annihilation by every local $(1,0)$-form vanishing on $V_k$, by the positive matrix representation. If a directed lift exists without the second condition, restriction to the regular locus followed by extension by zero gives a geometric lift by Lemma~\ref{lem:strict}. Its projection is unchanged since $d\pi_{0k}(V_k)=0$ on $\Delta_k$. This is the finite-order observation of~\cite[Proposition~5.2]{dnv}.

The geometric Euler characteristic is $\chi_k(T)=\sup_S(-u_k\cdot S)$ over geometric lifts. Writing $h_k(\omega)$ for $\hyp^{(k)}(X,\omega)$, the definition in~\cite[(6.1)]{dnv} becomes
\begin{equation}\label{eq:index}
 \begin{aligned}
 h_k(\omega)
 &= \inf_{T\ \text{liftable at }k}\frac{-\chi_k(T)}{T(\omega)}
 = \inf_{S\in\cG_k^d} u_k\cdot S,\\
 \cG_k^d
 &=\{S\text{ a geometric }k\text{-lift}:\ S(\pi_{0k}^*\omega)=1\}\,.
 \end{aligned}
\end{equation}
The second equality follows by scaling both $T$ and its lift by $1/T(\omega)$ and taking the infimum over all pairs. We take an empty infimum to be $+\infty$. Replacing closedness throughout by~$\ddc$-closedness gives the weak geometric index~$\hyp_*^{(k)}(X,\omega)$ of~\cite[Sections~5.1 and~6]{dnv}, equal to~$h_k^{\ddc}(0)$ in Section~\ref{sec:dual}.

Two comparisons help locate the question. Dinh, Nguyen and Vu deduce positivity of the geometric index from nondegenerate negative jet curvature at the same order~\cite[Theorem~7.6]{dnv}. Their hyperbolicity criterion in~\cite[Theorem~7.4]{dnv} uses the \emph{cohomological} index of their~(6.2), which allows a larger class of lifts. For a projective submanifold of dimension greater than one with the induced Fubini--Study form, they obtain hyperbolicity from the geometric bound~$h_k(\omega)>2(3^{k-1}-1)$~\cite[Theorem~8.2]{dnv}.

Let us check the sign on passing from one order to the next. If $k\ge2$ and $S$ is a geometric $k$-lift, then $S'=(\pi_{k-1,k})_*S$ is a geometric $(k-1)$-lift. By~\eqref{eq:fixed-order},
\begin{equation*}
       -u_k\cdot S\le -u_{k-1}\cdot S'\le\chi_{k-1}(T).
\end{equation*}
Taking the supremum gives $\chi_k(T)\le\chi_{k-1}(T)$, in accordance with the increase of $h_k(\omega)$ in~\cite[Proposition~6.2(ii)]{dnv}.\footnote{The inequality for $\chi_k$ is printed with the opposite sign in~\cite[Proposition~5.5]{dnv}, version~1. We use the sign in the definition in Section~5.1 of that paper.}

For instance, let $C$ be a cuspidal plane cubic. Its normalization has genus zero and one simple critical point. The first lift is immersed by the calculation in Section~\ref{sec:idea}. Thus~\cite[Theorem~5.3]{dnv} gives
\[
               \chi_1([C])=3,\qquad \chi_k([C])=2\quad(k\ge2).
\]
Here is a direct check that extra vertical mass cannot improve these values. Write~$C_j$ for the successive lifts and~$S_j=(\pi_{jk})_*S$ for the projections of a geometric lift~$S$ of~$[C]$. Suppose~$S_{j-1}=[C_{j-1}]$ and put~$p=\pi_{j-1,j}$. For a Hermitian form~$\alpha$ on~$X_{j-1}$ the measure~$S_j\wedge p^*\alpha$ is carried by~$C_j$. Indeed, it projects to~$[C_{j-1}]\wedge\alpha$, and testing against squares of conormal forms on the smooth part forces the marked line to be tangent there wherever the projected velocity is nonzero.

By Lemma~\ref{lem:strict} and the support theorem, the restriction of~$S_j$ to~$C_j$ is a multiple of~$[C_j]$. Projection fixes the coefficient at one. The remainder is vertical for~$p$. For~$j<k$ put~$q=\pi_{j,j+1}$ and let~$\beta$ be a Hermitian form on~$X_j$. On the regular part the restrictions of~$q^*\beta$ and~$q^*p^*\alpha$ to~$V_{j+1}$ are positive multiples of one another, since the next marked line projects nontrivially under~$p$. Integrating against~$S_{j+1}$ gives~$S_j\wedge\beta\ll S_j\wedge p^*\alpha$, as in~\eqref{eq:base-trace-formula}. Thus the remainder vanishes for~$j<k$. At~$j=k$ the remainder has nonnegative~$u_k$-degree by relative positivity.

The index~$h_k(\omega)$ is bounded below because $u_1$ has a smooth curvature form bounded below by $-C\pi_{01}^*\omega$. Following~\cite[(6.3)]{dnv}, put
\begin{equation}\label{eq:normalized-index}
 h_\infty(\omega)=\sup_{k\ge1} h_k(\omega),\qquad
 \hyp^{(\infty)}(X)=
 \sup_{\substack{\omega\ \text{K\"ahler}\\ \int_X\omega^n=1}}
 h_\infty(\omega)\,.
\end{equation}
The two suprema commute. In dimension one, on a connected curve every positive closed current of this bidimension is a nonnegative multiple of $[X]$. The constant tower gives $h_k(\omega)=\deg K_X/\int_X\omega$, in agreement with~\cite[Proposition~6.8 and the preceding paragraph]{dnv}.

Use the same supremum over orders for the weak geometric index. Theorem~\ref{thm:dual} now gives
\begin{equation*}
 \lim_i\kappa_i(0)=H_{\ddc}=\hyp_*^{(\infty)}(X,\omega)
       \le H_d=\hyp^{(\infty)}(X,\omega)=h_\infty(\omega).
\end{equation*}
The next result in particular shows that the two geometric indices are positive simultaneously.
\begin{corollary}[Dinh--Nguyen--Vu, Conjecture~9.12 of~{\cite{dnv}}]\label{thm:dnv}
A compact K\"ahler manifold $X$ of positive dimension is Kobayashi hyperbolic if and only if $\hyp^{(\infty)}(X)>0$. More precisely, for every K\"ahler form $\omega$,
\begin{equation*}
 \begin{aligned}
 \hyp^{(\infty)}(X,\omega)&\ge 2/C_X^2 &&\text{if } C_X<\infty,\\
 \hyp^{(\infty)}(X,\omega)&\le0 &&\text{if $X$ is not hyperbolic}.
 \end{aligned}
\end{equation*}
\end{corollary}

If $X$ is hyperbolic, Proposition~\ref{p:upper} and Theorem~\ref{thm:dual} give $H_d\ge H_{\ddc}\ge2/C_X^2$, just as in the proof of Corollary~\ref{thm:main}. Suppose conversely that $X$ admits a nonconstant entire curve. We will construct a single positive closed current on $X$ together with compatible lifts of nonpositive degree at all orders.

There is a difficulty with a direct application of the tautological inequality to the lifted curves. Their limiting currents can charge the vertical locus, and removing a component of degree $-2$ would increase the degree. We will see this happen for an immersion in Section~\ref{sec:example}. We therefore estimate the moving classes first.

\subsection{Moving degrees of the lifts of a Brody curve}
Suppose now that $X$ is not hyperbolic. By~\cite[Corollary~1.8 and Brody criterion~1.9]{dem} there is a holomorphic map $f:\C\to X$ with $f'(0)\ne0$ and bounded derivative in $\omega$. Let $f_0=f$ and $f_i$ be the successive tangent lifts. At each zero of a derivative, divide its components by their common power of a local parameter to extend the projectivized derivative. 

The lift $\widehat f_i:\C\to Z_i$ also exists. Indeed at every blow-up the pulled-back centre ideal is nonzero generically, since the curve meets the regular locus. It is invertible on the smooth source curve, so the universal property of the blow-up applies.

The first-order model for the estimate below is McQuillan's tautological inequality~\cite[Theorem~0.2.5]{mcq}, which bounds the characteristic of the tautological class on the first lift in the projective case. At higher orders our estimate concerns the moving class $M_i$. We give the argument for Brody curves on compact K\"ahler manifolds.
To see why the moving class is convenient, consider the first slope $y'/x'$ of a graph. Even if $x'$ and $y'$ are bounded, the slope and its derivative can be large. On the other hand Cauchy's inequalities give uniform bounds for the parametrized derivatives of a Brody curve at every fixed order. Since invariant differentials are polynomial in these derivatives, we can estimate the evaluation functional before taking any quotients. Lemma~\ref{lem:mass} will then give the area of the lift.

For a measure $\lambda$ on the source write
\begin{equation*}
 I_r(\lambda)=\int_0^r\!\left(\int_{|z|<t}d\lambda(z)\right)\frac{dt}{t}\,.
\end{equation*}
Use the same notation for a two-form. Fix the forms $\omega_i$ of Lemma~\ref{lem:mass}, with $\omega_0=\omega$. Set
\begin{equation*}
 A_i(r)=\int_{|z|<r} f_i^*\omega_i,\qquad
 T_i(r)=I_r(f_i^*\omega_i)\,.
\end{equation*}
Thus $T_i$ is the Nevanlinna characteristic of the $i$th lift with respect to $\omega_i$.

\begin{lemma}\label{lem:brody-mass}
At every fixed $i\ge1$ there is a constant $K_i$ independent of $r\ge1$ such that
\begin{equation}\label{eq:brody-mass}
 I_r(\widehat f_i^*\theta_i)\le K_i,\qquad
 T_i(r)\le K_i\big(1+T_0(r)\big)\,.
\end{equation}
\end{lemma}
\begin{proof}
Cover $X$ by finitely many relatively compact coordinate sets with larger coordinate neighbourhoods trivializing $\mathcal E_i$. The speed bound implies that every point of the source is the centre of a disk of a fixed positive radius whose image lies in one of these larger sets with a fixed compact margin. Cauchy's inequalities bound the derivatives through order $i$ at the centre, uniformly in the chosen coordinates. This is the bounded-jet observation in~\cite[Remark~7.11]{dem97}.

Evaluation in the fixed source coordinate defines a holomorphic section $s_i$ of $f^*\mathcal E_i^*$ by
\begin{equation*}
 s_i(z)(P)=P(j^i_z f)\,.
\end{equation*}
It is bounded in norm by the preceding estimates, since the finitely many local frames are polynomial in the derivatives with bounded coefficients on the smaller sets. Its value at zero is nonzero by a power of a first derivative. On the regular set it spans the line
\begin{equation*}
 \widehat f_i^*\Phi_i^*\cO_{\PP(\mathcal E_i^*)}(-1)
 =\widehat f_i^*\cO_{Z_i}(-m_i M_i)\ \subset\ f^*\mathcal E_i^*\,,
\end{equation*}
where $\Phi_i:Z_i\to\PP(\mathcal E_i^*)$ is the evaluation morphism of Section~\ref{sec:compact-reduction}. The image in the quotient bundle vanishes everywhere by holomorphicity. 

Thus $s_i$ is a bounded section of this line with its induced metric, including at the zeros of $f'$. Poincar\'e--Lelong gives
\begin{equation}\label{eq:eval-pl}
 \ddc\log\|s_i\|^2=[\operatorname{div}(s_i)]+m_i\widehat f_i^*\theta_i\,.
\end{equation}
With our convention for $\ddc$, Jensen's formula for a function $b$ smooth near zero and smooth apart from isolated logarithmic singularities reads
\begin{equation}\label{eq:jensen}
 I_r(\ddc b)=\frac12\left(\frac1{2\pi}\int_0^{2\pi}b(re^{it})\,dt-b(0)\right)\,.
\end{equation}
The circle means at a singular radius are obtained by continuity. The divisor in~\eqref{eq:eval-pl} is effective, and $\log\|s_i\|^2$ is bounded above and finite at zero. This proves the first assertion.

Apply Lemma~\ref{lem:relative} to $n_i m_i M_i-\mu_i^* L_i$, with the metric given by the factors. By Lemma~\ref{lem:mass} its potential $\varphi_i$ is finite and smooth at $\widehat f_i(0)$. Pulling~\eqref{eq:relative-potential} back to the source and using the lower bound for $\theta_{L_i}$ gives, as measures,
\begin{equation*}
 c_i f_i^*\omega_i
 \le n_i m_i\widehat f_i^*\theta_i
   +\ddc(\varphi_i\circ\widehat f_i)+C_i' f^*\omega\,.
\end{equation*}
The upper bound for $\varphi_i$ permits another application of~\eqref{eq:jensen}. Together with the first assertion this proves the second estimate. No current at finite radius has been assumed closed.
\end{proof}

\subsection{Closed currents from a Brody curve}

We need the limits to be $d$-closed. For this purpose we integrate the characteristic once more with respect to $dt/t$. By Lemma~\ref{lem:brody-mass} the resulting integral for the moving curvature is bounded above by $O_i(1+\log r)$. The area of any fixed disk on which $f$ is nonconstant contributes a positive multiple of $\log^2 r$ to the base integral for $r$ sufficiently large. This will suffice also for the boundary term in Stokes' formula.
\begin{proposition}\label{prop:brody-lift}
A nonconstant Brody curve gives, for the chosen $\omega$, a compatible system of positive $d$-closed currents with $u_i\cdot R_i\le0$ at every order.
\end{proposition}
\begin{proof}

Recenter the Brody curve so that $f'(0)\ne0$. For a two-form $\alpha$ put
\begin{equation*}
 J_{i,r}(\alpha)=\int_{|z|<r}\log^2\!\frac r{|z|}\, f_i^*\alpha
              =2\int_0^r I_t(f_i^*\alpha)\frac{dt}{t},
 \qquad T(r)=J_{0,r}(\omega).
\end{equation*}
Use $\widehat J_{i,r}$ for the corresponding expression on the resolution. Integration of the two bounds of Lemma~\ref{lem:brody-mass} gives
\begin{equation*}
 T(r)\ge c\log^2 r,\qquad J_{i,r}(\omega_i)=O_i(T(r)),\qquad
 \widehat J_{i,r}(\theta_i)\le C_i(1+\log r)\quad (r\ge2).
\end{equation*}
The first bound uses the positive base area in the unit disk. The part of the $t$-integral below one is finite by smoothness at the origin.

For a smooth real one-form $\eta$ set $L=\log(r/|z|)$. Stokes' theorem on an annulus bounds $|J_{i,r}(d\eta)|$ by the integral of $2L|dL|\,|f_i^*\eta|$ against Euclidean area. The inner boundary term tends to zero since it is $O(\varepsilon\log^2(r/\varepsilon))$ at radius $\varepsilon$. The integral inside the unit disk is $O_\eta(1+\log r)$. 

On $1<|z|<r$, Cauchy--Schwarz and holomorphicity give the bound
\begin{equation*}
 C_\eta J_{i,r}(\omega_i)^{1/2}
 \left(\int_{1<|z|<r}|dL|^2\,dA\right)^{1/2}
 \le C_\eta'\sqrt{T(r)\log r}.
\end{equation*}

Both terms are~$o(T(r))$. By diagonal extraction the positive directed currents~$S_{i,r}=J_{i,r}/T(r)$ converge along a common sequence at every fixed order to a family~$S_i$ of closed currents commuting with projection. The base mass is one.
Apply~\eqref{eq:trim} to these limits. The closed-current part of Lemma~\ref{lem:strict} is essential. We obtain $d$-closed currents $R_i\le{\bf1}_{X_i^{\reg}}S_i$ with the same base mass, compatible under projection. Each $R_i$ is a geometric lift of the single current $R_0=S_0$.

We estimate the moving class before using the tautological class. Use $\gamma_i$ and the cutoffs $\lambda_\nu$ of~\eqref{eq:lsc}. Since $\widehat f_i^*(\theta_i+b_i^{\rm FS} p_i^*\omega)$ is nonnegative and agrees over the regular locus with $f_i^*\gamma_i$, we have
\begin{equation*}
 \begin{aligned}
 S_{i,r}(\lambda_\nu\gamma_i)
 &\le \frac{\widehat J_{i,r}(\theta_i+b_i^{\rm FS} p_i^*\omega)}{T(r)}\\
 &\le b_i^{\rm FS}+\frac{C_i(1+\log r)}{T(r)}\,.
 \end{aligned}
\end{equation*}
Pass to the common subsequence first for fixed cutoff, then let $\nu\to\infty$. We get
\begin{equation*}
 d_i(R_i)+b_i^{\rm FS}
 =\int_{X_i^{\reg}}\gamma_i\wedge R_i
 \le\int_{X_i^{\reg}}\gamma_i\wedge S_i\le b_i^{\rm FS}\,.
\end{equation*}
Both sides contain the same correction $b_i^{\rm FS}$ since we have retained the full base mass. Subtracting it gives $d_i\le0$ at every order. The inequality $d_i\le t_i$ does not give the desired sign for $t_i$. It is here that we apply Theorem~\ref{prop:raw-compact} to the whole system and obtain
\begin{equation*}
                         t_i\le t_\infty=d_\infty\le0,
\end{equation*}
as desired.
\end{proof}

\begin{proof}[Conclusion of the proof of Corollary~\ref{thm:dnv}]
If~$X$ is not hyperbolic, the preceding system gives~$H_d\le0$ for every K\"ahler form. The other direction was proved above. Taking the supremum over unit-volume forms proves the criterion.
\end{proof}

\emph{Directed version.} The construction of Proposition~\ref{prop:brody-lift} also applies to a Brody curve tangent to a holomorphic subbundle~$V$ on a compact Hermitian manifold. Its lifts lie in the directed tower, and the evaluation sections use~$E_{i,m_i}V^*$ from Section~\ref{sec:compact-reduction}. The area bounds use only the Hermitian norm. Closedness of the limiting currents comes from Stokes' theorem on the source. Consequently failure of directed hyperbolicity implies~$H_{\ddc}\le H_d\le0$. By the proof of Corollary~\ref{thm:main}, each of~$H_{\ddc}>0$ and~$H_d>0$ therefore characterizes directed hyperbolicity.

\emph{Existence of a liftable current.} Dinh, Nguyen and Vu ask whether every compact complex manifold of positive dimension carries a nonzero weakly~$\infty$-liftable current~\cite[Problem~9.7]{dnv}. In the absolute tower, taking Theorem~A of the preprint of Qin and Tian~\cite{qt} as an input, one obtains even a compatible system of closed currents of finite degree. Indeed, the nonhyperbolic case follows from Proposition~\ref{prop:brody-lift}. In the hyperbolic case their theorem gives projectivity. The normalization of any curve cut out by hyperplanes then gives the required system, taking~$X$ itself in dimension one. This use of projectivity is confined to the present remark.

\section{Blowing up a point}\label{sec:blow}

Blow up the cusp of the plane cubic considered in Section~\ref{sec:criteria}. In the chart $(x,y/x)$ its normalization is given by
\[
                s\longmapsto(s^2,s).
\]
Thus the first tautological degree changes from $-3$ to $-2$, whereas the limiting degree is $-2$ on both models. Here we use integration currents with their original masses. For any compact curve, invariance of the limiting degree follows from the fact that its normalization is unchanged.

Dinh, Nguyen and Vu ask whether the same holds for the geometric Euler characteristic of a current~\cite[Question~9.10]{dnv}. We prove the following statement without any hyperbolicity assumption.

\begin{theorem}\label{thm:blow}
Let~$T$ be a nonzero positive closed current of bidimension~$(1,1)$ on a compact K\"ahler manifold~$X$, liftable at every order in the absolute tower. Let~$\pi\colon Y\to X$ be the blow-up of a point~$x$, and~$\widetilde T$ the strict transform. Then~$\widetilde T$ is liftable at every order and
\begin{equation*}
 \chi_\infty(\widetilde T)=\chi_\infty(T),\qquad
 \chi_\infty(T)=\inf_{i\ge1}\chi_i(T)\,.
\end{equation*}
\end{theorem}

If the zero current is allowed, its geometric characteristic is zero at each order. The zero lift gives one inequality and the lower bound on first-level curvature, together with monotonicity of degrees, gives the other. We keep the original masses, since normalizing the two currents separately would change the comparison.

\begin{proof}
\emph{Fixing the base.} In this section we retain all the requirements on a compatible system except the unit normalization. In particular every~$R_i$ is positive, directed and gives the boundary zero mass. We require closedness and prescribe the base current~$R_0=T$. Then
\begin{equation}\label{eq:fixedT}
 -\chi_\infty(T)=\inf_{\substack{R_0=T\\ dR_i=0}}t_\infty(R)\,.
\end{equation}
One inequality follows by testing every lift. If the left side is finite, choose at each order a geometric lift with degree within~$1/i$ of its infimum. Apply Lemma~\ref{lem:compactness} after division by~$T(\omega)$, and rescale back. The entire base current is preserved, and Theorem~\ref{prop:raw-compact} proves the reverse inequality. The infinite case follows from the first inequality.

\emph{Transport of the currents.} In dimension one the map is an isomorphism. Suppose $\dim X\ge2$ and let $E$ denote the exceptional divisor. Over $X\setminus\{x\}=Y\setminus E$ the towers are canonically identified. At each finite order $i$ we can resolve the induced correspondence by blow-ups over the omitted set. For instance, starting on $X_i$ we obtain a diagram
\[
 \begin{tikzcd}[row sep=large,column sep=large]
 & W_i\arrow[ld,swap,"\rho"]\arrow[rd,"\sigma"] &\\
 X_i\arrow[d,swap,"\pi^X_{0i}"]\arrow[rr,dashed] && Y_i\arrow[d,"\pi^Y_{0i}"]\\
 X && Y\arrow[ll,"\pi"]
 \end{tikzcd}
\]
in which $\rho$ is a composition of blow-ups and $\sigma$ is holomorphic. We can likewise start on $Y_i$.

Indeed in coordinates at $x$ the towers are restrictions of the algebraic towers of affine space and its blow-up at the origin. The maps are algebraic over the common open set. Embed the target relatively in projective space over the affine base, clear the projective coordinates and remove their common divisorial factor. Principalization resolves the remaining ideal by centres over the origin. The centres are proper over that point and the modifications glue to the identity outside the chart. We can work over any finite set of levels by projecting from the highest and resolving any further moving ideals on the resulting model.

A positive closed current of this bidimension has no mass at a point. Indeed its restriction there is closed by Lemma~\ref{lem:strict}, and we can test it on smooth functions with arbitrary Hessian at that point.

Given a geometric lift of $T$ to $X_i$, restrict it to the complement of the fibre over $x$ and extend by zero. Its projection is still $T$. Take the strict transform by $\rho$ as in Lemma~\ref{lem:strict} and push it forward by $\sigma$. We obtain a geometric lift of $\widetilde T$, since the resulting current gives no mass to the excluded fibres and directedness holds on the common open set.

For a compatible system on either side there is already zero mass above the omitted base set. Indeed the marked formula~\eqref{eq:base-trace-formula} gives this for every Hermitian trace, since the base trace vanishes there. Thus transport is invertible on compatible systems, commutes with projections and is independent of the resolutions. Here and below the common regular locus consists of regular marks over~$X\setminus\{x\}$. On each finite common resolution the marked formula follows by transport of forms there and extension by zero on the complement. 

Write~$t_i^X,d_i^X,t_i^Y,d_i^Y$ for the paired systems. Throughout the comparison the trace~$\mu$ is computed on~$X$ with the form~$\omega$ and has mass~$T(\omega)$. In particular both speeds below use the same trace. We will prove~$t_\infty^Y=t_\infty^X$ for each such pair before taking the infimum in~\eqref{eq:fixedT}.

\emph{One inequality.} Use the same weights on both towers. Pullback of invariant differentials of order~$i$ and weight~$m_i$ along~$\pi$ induces a bundle homomorphism~$\pi^*\mathcal E_i^X\to\mathcal E_i^Y$. On a common resolution its dual sends the evaluation line over~$Y$ into the one over~$X$. This follows on the common regular set by evaluation on parametrized curves and everywhere by holomorphicity of the composition into the quotient. The resulting map
\begin{equation*}
 \OO(-m_i M_i^Y)\longrightarrow\OO(-m_i M_i^X)
\end{equation*}
is nonzero there. Its divisor has zero current mass, giving~$d_i^Y\ge d_i^X$. Theorem~\ref{prop:raw-compact} yields~$t_\infty^Y\ge t_\infty^X$.

\emph{Detecting a direction upstairs by differentials downstairs.} Fix~$l\ge1$. On a common resolution of~$Y_l$ and~$X_1$ let~$A_l$ be the divisor of the map from the last marked line on~$Y_l$ to the first on~$X_1$. This homomorphism is holomorphic since it is obtained by differentiating~$Y_{l-1}\to X$ and its image lies in the prescribed line on a dense open set. Thus~$A_l$ has class~$u_l^Y-u_1^X$. We show
\begin{equation}\label{eq:compbl}
 t_l^Y-t_1^X=A_l\cdot R_{\rm cur}\le d_\infty^X-t_1^X\,,
\end{equation}
where $R_{\rm cur}$ denotes the transported current. The converse to the preceding pullback argument would require us to express the coordinates of $Y$ in terms of those of $X$. In a blow-up chart this introduces the quotients $x_b/x_a$, and $x_a$ vanishes precisely on the exceptional divisor. We will use the denominator estimate in the proof of Proposition~\ref{prop:quant} to bound the resulting error in terms of $E\cdot\widetilde T$.

Use~$G=1-\log\|s_{A_l}\|^2$ with the homomorphism norm scaled as before. In the marked direction~$e^G$ is a fixed multiple of the ratio of the squared speed on~$Y_{l-1}$ to that on~$X$. Thus~$\int e^G\,d\mu$ is finite, by the mass of the current at level~$l-1$ upstairs. The energy calculation and~\eqref{eq:compact-align} use only this bound, smooth cutoffs on~$X$ and closedness on the finite resolutions. 

For each finite list of the divisors~$E$, $A_j$, $H_i^X$ and $B_i^X$, apply~\eqref{eq:compact-global-bound} on a common resolution. The transported currents give each of them zero mass. On the common regular locus the ratios are unchanged by further resolution. Thus we may record them all using the same sampling measures, although each estimate uses only finitely many levels. If the left side of~\eqref{eq:compbl} is zero we are done. Otherwise the sampling measures yield tuples of total mass~$A_l\cdot R_{\rm cur}$, with all these logarithmic ratios finite almost everywhere.

Refine the finite partition at~$X_1$ by compact chart pieces on~$Y$. Before fixing the countable algebra, choose a single centred coordinate system near~$x$ on~$X$ and use its permutations there. Away from~$x$ take the same coordinates on both sides. Record the points at all orders on both towers in Lemma~\ref{lem:realize}. Keep the countable algebra of graph derivatives on~$X$ and the parameter~$z$ there. 

In a blow-up chart the coordinates on~$Y$ are~$x_a$ and~$x_b/x_a$ for~$b\ne a$. Put~$e=\lim J_E/G$. In this chart~$e=v(x_a)<\infty$ almost everywhere, since~$x_a$ defines~$E$ and its negative log squared modulus differs from~$J_E$ by a bounded term. On compact pieces away from~$E$ we have~$e=0$. By~\eqref{eq:compact-global-bound},
\begin{equation*}
                    \int e\,d\nu\le E\cdot\widetilde T .
\end{equation*} Thus all these coordinates belong to the localization used before Lemma~\ref{lem:differential}.

At each successive level upstairs choose a coordinate~$w_{j-1}$ on~$Y_{j-1}$ whose differential is nonzero on the limiting marked line. Then~$|D_z w_{j-1}|^2$ is comparable with~$\exp J_{A_j}$, because~$dz$ measures the downstairs velocity in our chart. Thus~$v(D_z w_{j-1})=-\lim J_{A_j}/G$ is finite and nonpositive. The coordinate ratios remain in the localization. At~$j=l$ we get~$v(w)\ge0$ and~$v(D_z w)=-1$, as required by Lemma~\ref{lem:differential}.

All the base coordinates upstairs are ratios of polynomials downstairs with denominator values at most~$e$. Hence the Wronskian in~\eqref{eq:denominator-cost} is a local invariant differential on~$X$. Taking~$L=k$, $M=k-1$ with~$k\ge2$ and applying~\eqref{e:beta} to~$B_i^X$ gives, after integration,
\begin{equation*}
 d_i^X-t_1^X
 \ge \frac{k-1}{k+2E_l}(t_l^Y-t_1^X)
       -\frac{2\cdot4^l}{k}\, E\cdot\widetilde T
 \qquad (i\ge 2k(k+E_l)).
\end{equation*}
The intersection with the exceptional divisor is finite and independent of $k$. The factor $4^l$ is harmless since $l$ was fixed before choosing the Wronskian. First let $i\to\infty$ and then $k\to\infty$. This proves~\eqref{eq:compbl}.

Let~$l\to\infty$ and use the degree comparison downstairs. Thus the two limiting degrees agree for every corresponding pair of systems. Apply~\eqref{eq:fixedT} to conclude.
\end{proof}

\section{Vertical mass in a Nevanlinna current}\label{sec:example}

Let $f\colon\C\to X$ be an immersed Brody curve. Then none of its lifts meets the vertical boundary. Can a Nevanlinna current of a lift nevertheless give positive mass to this boundary? This is the issue in~\cite[Question~9.8]{dnv}. We give an example in which every limiting current does so, starting at order two.

We use the usual Nevanlinna averages, with a single logarithm.

For a holomorphic map $h:\C\to Y$ to a compact complex manifold with Hermitian form $\Omega$, write $D_t=\{z\in\C:|z|<t\}$ and put
\begin{equation*}
  I_r(h^*\alpha)=\int_0^r\left(\int_{D_t}h^*\alpha\right)\frac{dt}{t},
  \qquad T_h(r,\Omega)=I_r(h^*\Omega).
\end{equation*}
Here $\alpha$ is a smooth $(1,1)$-form on $Y$. For $h$ nonconstant, a Nevanlinna current of $h$ is a weak limit, as $r\to\infty$ along a sequence, of the currents
\begin{equation*}
                \alpha\longmapsto
                \frac{I_r(h^*\alpha)}{T_h(r,\Omega)} .
\end{equation*}
In~\cite[Section~2.3]{dnv} the integrals start at $1$. This gives the same limits, since the omitted integrals are fixed and $T_h(r,\Omega)$ tends to infinity. In the example below every such limit is closed. By a Brody curve we mean a nonconstant entire curve of bounded speed for a Hermitian metric on the target.

\begin{proposition}\label{prop:vertical-example}
Let $X=\PP^1\times\PP^1$ and consider the Brody curve
\begin{equation*}
                   f:\C\longrightarrow X,\qquad
                   z\longmapsto (\cos z,e^{-z}).
\end{equation*}
Write $f_k$ for its successive tangent lifts. For each $q$ in $E=\{1,-1\}\times\{0,\infty\}$ let $\Lambda_1^q$ be the fibre of $X_1\to X$ over~$q$ and $\Lambda_k^q$ its successive tangent lifts. For each fixed $k\ge2$ and each Hermitian form $\Omega_k$ on $X_k$ there exists $c_k>0$ such that every Nevanlinna current $S$ of $f_k$ with respect to $\Omega_k$ satisfies
\begin{equation*}
                S\ge c_k\sum_{q\in E}[\Lambda_k^q],\qquad \Lambda_k^q\subset\Delta_k\quad(q\in E)\,.
\end{equation*}
In particular, $S$ gives positive mass to the vertical boundary.
\end{proposition}

Near a large positive multiple $a$ of $\pi$, the first coordinate of the curve has a critical point, while the derivative of the second coordinate is nonzero and very small. We will see that on a disk of radius comparable to $e^{-a}$ the base point moves very little. After rescaling, the first lifts converge to a disk of positive area in a single fibre. There are sufficiently many such disks to give a positive contribution after normalization.

\begin{proof}
The spherical derivatives of the two components are bounded. Indeed, for $z=x+iy$,
\begin{equation*}
 \frac{|\sin z|}{1+|\cos z|^2}\le\frac{1}{\cosh y},
 \qquad
 \frac{|e^{-z}|}{1+|e^{-z}|^2}=\frac{1}{2\cosh x}.
\end{equation*}
Moreover $f$ is an immersion. In particular $f_k(\C)$ is disjoint from $\Delta_k$ for every $k$.

\emph{The change of scale.} Write $(u,v)$ for the affine coordinates on $X$. Since the derivative of the second component never vanishes, we can use the slope $p=du/dv$ to write
\begin{equation*}
                   f_1(z)=(\cos z,e^{-z},e^z\sin z).
\end{equation*}
At a zero $a=m\pi>0$ of $\sin z$ the tangent line is in the $v$-direction. The second derivative of $\cos z$ has modulus one there, whereas the derivative of $e^{-z}$ has modulus $e^{-a}$. Thus the tangent line changes on the scale $e^{-a}$. For $a<0$ the same argument applies in the coordinate $1/v$.

To treat all four fibres at once, take $a=m\pi$ for any nonzero integer $m$ and put $\varepsilon=e^{-|a|}$, $\sigma=(-1)^m$ and $\tau=\operatorname{sgn} a$. In the second factor use the coordinate $v_\tau=v^\tau$, centred at $b=0$ if $\tau=1$ and at $b=\infty$ if $\tau=-1$. 

Fix $q=(\sigma,b)$, thus fixing the parity and the sign of~$m$. In the chart $(u,v_\tau,du/dv_\tau)$ we have
\begin{equation*}
 f_1(a+\varepsilon\zeta)=
 \left(\sigma\cos(\varepsilon\zeta),\,\varepsilon e^{-\tau\varepsilon\zeta},
 \,\tau\sigma e^{\tau\varepsilon\zeta}\frac{\sin(\varepsilon\zeta)}{\varepsilon}\right)
 \longrightarrow(\sigma,0,\tau\sigma\zeta)\,.
\end{equation*}
The convergence is smooth on compact sets as $|m|\to\infty$. Denote the limiting parametrization of $\Lambda_1^q$ by~$g_1^q$.

Since $g_1^q$ is an immersion, we may projectivize the derivatives in this convergence. The resulting limit $g_2^q$ is again an immersion, since it projects to $g_1^q$. Repeating this argument gives
\begin{equation*}
             f_k(a+\varepsilon\zeta)\longrightarrow g_k^q(\zeta)
\end{equation*}
smoothly on compact subsets as $|a|\to\infty$ in the family corresponding to~$q$. Here $g_k^q$ parametrizes $\Lambda_k^q$ minus one point. The tangent line of $\Lambda_1^q$ is vertical over~$X$. Hence $\Lambda_2^q\subset\Delta_2$ and, for every $k\ge2$,
\begin{equation*}
                 \Lambda_k^q\subset\pi_{2k}^{-1}(\Delta_2)\subset\Delta_k\,.
\end{equation*}
For $k\ge3$ the new tangent line projects isomorphically to the tangent line of $\Lambda_{k-2}^q$. Thus it is the component coming from order two that matters here.

\emph{The growth of the characteristic.} We claim that $T_{f_k}(r,\Omega_k)\le B_k r$ for $r\ge1$. Here is a direct proof. The tower is projective, and the graph chart with parameter $v$ over the affine plane has algebraic coordinates
\begin{equation*}
             u,\ v,\ \frac{du}{dv},\ldots,\frac{d^ku}{dv^k}.
\end{equation*}
It is an affine space. Indeed, at each step one uses the direction with $dv\ne0$, and the additional coordinate is the derivative of the last coordinate with respect to $v$. Along $f$ the differentiation operator is $-e^z\,d/dz$. All the displayed coordinates of $f_k$ are therefore finite sums of exponentials.

Fix a projective embedding of $X_k$. On the affine chart the pullback of the hyperplane bundle is algebraically trivial, since the Picard group of affine space is zero. In a trivialization the homogeneous coordinates of the embedding are polynomials with no common zero. Thus in projective space $f_k$ is represented by a tuple $P$ of exponential polynomials with no common zero. In particular
\begin{equation*}
        \log\|P(z)\|^2\le B(1+|z|),\qquad
        f_k^*\omega_{\rm FS}=\ddc\log\|P\|^2,
\end{equation*}
where the Fubini--Study form is normalized to represent the hyperplane class. Jensen's formula and comparison of the two metrics on the compact manifold $X_k$ give the claim.

\emph{The mass in the limit.} Fix $R>0$ and consider the disks $a+e^{-|a|}D_R$ for $a=m\pi$, $m\ne0$. After discarding finitely many of them, the disks are pairwise disjoint and have radius less than one. In each of the four families there remain $t/(2\pi)+O_R(1)$ centres with $|a|\le t-1$. The corresponding disks lie in~$D_t$.

Let $\alpha$ be a smooth semipositive $(1,1)$-form on $X_k$ and put $A_\alpha(t)=\int_{D_t} f_k^*\alpha$. For each $q$ the integral over a single disk in its family tends to $\int_{D_R}(g_k^q)^*\alpha$ as $|a|\to\infty$. Summing over the disjoint disks and taking the limit of the arithmetic means in each family gives
\begin{equation*}
 \liminf_{t\to\infty}\frac{A_\alpha(t)}{t}
 \ge \frac1{2\pi}\sum_{q\in E}\int_{D_R}(g_k^q)^*\alpha\,.
\end{equation*}
Let $R\to\infty$. Each missing point has zero area. Since $I_r(f_k^*\alpha)/r$ is the average of $A_\alpha(t)/t$ over $0<t<r$, we obtain
\begin{equation*}
 \liminf_{r\to\infty}\frac{I_r(f_k^*\alpha)}r
 \ge \frac1{2\pi}\sum_{q\in E}\int_{\Lambda_k^q}\alpha\,.
\end{equation*}
Dividing by $T_{f_k}(r,\Omega_k)/r\le B_k$ and passing to any defining sequence proves the assertion with $c_k=1/(2\pi B_k)$.

For completeness, taking $\alpha=\Omega_k$ in the estimate before division shows that $T_{f_k}(r,\Omega_k)$ is also bounded below by a positive multiple of $r$ for large $r$. 

If $A(r)=\int_{D_r} f_k^*\Omega_k$, then $A(r)\le T_{f_k}(er,\Omega_k)=O_k(r)$. Stokes' theorem and Cauchy--Schwarz give a bound $O_k(1+\sqrt{A(r)\log r})$ for $|I_r(f_k^*d\eta)|$ for each fixed smooth one-form $\eta$. Indeed differentiating the weight $\log(r/|z|)$ costs $1/|z|$, integrable near zero and of squared integral $O(\log r)$ on $1<|z|<r$. After division by the characteristic this tends to zero, proving closedness.
\end{proof}

This gives a negative answer to~\cite[Question~9.8]{dnv}. The same lower bound with a possibly different positive constant holds if the normalizing factor is the characteristic of $f$ on $X$, as in~\cite[Lemma~7.3]{dnv}. Indeed this characteristic is $O(r)$ by the preceding calculation at level zero, and it is bounded below by a positive multiple of $r$ by integrating the squared spherical derivative $(2\cosh x)^{-2}$ of the second component on $D_{r/2}\cap\{|x|\le1\}$, where the logarithmic weight is at least $\log2$.

There is also a numerical consequence. Since $\Lambda_{k-1}^q$ is immersed, the restriction of $\cO_{X_k}(-1)$ to $\Lambda_k^q$ identifies with the tangent bundle of $\Lambda_{k-1}^q\simeq\PP^1$. Thus for $k\ge2$,
\begin{equation*}
       u_k\cdot[\Lambda_k^q]=-2,\qquad
       u_k\cdot\left(S-c_k\sum_{q\in E}[\Lambda_k^q]\right)=u_k\cdot S+8c_k\,.
\end{equation*}
Subtracting these four components leaves the pushforward to $X$ unchanged and \emph{increases} the degree. This explains why an upper bound for the degree before removing vertical mass does not immediately give the bound needed for the geometric index.

\end{document}